\documentclass[11pt]{amsart}
\usepackage[margin=1.15in]{geometry}
\usepackage{amsmath,amssymb,amsthm,mathtools}
\usepackage[expansion=false]{microtype}
\usepackage{enumitem}
\usepackage{booktabs}
\usepackage{xcolor}
\usepackage{array}
\usepackage[colorlinks=true,linkcolor=blue!50!black,citecolor=green!35!black,urlcolor=blue!50!black]{hyperref}

\DeclareRobustCommand{\S}{\ifmmode\mathsection\else\mbox{$\mathsection$}\fi}
\setlist[enumerate]{leftmargin=2.2em,itemsep=2pt,topsep=4pt}
\setlist[itemize]{leftmargin=1.8em,itemsep=2pt,topsep=4pt}
\numberwithin{equation}{section}

\theoremstyle{plain}
\newtheorem{theorem}{Theorem}[section]
\newtheorem{proposition}[theorem]{Proposition}
\newtheorem{lemma}[theorem]{Lemma}
\newtheorem{corollary}[theorem]{Corollary}
\theoremstyle{definition}
\newtheorem{definition}[theorem]{Definition}

\newtheorem{remark}[theorem]{Remark}

\newcommand{\C}{\mathbb{C}}
\newcommand{\Q}{\mathbb{Q}}
\newcommand{\R}{\mathbb{R}}
\newcommand{\Z}{\mathbb{Z}}
\newcommand{\cO}{\mathcal{O}}
\newcommand{\cV}{\mathcal{V}}
\newcommand{\cM}{\mathcal{M}}
\newcommand{\cC}{\mathcal{C}}
\newcommand{\cZ}{\mathcal{Z}}
\newcommand{\cB}{\mathcal{B}}
\newcommand{\cA}{\mathcal{A}}
\newcommand{\Sol}{\mathrm{Sol}}
\DeclareMathOperator{\Cat}{Cat}
\DeclareMathOperator{\cof}{cof}
\DeclareMathOperator{\Res}{Res}
\DeclareMathOperator{\rank}{rank}
\DeclareMathOperator{\Hess}{Hess}
\DeclareMathOperator{\tr}{tr}
\DeclareMathOperator{\Sym}{Sym}
\DeclareMathOperator{\Jac}{Jac}
\DeclareMathOperator{\GL}{GL}
\DeclareMathOperator{\Sp}{Sp}
\DeclareMathOperator{\GSp}{GSp}
\DeclareMathOperator{\Hg}{Hg}
\DeclareMathOperator{\Lie}{Lie}

\DeclareMathOperator{\Hom}{Hom}
\DeclareMathOperator{\Span}{span}
\newcommand{\Gr}{\mathrm{Gr}}
\newcommand{\dfull}{\delta_{\mathrm{full}}}
\newcommand{\ip}[2]{\langle #1,#2\rangle}
\newcommand{\tns}{{\mathsf T}}
\newcommand{\fix}{\mathrm{fix}}

\newcommand{\hsp}[1]{{\hbox{\hspace{#1}}}}

\newcounter{letcnt1} 

\newcounter{letcnt2} 
\counterwithin{letcnt2}{letcnt1}

\newcounter{talkcnt} 

\def\cA{\mathcal{A}}

\def\cB{\mathcal B}

 \def\cC{\mathcal C}

\def\bfi{\mathbf{i}} 

\def\cM{\mathcal M}

 \def\cO{\mathcal O}

\def\Lie{\mathrm{Lie}}

 \def\cV{\mathcal V}

\def\cZ{\mathcal Z}   \def\bZ{\mathbb Z}

\def\smallb{{\hbox{\small{$\bullet$}}}}

\newenvironment{a.list}
  {\begin{enumerate}[label=\alph*.,itemsep=3pt,leftmargin=25pt,listparindent=20pt]}
  {\end{enumerate}}

\newenvironment{num.list}
  {
  \begin{enumerate}[itemsep=3pt,leftmargin=25pt,listparindent=20pt,label={\arabic*.}]
  }
  {\end{enumerate}}

\title[Generic Hodge group and torsion Ceresa normal function]{A two-parameter family of genus three curves with generic Hodge group and torsion Ceresa normal function}
\author{Haohua Deng}
\address[HD]{Department of Mathematics, Dartmouth College, 29 N. Main St., 6188 Kemeny Hall, Hanover, NH 03755-3551, USA}
\email{\href{mailto:haohua.deng@dartmouth.edu}{haohua.deng@dartmouth.edu}}
\date{November 20, 2026}
\begin{document}

\begin{abstract}
We construct an explicit two-parameter family of smooth curves of genus three for which the primitive Ceresa normal function is torsion and the generic Hodge group of $H^1$ is $\Sp_6$. For arbitrary flat normal functions, we also give a finite-jet criterion for Betti constancy and a symmetry criterion for torsionness.
\end{abstract}

\maketitle
\tableofcontents

\section{Introduction}\label{sec:intro}

\subsection{Background and motivation}
Let $C$ be a smooth complex projective curve of genus $g\ge3$, and let $C_x\subset\Jac C$ be its image under the Abel--Jacobi embedding with base point $x\in C$. The \emph{Ceresa cycle} $[C_x]-[-C_x]$ is homologous to zero, but not algebraically equivalent to zero for general $C$ \cite{Ceresa}. Its Griffiths Abel--Jacobi image, after being projected to the primitive part of the intermediate Jacobian, does not depend on $x$ \cite{Harris,Pulte}. As $C$ varies, it defines a normal function $\nu$ on the moduli stack $\cM_g$ known as the \emph{primitive Ceresa normal function} or simply the \emph{Ceresa normal function} \cite{GriffithsNF,Zucker,Hain13}.

There are two distinct torsion questions for the Ceresa cycle that attract broad interest. One may ask whether $[C_x]-[-C_x]$ is torsion in the Chow group $\mathrm{CH}_1(\Jac C)$, or whether its primitive Abel--Jacobi image $\nu(C)$ is torsion in the intermediate Jacobian. The former implies the latter. In this paper we study the second question.

For which curves $C$ is $\nu(C)$ torsion? It is well-known that such curves form a countable union of closed subvarieties of the coarse moduli space $M_g$, called the \emph{torsion locus} of $\nu$ \cite{Saito,BP09,BP13,Schnell,Charles}. It is not all of $M_g$ when $g\geq 3$ \cite{Ceresa}, \cite[Thm.~1]{Hain}, and it contains the hyperelliptic locus over which $\nu$ vanishes. However, other examples are generally hard to find. Known examples and methods rely on curves with many automorphisms; for example, \cite{Beauville,BeauvilleSchoen,BLLS} and certain Picard curves \cite{LagaShnidman1,LagaShnidman2}. Using automorphisms, Qiu and Zhang \cite{QiuZhang} exhibited two one-parameter families of nonhyperelliptic curves with torsion Ceresa class in the Chow group, one in genus four and one in genus five. In genus three, Laga and Shnidman \cite[Thm.~E]{LagaShnidman2} classified the strata of plane quartics with prescribed full automorphism group on which the Ceresa class is everywhere torsion in the Chow group. In all of these nonhyperelliptic examples the Jacobian has extra endomorphisms, so the Hodge structure $H^1(C)$ is special.

We construct a family on which $\nu$ is torsion and whose very general member has trivial automorphism group. In particular, we seek families on which $\nu$ is torsion while the polarized Hodge structure on $H^1$ is as general as possible, i.e.\ has generic Mumford--Tate group \cite{Andre,CDK} equal to $\GSp_{2g}$. A dimension count suggests that such families are rare: In genus three, the primitive intermediate Jacobians have dimension $7$ while $\dim M_3=6$ \cite[Rem.~4.2]{KerrTayou}. Indeed, Kerr--Tayou proved that only finitely many positive-dimensional components of the torsion locus have this property \cite[Thm.~1.1, Cor.~4.10]{KerrTayou}. The hyperelliptic locus is one of them, but we are looking for more.

The first main result of this paper is to construct another such family in genus $3$ as the closure of an explicit algebraic surface of plane quartics (Theorem~\ref{thm:main} and Corollary~\ref{cor:component}). The second main result is a general criterion for torsion values of the Betti maps, the real analytic analogue of normal functions (Theorem~\ref{thm:introbetti}). One of the tools we use is the infinitesimal invariant of a normal function, introduced by Griffiths \cite{Griffiths} and refined by Green \cite{Green,GreenLNM}.

\subsection{A family over a surface with generic Hodge group}
Let $C_{48}$ be the plane quartic $y^3=x^4+1$. The subscript comes from the fact that it has $48$ automorphisms and torsion Ceresa class \cite[Thm.~E]{LagaShnidman2}. All curves near $C_{48}$ appear in an explicit family of plane quartics $F_q=0$, $q\in\C^6$, centered at $C_{48}$ for $q=0$; see \eqref{eq:Fq}. Our surface is cut out by two invariant conditions on a plane quartic $F$:
\begin{itemize}
\item $\rank\Cat(F)\le4$, where the \emph{middle catalecticant} $\Cat(F)$ is, up to normalization, the symmetric $6\times6$ matrix of the fourth derivatives $\partial_i\partial_j\partial_k\partial_lF$, with rows and columns indexed by the pairs $ij$ and $kl$, see \eqref{eq:Cat}. Equivalently, $F$ is a limit of sums of four fourth powers of linear forms (see \cite[Thm.~3.2.1]{LO} and \cite[Thm.~2.3]{Schreyer}).
\item $I_3(F)=0$, where $I_3$ is the Dixmier invariant of degree three \cite{Dixmier}, see \eqref{eq:I3}.
\end{itemize}
The following theorem is our main result.
\begin{theorem}\label{thm:main}
Let $\nu$ be the primitive Ceresa normal function on the moduli stack $\cM_3$.
\begin{enumerate}
\item\label{it:smooth} Near $q=0$, the conditions $\rank\Cat(F_q)\le4$ and $I_3(F_q)=0$ define a smooth surface germ. It is the germ at $0$ of a smooth irreducible locally closed algebraic surface $S\subset\C^6$, defined over $\Q$, which parametrizes smooth quartics.
\item\label{it:torsion} $12\,\nu=0$ on $S$.
\item\label{it:MT} The generic Mumford--Tate group of $H^1$ over $S$ is $\GSp_6$.
\item\label{it:picard} Near $q=0$, $S$ contains the one-parameter family of Picard curves through $C_{48}$ with torsion Ceresa class found by Laga and Shnidman \cite[Thm.~C]{LagaShnidman2}.
\item\label{it:zero} The family $F_q$ is an \'etale chart of $\cM_3$ at $C_{48}$. Near $q=0$, the zero locus of $12\nu$ is $S$, and every irreducible analytic germ at $0$ on which $\nu$ takes torsion values is contained in $S$.
\end{enumerate}
\end{theorem}

\begin{corollary}\label{cor:component}
The closure $\cZ\subset M_3$ of the image of $S$ is an irreducible component of the torsion locus of $\nu$, with generic Mumford--Tate group $\GSp_6$. Its general member is a curve $\sum_{k=1}^4c_kL_k^4=0$, where $L_1,L_2,L_3$ are linearly independent linear forms, $L_4=L_1+L_2+L_3$ and $\sum_{k=1}^4c_k^{-1}=0$.
\end{corollary}

\begin{remark}\label{rem:torsion-six}
During the revision of this paper, the author's GPT-powered Dot agent Luma pointed out that the factor $12$ in Theorem~\ref{thm:main}\eqref{it:torsion} can be replaced by $6$ using only elementary methods. We invite the readers to verify this by hand. \emph{Hint:} By Corollary~\ref{cor:order}, it suffices to work at $C_{48}$. Which factor of $1+X+\cdots+X^{11}$ can be omitted in the proof of Lemma~\ref{lem:central}, given that neither $i$ nor $-i$ is an eigenvalue of $g^*$ on $\Lambda^3 H^1(C_{48},\C)$?
\end{remark}

This theorem implies that in genus $3$, the finite list of Kerr--Tayou in \cite{KerrTayou} contains a component other than the hyperelliptic locus. By Theorem~\ref{thm:main}\eqref{it:MT} and the Torelli theorem, a very general curve in $S$ has no nontrivial automorphisms, and its Jacobian has endomorphism ring $\Z$. The symmetry used in our proof of torsion acts nontrivially on the base $S$. Indeed, the transformation $\psi$ in \eqref{eq:psi} fixes only the origin, so the isomorphisms $C_{\psi(q)}\to C_q$ relate distinct fibers for $q\ne0$ and specialize at $q=0$ to an automorphism of $C_{48}$ of order $12$.

\subsection{Criteria for Betti constancy}
Our second main theorem concerns arbitrary normal functions. Let now $S$ be any connected complex manifold, and let $\nu$ be a normal function on $S$ with values in the intermediate Jacobians of a polarized variation $V$ of Hodge structure of weight $-1$. We say that $\nu$ is \emph{flat} if locally it can be lifted to a flat section of $V_\C$. Equivalently, its full infinitesimal invariant in the sense of Griffiths \cite{Griffiths} vanishes (Definition~\ref{def:full} and Lemma~\ref{lem:flatlift}). We say that $\nu$ is \emph{Betti constant} if its \emph{Betti map}, i.\,e.\ $\nu$ viewed locally as a map to the fixed real torus $V_\R/V_\Z$, is locally constant. The following theorem gives general criteria for torsionness and Betti constancy for general normal functions.

\begin{theorem}\label{thm:introbetti}
Let $\nu$ be a flat normal function on $S$.
\begin{enumerate}
\item For every $s\in S$ there is an integer $r_0(s)$, depending only on the variation near $s$, such that $\nu$ is Betti constant if and only if the derivatives of orders $1,\dots,r_0(s)$ of its Betti map vanish at $s$. In this case, for every integer $N\ge1$, $N\nu(s)=0$ implies $N\nu=0$ on $S$.
\item Suppose that a finite group $G$ acts on the variation near a point $s_0\in S$, fixing $s_0$, and that $\nu$ is $G$-equivariant. If $G$ has no nonzero invariants in $V_{s_0}$, then $|G|\,\nu=0$ on $S$.
\item If $S$ is a smooth quasi-projective variety, then $\nu$ is Betti constant, and for some integer $N\ge1$ the normal function $N\nu$ is given by a global flat section of $V_\C$. In particular, $\nu$ is torsion if $V_\C$ has no nonzero global flat section.
\end{enumerate}
\end{theorem}

\begin{remark}\label{rem:betti-converses}
Torsionness implies Betti constancy implies flatness, but the converses fail in general: For the elliptic curves $\C/(\Z+\Z\tau)$ over the upper half-plane, the section $z=\sqrt2$ is Betti constant but not torsion, while the section $z=\sqrt{-1}$ is flat but not Betti constant.
\end{remark}

\begin{remark}\label{rem:flatness-essential}
The flatness condition in Theorem \ref{thm:introbetti} is essential in Theorem~\ref{thm:introbetti}(1). Consider the constant family $E\times\Delta\to\Delta$, where $\Delta$ is the unit disc and $E=\C/(\Z+i\Z)$. For each integer $m\ge1$, the section $\nu_m(t)=[t^m]$ is a normal function since Griffiths transversality is automatic in this case. Its Betti map
\[
  \beta_{\nu_m}(t)=(\operatorname{Re} t^m,\operatorname{Im} t^m)\bmod\Z^2
\]
is nonconstant, yet all its derivatives of orders $1,\dots,m-1$ vanish at $0$. Since $m$ is arbitrary and the underlying variation is fixed, no bound $r_0(0)$ depending only on the variation can suffice.
\end{remark}

Back to the normal function $\nu$ in Theorem \ref{thm:main}. Theorem \ref{thm:introbetti}(1) reduces the Betti constancy question to calculating finitely many derivatives at one point. On the surface of Theorem~\ref{thm:main}, for example, two derivatives at $C_{48}$ suffice (Proposition~\ref{prop:twojet}). Theorem~\ref{thm:introbetti}(2) gives an alternative criterion for torsion based on local symmetry, avoiding the computation of Betti derivatives altogether. Theorem~\ref{thm:introbetti}(3) is an analogue of Manin's theorem of the kernel \cite{Manin,Coleman,Chai} for normal functions. For earlier formulations, see \cite[Prop.~11]{KerrPearlstein}, \cite[Thm.~3.6]{Deng} and \cite[\S2.6]{Hain}.

\subsection{Idea of the proof of Theorem~\ref{thm:introbetti}}
For some $s\in S$ take a flat section of $V_\C$ lifting $\nu$ near $s$, and write its value at $s$ as the sum of a real vector and a vector $h\in F^0V_s$. The real vector contributes a constant to the Betti map, so $\nu$ is Betti constant if and only if the flat extension of $h$ stays in $F^0V$ (Theorem~\ref{thm:betti}(2)). Since $F^0V_s$ is finite-dimensional, the holomorphic section $x\mapsto h\bmod F^0V_x$ vanishes identically near $s$ if and only if its derivatives of orders $1,\dots,r_0(s)$ vanish at $s$ (Lemma~\ref{lem:Kstab}(1)). Equivalently, the derivatives of the Betti map of $\nu$ of those same orders vanish at $s$ (Theorem~\ref{thm:finitejet}). In~(2), the sum of the translates of the flat lift under $G$ is a flat lift of $|G|\,\nu$ which is $G$-invariant, hence zero. In~(3), the obstruction given by $h$ is invariant under monodromy, and the theorem of the fixed part shows that it vanishes. The proofs are given in Theorems~\ref{thm:betti}, \ref{thm:finitejet}, \ref{thm:symmetry} and~\ref{thm:kernel}.

\subsection{Idea of the proof of Theorem~\ref{thm:main}}
\emph{A criterion for flatness.} Near $C_{48}$ the period matrix $T$ is determined by its $6$ independent entries, which give local coordinates of the family~\eqref{eq:Fq} (Proposition~\ref{prop:periods}(1)). Pairing a local lift of $\nu$ with a holomorphic three-form on the Jacobian gives, after normalization, a scalar function of $T$ called the \emph{potential}~\eqref{eq:normpot}. By results of Hain \cite{Hain} and of Cl\'ery, Faber and van der Geer \cite{CFvdG}, the potential satisfies a second-order differential equation (Proposition~\ref{prop:source}). The restriction of $\nu$ to a surface is flat if and only if some solution of this equation vanishes along the surface together with all six first derivatives in the period coordinates (Lemma~\ref{lem:dictionary}).

\emph{Finding the surface.} In Corollary~\ref{cor:ambient} we identify the solution $\Psi_0$ of Theorem~\ref{thm:local} with the normalized Ceresa potential of a lift of $12\nu$. On the surface we seek, all six first derivatives of $\Psi_0$ in the period coordinates vanish. Differentiating these identities along the surface shows that its tangent plane at each point lies in the kernel of the Hessian of $\Psi_0$, the matrix of its second derivatives. At any one point we may take the Hessian to be the middle catalecticant~\eqref{eq:Cat} of the quartic (Lemma~\ref{lem:lines}), and its rank must then be at most $4$. Imposing also the vanishing of the cubic Dixmier invariant~\eqref{eq:I3} gives a smooth surface $S$ near $C_{48}$ whose tangent planes are precisely the kernels of the catalecticants (Propositions~\ref{prop:surface} and~\ref{prop:chart}). Restricting these two conditions to Picard curves recovers the family in part~\eqref{it:picard} (\S\ref{sss:picard-branch}).

\emph{From flatness to torsion.} At each point $x$ of $S$ near $C_{48}$, the set of solutions to the second-order differential equation (Proposition~\ref{prop:source}) with the prescribed value, first derivatives and Hessian at $x$ is an affine line $\cA_x$ (Definition~\ref{def:lines} and Lemma~\ref{lem:lines}). The key step is to show that all the lines $\cA_x$ pass through a common point $\Psi_0$ (Theorem~\ref{thm:local}). Since $\Psi_0$ and all six of its first derivatives vanish along $S$ near $C_{48}$, Lemma~\ref{lem:dictionary} gives a single flat lift of $\nu$ on the whole surface germ (Proposition~\ref{prop:restricted}).

The order-$12$ symmetry~\eqref{eq:psi} preserves the surface germ and moves every point other than $C_{48}$. Since the same flat lift represents $\nu$ along the entire orbit of each point, equivariance makes each of its twelve translates a lift of $\nu$ on the germ (Lemma~\ref{lem:symmetry}). Their sum is an invariant flat lift of $12\nu$. It vanishes at $C_{48}$ because the symmetry fixes no nonzero vector there (Lemma~\ref{lem:central}), and hence vanishes on the whole germ by flatness. This is the argument of Theorem~\ref{thm:introbetti}(2). It follows by analytic continuation that $12\nu=0$ on all of $S$ (\S\ref{ss:torsion}).

\emph{The exact local zero locus.} We now use the prescribed Hessian of $\Psi_0$. Let $\Phi$ be the normalized potential of a lift of $12\nu$ anchored at $C_{48}$ (Definition~\ref{def:anchored}). Since $12\nu$ vanishes on $S$, both $\Phi$ and $d\Phi$ vanish along the surface germ (Corollary~\ref{cor:vanishing}). The first two derivatives of the period matrix along the auxiliary curve $\Gamma\subset S$ of Proposition~\ref{prop:periods}(2) show that these vanishing conditions determine the solution uniquely (Proposition~\ref{prop:twojet}). Hence $\Phi=\Psi_0$ (Corollary~\ref{cor:ambient}). Since $\Psi_0\in\cA_0$, the Hessian of $\Phi$ at $0$ is the catalecticant of $F_0$ and has rank four. Thus four first derivatives of $\Phi$ already cut out $S$ locally, and the zero locus of $12\nu$, given by $\Phi=d\Phi=0$, is exactly $S$ near $0$ (Proposition~\ref{prop:zerolocus}).

\emph{Hodge genericity.} The Jacobian of $C_{48}$ has complex multiplication, so its Hodge group is a torus (Lemma~\ref{lem:centralHodge}). The first two derivatives of $T$ along $\Gamma$ at $C_{48}$ give elements in $\mathfrak{sp}_6(\C)$. Decomposing these elements under the action of the torus and adjoining their complex conjugates gives six matrices that generate $\mathfrak{sp}_6(\C)$ (Lemmas~\ref{lem:gammaelements} and~\ref{lem:generation}). Hence the generic Mumford--Tate group of $H^1$ over $S$ is $\GSp_6$ (Corollary~\ref{cor:MT}).

\subsection{Related work}
\emph{Ceresa classes.} Beauville \cite{Beauville} exhibited a smooth plane quartic whose Ceresa cycle has torsion image in the intermediate Jacobian. For the same quartic, Beauville and Schoen \cite{BeauvilleSchoen} proved that the Ceresa cycle is torsion modulo algebraic equivalence. Qiu and Zhang \cite{QiuZhang} and Laga and Shnidman \cite{LagaShnidman1,LagaShnidman2} gave criteria for torsion in the Chow group; see also \cite{BDDS} for covers of curves, and \cite{GrossSchoen,ZhangGS} for the closely related modified diagonal cycle. Our results concern only the Abel--Jacobi image. Torsion in the Chow group requires further input, such as the injectivity of Abel--Jacobi maps predicted by Bloch and Beilinson \cite{Bloch,Beilinson}.

\emph{The torsion locus.} Pirola and Zucconi proved that the hyperelliptic locus is the only irreducible closed subvariety of $M_g$ of dimension at least $2g-1$ on which $\nu$ is torsion \cite{PirolaZucconi}. Gao and Zhang proved a height inequality for Ceresa cycles outside a proper closed subset of $M_g$, the Betti stratum \cite{GaoZhang}. This stratum contains every positive-dimensional component of the torsion locus, in particular our $\cZ$ in Corollary \ref{cor:component}.

\emph{Infinitesimal invariants and Betti maps.} The infinitesimal invariant of a normal function goes back to Griffiths \cite{Griffiths} and was refined by Green \cite{Green,GreenLNM}; see also \cite{KerrPearlstein,GreenGriffithsSing}. For Ceresa cycles it was studied in \cite{CollinoPirola,Pirola,Raviolo,Deng,Hain}. Betti maps come from the study of sections of abelian schemes \cite{ACZ,CMZ,GaoBetti} and are a basic tool in Diophantine geometry \cite{GaoHabegger,DGH}; for normal functions see \cite{Hain13,Hain,GaoZhang}. Gao and Zhang computed the generic rank of the Betti map of any admissible normal function \cite{GaoZhangRank}.

\emph{Symmetry.} Hain \cite[Lemma~3.5 and Propositions~7.1 and~8.7]{Hain} used the automorphisms of the Klein quartic to show that the Ceresa normal function has maximal rank there. The same argument gives rank four at $C_{48}$ (Remark~\ref{rem:hain-rank}). In our proof, flatness on the surface germ allows us to use the order-$12$ symmetry fixing $C_{48}$ to deduce torsion throughout the germ (Theorem~\ref{thm:torsionlocal}).

\smallskip\noindent\emph{Organization.} Section~\ref{sec:local} proves Theorem~\ref{thm:introbetti} and can be read independently of the other sections. Section~\ref{sec:setup} treats the potential, and Section~\ref{sec:slice} the family $F_q$. Theorem~\ref{thm:main} and Corollary~\ref{cor:component} are proved in Sections~\ref{sec:proof} and~\ref{sec:hodge}, except for part~\eqref{it:picard} of the theorem, which is proved in \S\ref{sss:picard-branch}. The \hyperref[app:proofs]{appendix} contains the remaining proofs (\S\S\ref{ss:app-source}--\ref{ss:app-chart}) and describes the exact-arithmetic certificate (\S\ref{ss:app-certificate}). We work over $\C$, and analytic statements on $\cM_3$ refer to small open sets in \'etale charts of the moduli stack.

\subsection*{Acknowledgments and AI disclosure}
The author thanks ICERM and the organizers of the workshop \emph{The Ceresa Cycle in Arithmetic and Geometry}, held at Brown University on May~13--17, 2024. While attending the workshop, the question of whether one could find curves with trivial automorphism group and torsion Ceresa cycle was raised. This paper grew out of that question and addresses it for the primitive Abel--Jacobi image.

The author proposed the method using the infinitesimal invariant of the Ceresa normal function and its relation to the Betti map. He chose $C_{48}$ as the base point and used the vanishing of the infinitesimal invariant to identify the family in Theorem~\ref{thm:main}. ChatGPT~6-Astra worked out most of the technical details. The author used Claude Opus~5.5 and Gemini~4 Carbon to proofread the manuscript and improve the exposition. He has reviewed and revised the entire manuscript, fully understands the arguments, and takes full responsibility for the accuracy and readability of the paper.

The computational verification packages described in \S\ref{ss:app-certificate} are available on the author's \href{https://sites.google.com/view/haohuadeng/research?authuser=0}{research page}~\cite{DengResearch}.

\section{Normal functions, Betti maps, and infinitesimal invariants}\label{sec:local}

We introduce normal functions and their local properties in this section, and we will prove Theorem~\ref{thm:introbetti}. Throughout this section $S$ is a connected complex manifold and $(V_\Z,F^\bullet,\nabla,\ip{\cdot}{\cdot})$ is a $\bZ$-PVHS of weight $-1$ on $S$ and $\cV=V_\Z\otimes\cO_S$. For $s\in S$ we consider
\begin{equation}\label{eq:FsJs}
  F_s=F^0V_s\subset V_s,\ J_s=V_s/(F_s+V_{\Z,s}).
\end{equation}
 A \emph{normal function} is a holomorphic section $\nu$ of $J(\cV)=\cV/(F^0\cV+V_\Z)$ whose local holomorphic lifts $\tilde\nu$ satisfy $\nabla\tilde\nu\in F^{-1}\cV\otimes\Omega^1$ \cite{GriffithsPeriodsIII,Zucker}, \cite[\S7.1.2]{VoisinII}. Here by a local holomorphic lift of $\nu$ we mean a local section $\tilde\nu$ of $\cV$ over a contractible open subset of $S$ lifting $\nu$. 
 \begin{remark}
     In the rest of the paper, by a \emph{chart} of $S$ we shall mean a contractible open submanifold of $S$.
 \end{remark}
 
 The following two lemmas on the properties of normal functions are instructive.

\begin{lemma}\label{lem:realsplit}
For every $s\in S$, $V_s=V_{\C,s}=V_{\R,s}\oplus F_s$ as real vector spaces, and locally around $s\in S$ the projection 
\[P_x\colon V_{\C,x}\to V_{\R,x}, \ x\in S \ \text{near} \ s\] 
depends real-analytically on $x$. Moreover, $[v]_x\mapsto P_x(v)\bmod V_\Z$ gives an isomorphism $J_x\cong V_\R/V_\Z$ of smooth manifolds.
\end{lemma}

\begin{proof}
This is the description of the intermediate Jacobian of a Hodge structure of weight $-1$ as a real torus \cite[\S12.1.1]{VoisinI}.
\end{proof}

\begin{lemma}\label{lem:lattice}
Let $U$ be a chart, $Y\subset U$ connected and $\lambda\colon Y\to V_\C$ continuous with $\lambda(y)\in F_y+V_\Z$ for all $y\in Y$. Then there is $\ell\in V_\Z$ with $\lambda(y)-\ell\in F_y$ for all $y\in Y$.
\end{lemma}

\begin{proof}
Note that $(F_y+V_\Z)\cap V_\R=V_\Z$, hence $y\mapsto P_y(\lambda(y))$ is continuous with values in $V_\Z$, hence a constant $\ell$, and $\lambda(y)-\ell\in\ker P_y=F_y$.
\end{proof}

\subsection{The flat germ}\label{ss:flatgerm}
For the $\Z$-PVHS $(V_\Z,F^\bullet,\nabla,\ip{\cdot}{\cdot})$, the following definition evaluates how far it is from being flat near $s\in S$.
\begin{definition}\label{def:flatgerm}
The \emph{flat germ} of the variation at $s\in S$ is the subspace $K_s\subset F_s$ of all vectors whose flat extension is a section of $F^0\cV$ near $s$, and its dimension is called the \emph{flat rank} of the variation at $s\in S$.
\end{definition}

\begin{lemma}\label{lem:flatgerm}
\begin{enumerate}
\item If $U$ is a contractible open neighborhood of $s$, then $K_s=\bigcap_{x\in U}F_x$.
\item The spaces $K_s$ for $s\in S$ are the fibers of a local subsystem $K\subset V_\C$, the largest one contained in $F^0\cV$. In particular, the flat rank does not depend on the choice of $s$.
\item $h\mapsto\operatorname{Im}h$ is an $\R$-linear isomorphism $F_s\to V_{\R,s}$. In particular $K_s\cap V_{\R,s}=0$, and $F_s/K_s\cong V_{\R,s}/\operatorname{Im}K_s$.
\end{enumerate}
\end{lemma}

\begin{proof}
For $h\in V_\C$ the section $x\mapsto h\bmod F_x$ of $\cV/F^0\cV$ over $U$ is holomorphic, so it vanishes on $U$ if it vanishes near $s$. This proves both (1) and (2). (3) follows from the facts that the map $\operatorname{Im}\colon V_s\to V_{\R,s}$ is surjective with kernel $V_{\R,s}$, and $F_s$ is a complement of $V_{\R,s}$.
\end{proof}

\begin{remark}
The flat rank is an invariant of the $\Z$-PVHS $(V_\Z,F^\bullet,\nabla,\ip{\cdot}{\cdot})$, and for any connected complex submanifold $Y\subset S$ containing $s\in Y\subset S$, the flat rank of $(V_\Z,F^\bullet,\nabla,\ip{\cdot}{\cdot})|_Y$ is greater than or equal to the flat rank of $(V_\Z,F^\bullet,\nabla,\ip{\cdot}{\cdot})$ at $s$.
\end{remark}

\subsection{The infinitesimal invariant}\label{ss:infinv}
We use the full infinitesimal invariant introduced by Griffiths \cite{Griffiths}. Green \cite{Green,GreenLNM} studied its image in the associated graded complex and gave conditions under which the vanishing of this more readily computable invariant is equivalent to the vanishing of the full invariant \cite[\S\S2.6--2.7, Prop.~2.5]{Hain}. We follow Kerr and Tayou \cite{KerrTayou} in calling a normal function with vanishing full invariant \emph{flat}.
\begin{definition}\label{def:full}
Let $\nu$ be a normal function on $S$. Its \emph{full infinitesimal invariant} $\dfull(\nu)$ is the section of the sheaf
\[
  \ker\bigl(\nabla\colon F^{-1}\cV\otimes\Omega^1_S\to F^{-2}\cV\otimes\Omega^2_S\bigr)\big/\nabla(F^0\cV)
\]
given locally by the class of $\nabla\tilde\nu$ for any holomorphic lift $\tilde\nu$, and we call $\nu$ \emph{flat} if $\dfull(\nu)=0$. A \emph{flat lift of $\nu$ at $s$} is a vector $c\in V_s$ whose flat extension $\tilde c$ satisfies $\nu=[\tilde c]$ near $s$.\label{def:flatlift}
\end{definition}

\begin{lemma}\label{lem:identity}
A normal function vanishes identically on a connected complex manifold $S$ if and only if it vanishes on a chart of $S$.
\end{lemma}

\begin{proof}
It is enough to show the vanishing locus is open and closed. Let $A$ be the interior of the zero locus. If $y\in\bar A$, choose a chart $B\ni y$ with a holomorphic lift $\tilde\mu$ and a component $A'$ of $A\cap B$. Lemma~\ref{lem:lattice} gives $\ell\in V_\Z$ with $\tilde\mu-\ell\in F^0$ on $A'$, so the section $\tilde\mu-\ell\bmod F^0$ of $\cV/F^0\cV$ vanishes on $B$. Hence $A$ is open and closed.
\end{proof}

\begin{lemma}\label{lem:flatlift}
Let $\nu$ be a normal function on $S$.
\begin{enumerate}
\item The following are equivalent: (a) $\nu$ has a flat lift at some point; (b) $\nu$ has a flat lift at every point; (c) the germ of $\dfull(\nu)$ vanishes at some point; (d) $\nu$ is flat.
\item Let $\nu$ be flat. The flat lifts of $\nu$ at $s$ form a coset of $K_s+V_{\Z,s}$ in $V_s$, and parallel transport along any path from $s$ to $s'$ maps the flat lifts at $s$ onto the flat lifts at $s'$.
\end{enumerate}
\end{lemma}

\begin{proof}
Let $U$ be a chart and $\tilde\nu$ a holomorphic lift of $\nu$ on $U$. If $c\in V_\C$ is a flat lift at a point of $U$, the normal function $x\mapsto\nu(x)-[c]_x$ on $U$ vanishes on a nonempty open set hence on all of $U$ by Lemma \ref{lem:identity}. So $c$ is a flat lift at every point of $U$; Lemma~\ref{lem:lattice} gives $\ell\in V_\Z$ such that $f=\tilde\nu-c-\ell$ is a section of $F^0\cV$, and $\nabla\tilde\nu=\nabla f$ on $U$. Conversely, if $\nabla\tilde\nu=\nabla f$ near $x\in U$ for a section $f$ of $F^0\cV$, then $\tilde\nu-f$ is flat near $x$, and its value at $x$ is a flat lift at $x$. As $S$ is connected, this proves (1) and the second assertion of (2). If $c$ and $c'$ are flat lifts at $s$, Lemma~\ref{lem:lattice} applied to $c'-c$ on a chart gives $\ell\in V_\Z$ with $c'-c-\ell\in F_x$ for all $x$ near $s$, i.e. $c'-c-\ell\in K_s$; conversely $c+k+\ell$ is a flat lift for $k\in K_s$, $\ell\in V_{\Z,s}$.
\end{proof}

\subsection{The Betti map}\label{ss:betti}
In this section we introduce the Betti map which underlies the real analytic structure of a normal function. 

Over a chart $U$ with any chosen holomorphic lift $\tilde\nu$, the \emph{Betti map} of $\nu$ is defined as
\[\beta_\nu(x):=P_x(\tilde\nu(x))\bmod V_\Z.\]
By Lemma~\ref{lem:realsplit} it is real-analytic and corresponds to $\nu(x)$ under $J_x\cong V_\R/V_\Z$. We say $\nu$ is \emph{Betti constant locally around $s$} if $\beta_\nu$ is constant on some chart containing $s$, and \emph{Betti constant} if this holds for every $s\in S$. By Lemma~\ref{lem:flatlift}(2), since parallel transport preserves real flat lifts, if $S$ is connected then Betti constancy locally around any point $s\in S$ implies Betti constancy on $S$ (see Theorem~\ref{thm:betti}(1)--(2)).
If $c$ is any flat lift, then $\beta_\nu(x)=P_x(c)\bmod V_\Z$, which may still depend on $x$. The next theorem isolates the part of $c$ responsible for this.

\begin{theorem}\label{thm:betti}
Suppose $\nu$ is flat and $s\in S$. Let $c$ be a flat lift of $\nu$ at $s\in S$, and write $c=c_\R+h$ with $c_\R=P_s(c)\in V_{\R,s}$ and $h\in F_s$.
\begin{enumerate}
\item The class of $h$ in $F_s/K_s$ does not depend on $c$. Under the isomorphism of Lemma~\ref{lem:flatgerm}(3) it corresponds to the class of $\operatorname{Im}c$ in $V_{\R,s}/\operatorname{Im}K_s$, and these classes, for varying $s$, form a flat section of the local system $V_\R/\operatorname{Im}K$ on $S$. In particular, $h\in K_s$ holds at every point if it holds at one.
\item On a chart containing $s$, $\beta_\nu(x)=c_\R+P_x(h)\bmod V_\Z$. Hence $\nu$ is Betti constant if and only if $h\in K_s$, in which case $c_\R$ is a flat lift of $\nu$ at $s$.
\item If $\nu$ is Betti constant and $N\nu(s)=0$ for an integer $N\ge1$, then $N\nu=0$ on $S$.
\end{enumerate}
\end{theorem}

\begin{proof}
By Lemma~\ref{lem:flatlift}(2), any flat lift at $s$ can be written as $c+k+\ell$ with $k\in K_s\subset F_s$ and $\ell\in V_{\Z,s}$, thus $P_s(c+k+\ell)=c_\R+\ell$ and the component in $F_s$ is $h+k$. As $c_\R$ is real, $\operatorname{Im}c=\operatorname{Im}h$. Hence (1) follows from the facts that parallel transport preserves flat lifts (Lemma~\ref{lem:flatlift}(2)) and $K_s$ is a sub-local system (Lemma~\ref{lem:flatgerm}(2)). For (2), the formula follows from $\nu=[\tilde c]$. If $h\in K_s$, then $P_x(h)=0$ for all $x$ in the chart (Lemma~\ref{lem:flatgerm}(1)). Conversely, if $\beta_\nu$ is constant near $s$, then $x\mapsto P_x(h)$ is continuous with values in $V_\Z$ and vanishes at $s$, so $h\in\ker P_x=F_x$ for all $x$ near $s$, i.e. $h\in K_s$. (3) By (2), $Nc_\R$ is a flat lift of $N\nu$ at $s$, and $Nc_\R\in V_{\Z,s}$ because $N\nu(s)=0$ (Lemma~\ref{lem:realsplit}). So $N\nu=0$ near $s$ and (3) follows from Lemma~\ref{lem:identity}.
\end{proof}

\subsection{Finite-jet criterion}\label{ss:jets}
By Theorem~\ref{thm:betti}(2), Betti constancy is the condition $h\in K_s$. In this section we introduce a criterion for this condition involving some finite jet conditions at $s$. For $r\ge0$ denote
\[
  K^{(r)}_s=\{h\in F_s:\ \text{the section } x\mapsto h\bmod F_x \text{ of } \cV/F^0\cV \text{ vanishes to order at least } r+1 \text{ at } s\}.
\]
Clearly $K^{(0)}_s=F_s$, and we have the following lemma:

\begin{lemma}\label{lem:Kstab}
\begin{enumerate}
\item $K^{(0)}_s\supset K^{(1)}_s\supset\dots\supset K_s$, and there is a smallest integer $r_0(s)$ with $K^{(r)}_s=K_s$ for all $r\ge r_0(s)$. It depends only on the germ of the variation at $s$.
\item $F^rV_s\subset K^{(r)}_s$ for every $r\ge0$.
\end{enumerate}
\end{lemma}

\begin{proof}
Clearly we have
\[K_s\subset \bigcap_{r\geq 0}K_s^{(r)}=:K^{(\infty)}_s.\] 
For $h\in K^{(\infty)}_s$ the holomorphic section $x\mapsto h\bmod F_x$ has vanishing Taylor series at $s$, so it vanishes near $s$ and $h\in K_s$; this implies (1). Part (2) follows from Griffiths transversality.
\end{proof}

\begin{theorem}\label{thm:finitejet}
Let $\nu$ be flat, let $s$, $c$, $h$ be as in Theorem~\ref{thm:betti} and let $r\ge r_0(s)$. The following are equivalent: 
\begin{enumerate}
\item[(a)] $\nu$ is Betti constant; 
\item[(b)] the section $x\mapsto h\bmod F_x$ of $\cV/F^0\cV$ vanishes to order at least $r+1$ at $s$; 
\item[(c)] the partial derivatives of orders $1,\dots,r$ of the Betti map $\beta_\nu$ vanish at $s$. 
\end{enumerate}
Moreover, if $N\nu(s)=0$ for some integer $N\ge1$, then $x\mapsto Nh\bmod F_x$ is the unique holomorphic lift of $N\nu$ to $\cV/F^0\cV$ around $s$ and vanishing at $s$.
\end{theorem}

\begin{proof}
(a)$\Leftrightarrow$(b) is Theorem~\ref{thm:betti}(2) with $K_s=K^{(r)}_s$. (b)$\Leftrightarrow$(c): by Lemma~\ref{lem:realsplit}, $v\bmod F_x\mapsto P_x(v)$ is a real-analytic isomorphism from $\cV/F^0\cV$ to the trivial bundle with fiber $V_\R$ over a chart, and $\beta_\nu(x)=c_\R+P_x(h)\bmod V_\Z$ with $P_s(h)=0$ by Theorem~\ref{thm:betti}(2). If $N\nu(s)=0$, then $Nc_\R\in V_\Z$ because $\nu(s)=[c_\R]_s$, so $N\nu=[N\tilde c]=[Nh]$ near $s$. Two holomorphic lifts of $N\nu$ to $\cV/F^0\cV$ differ by the class of a constant $\ell\in V_\Z$ (Lemma~\ref{lem:lattice}), and $\ell=0$ if both vanish at $s$, because $V_\Z\cap F_s=0$.
\end{proof}


\subsection{Local and global criteria for Betti constancy and torsionness}\label{ss:symmetry}
In this section we will provide two further criteria for Betti constancy and torsionness, using local and global properties of the $\bZ$-PVHS $(V_\Z,F^\bullet,\nabla,\ip{\cdot}{\cdot})$ over $S$.

Let $s_0\in S$ and $U_0$ be a chart containing $s_0$. Suppose there is a finite group $G$ acting on $U_0$ by holomorphic automorphisms fixing $s_0$, and we have isomorphisms $V_{\Z,x}\to V_{\Z,gx}$ for $x\in U_0$ compatible with the group law on each fiber, parallel transport, the polarization and the Hodge filtrations. This means under the flat trivialization over $U_0$, there is a representation $G\to \GL(V_\Z)$, $g\mapsto g_\sharp$, such that for every $g\in G$ we have $g_\sharp F_x=F_{gx}$; in particular $g_\sharp$ preserves $F_{s_0}$ and $K_{s_0}$. We say a normal function $\nu$ on $S$ is \emph{equivariant near $s_0$} if $\nu(gx)=g_\sharp\nu(x)$ for $x\in U_0$. 

\begin{theorem}\label{thm:symmetry}
Let $\nu$ be a flat normal function on $S$ which is equivariant near $s_0$.
\begin{enumerate}
\item If $(F_{s_0}/K_{s_0})^G=0$, then $\nu$ is Betti constant.
\item If $V_{s_0}^G=0$, then $|G|\,\nu=0$ on $S$.
\end{enumerate}
\end{theorem}

\begin{proof}
If $c$ is a flat lift at $s_0$, it is a flat lift at every point of $U_0$ by Lemma~\ref{lem:flatlift}(2), and so is $g_\sharp c$, since $[g_\sharp c]_x=g_\sharp\nu(g^{-1}x)=\nu(x)$ for $x\in U_0$. Since $g_\sharp$ preserves $V_\R$ and $F_{s_0}$, the decomposition of $g_\sharp c$ is $g_\sharp c_\R+g_\sharp h$, and Theorem~\ref{thm:betti}(1) gives $g_\sharp h\equiv h\bmod K_{s_0}$. So the class of $h$ lies in $(F_{s_0}/K_{s_0})^G=0$, then (1) follows from applying Theorem~\ref{thm:betti}(2). (2) $\sum_gg_\sharp c\in V_{s_0}^G=0$ is a flat lift of $|G|\,\nu$ at $s_0$, so $|G|\,\nu=0$ near $s_0$; apply Lemma~\ref{lem:identity}.
\end{proof}

\begin{remark}
    In Theorem \ref{thm:symmetry}, if $\nu$ satisfies (1) but not (2), $\nu$ is Betti constant but not necessarily torsion. On the other hand, once $\nu$ is Betti constant (for instance by (1) at $s_0$), Theorem~\ref{thm:betti}(3) reduces global torsionness on $S$ to checking that $\nu(s)$ is torsion at any single point $s\in S$ (for example via a finite group fixing $s$ alone).
\end{remark}

Theorem \ref{thm:symmetry} only uses the local symmetric structure of the normal function $\nu$; it does not use the algebraic structure of $S$ and hence can be applied to any connected complex manifold. Next we assume $S$ is a smooth connected quasi-projective variety. Let $V^\fix_\Z$ be the group of global flat sections of $V_\Z$, and similarly define $V^\fix_\Q$, $V^\fix_\R$, $V^\fix_\C$. By the theorem of the fixed part \cite[4.1.2]{DeligneII} and \cite[Thm.~7.22]{Schmid}, the Hodge components of a global flat section of $V_\C$ are flat. This implies $V^\fix_\Z$ carries an isotrivial $\Z$-PVHS of weight $-1$ with $F^0V^\fix_\C=V^\fix_\C\cap F_x$ for every $x\in S$; in particular $F^0V^\fix_\C\subset K_x$. For $w\in V^\fix_\C$ the class $[w]$ gives a normal function on $S$ associated to $(V_\Z,F^\bullet,\nabla,\ip{\cdot}{\cdot})$. We call these normal functions \emph{constant}. 

\begin{remark}
    A Betti constant normal function is \emph{not} necessarily constant, as constancy requires a global flat lift $w\in V^\fix_\C$.
\end{remark}

\begin{theorem}\label{thm:kernel}
For a normal function $\nu$ on a smooth connected quasi-projective variety $S$, the following are equivalent: (a) $\nu$ is flat; (b) $\nu$ is Betti constant; (c) $N\nu$ is constant for some integer $N\ge1$.
\end{theorem}

\begin{proof}
Fix $s\in S$, and let $\Gamma$ be the monodromy group acting on $V_s$, so that $V^\fix_\C=V_s^\Gamma$. We first show (c)$\Rightarrow$(b)$\Rightarrow$(a). Let $N\nu=[w]$ with $w\in V^\fix_\C$. Since $V^\fix_\C=V^\fix_\R\oplus F^0V^\fix_\C$, we may assume $w\in V^\fix_\R$. On a chart with a holomorphic lift $\tilde\nu$, Lemma~\ref{lem:lattice} gives $\ell\in V_\Z$ with $N\tilde\nu-w-\ell\in F^0$, so $(w+\ell)/N$ is a real flat lift of $\nu$, and $\nu$ is Betti constant thus flat (\S\ref{ss:betti}).

(a)$\Rightarrow$(b). Let $c=c_\R+h$ be a flat lift at $s$. By Theorem~\ref{thm:betti}(1) the class of $\operatorname{Im}c$ in $V_{\R,s}/\operatorname{Im}K_s$ is monodromy invariant. The subspace $\operatorname{Im}K_s$ is $\Gamma$-stable and has a $\Gamma$-stable complement $R$ in $V_{\R,s}$, because the monodromy representation is semisimple \cite[4.2.6]{DeligneII}, \cite[Thm.~7.25]{Schmid}. The component of $\operatorname{Im}c$ in $R$ is $\Gamma$-invariant and lies in $V^\fix_\R$. But $F^0V^\fix_\C\subset K_s$, hence $V^\fix_\R=\operatorname{Im}F^0V^\fix_\C\subset\operatorname{Im}K_s$, and this component is zero. So $\operatorname{Im}h=\operatorname{Im}c\in\operatorname{Im}K_s$, and $h\in K_s$ by Lemma~\ref{lem:flatgerm}(3). Now apply Theorem~\ref{thm:betti}(2).

(b)$\Rightarrow$(c). Let $c\in V_{\R,s}$ be a real flat lift at $s$. By Lemma~\ref{lem:flatlift}(2) and Lemma~\ref{lem:flatgerm}(3) the real flat lifts at $s$ are the vectors $c+\ell$ with $\ell\in V_{\Z,s}$, so $\gamma c-c\in V_{\Z,s}$ for all $\gamma\in\Gamma$. Choose $\gamma_1,\dots,\gamma_n\in\Gamma$ with $\bigcap_j\ker(\gamma_j-1)=V_s^\Gamma$. The map $L\colon V_{\R,s}\to V_{\R,s}^n$, $L(v)=(\gamma_jv-v)_j$, is defined over $\Q$ and has kernel $V^\fix_\R$, and $L(c)\in V_{\Z,s}^n$. So $L(c)=L(q)$ for some $q\in V_{\Q,s}$, and $c=w+q$ with $w\in V^\fix_\R$. If $Nq\in V_{\Z,s}$, then $Nw$ is a flat lift of $N\nu$ at $s$, so $N\nu=[Nw]$ near $s$, hence on $S$ by Lemma~\ref{lem:identity}.
\end{proof}
\begin{remark}
    In the case the flat rank of $(V_\Z,F^\bullet,\nabla,\ip{\cdot}{\cdot})$ is $0$, or equivalently $K_s\equiv 0$, Theorem \ref{thm:kernel} implies that on a smooth connected quasi-projective variety $S$, $\nu$ is flat if and only if it is torsion.
\end{remark}

\section{The Ceresa potential in genus three}\label{sec:setup}

In this section $\nu$ is the primitive Ceresa normal function in genus three, and we replace it by a scalar function of the period matrix. The vanishing of $N\nu$ becomes the vanishing of a potential $\Phi$ together with $d\Phi$ (Corollary~\ref{cor:vanishing}). The potential satisfies a linear differential equation whose right-hand side is known (Proposition~\ref{prop:source}), and the solutions of this equation form an affine space over a $14$-dimensional space $\Pi$ of polynomials (Proposition~\ref{prop:homog}).

\subsection{Symmetric matrices and plane quartics}\label{ss:invariants}
We write $X=(X_1,X_2,X_3)$ for homogeneous coordinates on $\mathbb P^2$, $\xi\in\C^3$ for the argument of a quartic form, and $\zeta=e^{2\pi\bfi/12}$, $\bfi=\zeta^3$, $\zeta_3=\zeta^4$.

\smallskip\noindent\emph{Symmetric matrices.} A symmetric $3\times3$ matrix $Z$ is identified with the vector
\[
  (Z_{11},Z_{12},Z_{13},Z_{22},Z_{23},Z_{33})\in\C^6 .
\]
We write $e_1,\dots,e_6$ for the standard basis of $\C^6$, $E_1,\dots,E_6$ for the corresponding symmetric matrices, and
\begin{equation}\label{eq:m}
  m(\xi)=(\xi_1^2,\ \xi_1\xi_2,\ \xi_1\xi_3,\ \xi_2^2,\ \xi_2\xi_3,\ \xi_3^2)^{\tns}
\end{equation}
for the vector of $\xi\xi^{\tns}$.

\smallskip\noindent\emph{The middle catalecticant.} For a quartic form $F$ let $f_{ijkl}=\frac1{24}\partial_i\partial_j\partial_k\partial_lF$ be its coefficient tensor. The \emph{middle catalecticant} of $F$ is the symmetric bilinear form
\begin{equation}\label{eq:CatBilinear}
  \Cat(F)(Z,W)=\sum_{i,j,k,l=1}^3f_{ijkl}\,Z_{ij}W_{kl}
\end{equation}
on $\Sym^2(\C^3)$. We use the same symbol for its Gram matrix in the ordered basis $(E_1,\dots,E_6)$. Its entries are
\begin{equation}\label{eq:Cat}
  \Cat(F)_{(ij),(kl)}=(2-\delta_{ij})(2-\delta_{kl})\,f_{ijkl} .
\end{equation}
For $\xi\in\C^3$, $M\in\GL_3(\C)$ and a linear form $L=\lambda\cdot X$ we have
\begin{align}
  m(\xi)^{\tns}\Cat(F)\,m(\xi)&=F(\xi),\label{eq:CatQuartic}\\
  \Cat\bigl(F(M\,\cdot)\bigr)(Z,W)&=\Cat(F)(MZM^{\tns},MWM^{\tns}),\label{eq:catcong}\\
  \Cat(L^4)(Z,W)&=(\lambda^{\tns}Z\lambda)(\lambda^{\tns}W\lambda).\label{eq:CatPower}
\end{align}

\smallskip\noindent\emph{The cubic invariant.} With $\varepsilon$ the alternating symbol on $\{1,2,3\}$ put
\begin{equation}\label{eq:I3}
  I_3(F)=\sum f_{i_1i_2i_3i_4}\,f_{j_1j_2j_3j_4}\,f_{k_1k_2k_3k_4}\prod_{a=1}^4\varepsilon_{i_aj_ak_a},
\end{equation}
summed over all twelve indices. Then $I_3(F(MX))=(\det M)^4I_3(F)$ for $M\in\GL_3(\C)$, and up to a nonzero factor $I_3$ is the invariant of degree three in Dixmier's system of invariants of ternary quartics \cite{Dixmier}.

\subsection{Conventions and period coordinates}\label{ss:plucker}
Let $C$ be a smooth projective curve of genus $3$ and $H=H^1(C,\C)$. There is a pairing $\ip xy$ which is a fixed nonzero multiple of $\int_Cx\cup y$ (see \eqref{eq:CGpairing}). Consider the lattice
\begin{equation}\label{eq:VZ}
  V_\Z=\bigl(\Lambda^3H_1(C,\Z)/(\vartheta_\Z\wedge H_1(C,\Z))\bigr)(-1),
\end{equation}
where $\vartheta_\Z\in\Lambda^2H_1(C,\Z)$ is the Lefschetz operator. $V_\Z$ has rank $14$ and carries a polarized Hodge structure of weight $-1$. Write $J(V)=V_\C/(F^0V_\C+V_\Z)$ for the corresponding Griffiths intermediate Jacobian. 

Let $(b_1,b_2,b_3,a_1,a_2,a_3)$ be a symplectic basis of $H$ with
\[\ip{b_i}{a_j}=\delta_{ij}, \ \ip{b_i}{b_j}=\ip{a_i}{a_j}=0,\] 
and $\vartheta=\sum_ib_i\wedge a_i$. By Poincar\'e duality $V_\C$ can be identified with the primitive subspace 
\[\Lambda^3_0H=\{x\in\Lambda^3H:\vartheta\wedge x=0\}\]
with $F^pV=\Lambda^3_0H\cap F^{p+2}\Lambda^3H$, and the pairing on $\Lambda^3_0H$ is given by 
\[x\wedge y=\ip xy\,b_1\wedge b_2\wedge b_3\wedge a_1\wedge a_2\wedge a_3.\] 
The direct calculation shows $\dim F^1V=1$, $\dim F^0V=7$, $\dim F^{-1}V=13$, and $(F^pV)^\perp=F^{-p}V$.

Let $(U,0)$ be a local universal deformation of a nonhyperelliptic curve of genus $3$ with $U$ contractible. We may extend the symplectic basis of $H_0$ as flat frames over $U$ so that $F^1H_0=\Span(b_1,b_2,b_3)$. For $x\in U$ the space $F^1H_x$ has a unique basis
\begin{equation}\label{eq:graph}
  \omega_i(x)=b_i+\textstyle\sum_{j=1}^3T_{ij}(x)\,a_j\ (i=1,2,3).
\end{equation}
The period matrix 
\[T(x)=\{T_{ij}(x)\}_{1\leq i,j\leq 3}\] 
is symmetric, and $x\mapsto T(x)$ is a biholomorphism from $U$ onto an open subset of $\Sym^2(\C^3)$ by the local Torelli theorem \cite{OortSteenbrink}. With the convention of \S\ref{ss:invariants} we use the coordinates 
\[(t_1,\dots,t_6)=(T_{11},T_{12},T_{13},T_{22},T_{23},T_{33}),\] 
and for a symmetric matrix $Z$ we write 
\[\partial_k=\partial/\partial t_k, \ \partial_Z=\sum_kZ_k\partial_k.\]
Consider all the $2\times 2$ cofactors of $T$:
\begin{equation}\label{eq:cof}
\begin{aligned}
  \cof_{11}&=t_4t_6-t_5^2, & \cof_{12}&=t_3t_5-t_2t_6, & \cof_{13}&=t_2t_5-t_3t_4,\\
  \cof_{22}&=t_1t_6-t_3^2, & \cof_{23}&=t_2t_3-t_1t_5, & \cof_{33}&=t_1t_4-t_2^2,
\end{aligned}
\end{equation}
and denote by $\Pi\subset\C[t_1,\dots,t_6]$ the $14$-dimensional vector space spanned by $1$, $t_1,\dots,t_6$, the six cofactors and $\det T$. It is invariant under translations $T\mapsto T+T_0$.

Set $\Omega(T)=\omega_1\wedge\omega_2\wedge\omega_3$; it follows that $F^1V_T=\C\,\Omega(T)$ and the map $T\mapsto[\Omega(T)]$ is the standard parametrization of the Lagrangian Grassmannian $LG(3,6)$ by symmetric matrices, and $LG(3,6)$ spans $\mathbb P(\Lambda^3_0H)\cong\mathbb P^{13}$ \cite{LM}. Hence
\begin{equation}\label{eq:plambda}
  V_\C\xrightarrow{\ \sim\ }\Pi,\ \lambda\longmapsto p_\lambda,\ p_\lambda(T)=\ip\lambda{\Omega(T)},
\end{equation}
is an isomorphism, and a direct calculation gives
\begin{equation}\label{eq:OmegaPair}
  \ip{\Omega(T)}{\Omega(T')}=\det(T'-T).
\end{equation}

\begin{lemma}\label{lem:plucker}
For every $T$ and $p\in\{-1,0,1\}$, $F^pV_T=\{\lambda:\ p_\lambda$ vanishes to order at least $p+2$ at $T\}$; in particular $F^0V_T=\{\lambda:\ p_\lambda(T)=0,\ dp_\lambda(T)=0\}$. Moreover $\Omega(T),\partial_1\Omega(T),\dots,\partial_6\Omega(T)$ form a basis of $F^0V_T$.
\end{lemma}

\begin{proof}
For $p=1$: by \eqref{eq:OmegaPair}, $p_{\Omega(T)}=\det(\cdot-T)$, and the elements of $\Pi$ vanishing to order three at $T$ form the line $\C\det(\cdot-T)$. The case $p=-1$ then follows from $F^{-1}V_T=(F^1V_T)^\perp$. For $p=0$: Note that the vectors $\Omega(T)$ and $\partial_k\Omega(T)$ lie in $F^0V_T$. Since every summand of $\partial_k\Omega$ contains the wedge product of two of the $\omega_i$, from direct calculation we know $\{\Omega(T), \partial_k\Omega(T)\}$ form a basis of $F^0V_T=(F^0V_T)^\perp$ with $\partial_kp_\lambda(T)=\ip\lambda{\partial_k\Omega(T)}$.
\end{proof}

\subsection{The potential and the source equation}\label{ss:potential}
A holomorphic section $\mathsf w$ of $V_\C\otimes\cO_U$ is said to be \emph{transversal} if $\partial_k\mathsf w\in F^{-1}V$ for all $k$. It follows that every holomorphic lift $\tilde\nu$ of $N\nu$ where $\nu$ is the primitive Ceresa normal function and $N\ge1$, as well as its translation $\tilde\nu+\lambda$ by some constant $\lambda\in V_\C$ is transversal. Given a transversal $\mathsf w$ denote $\Phi^{\mathrm{raw}}_{\mathsf w}(T)=\ip{\mathsf w(T)}{\Omega(T)}$.

\begin{lemma}\label{lem:potential}
Let $\mathsf w$ be transversal.
\begin{enumerate}
\item $\Phi^{\mathrm{raw}}_{\mathsf w}$ depends only on $\mathsf w\bmod F^0V$.
\item $\partial_k\Phi^{\mathrm{raw}}_{\mathsf w}=\ip{\mathsf w}{\partial_k\Omega}$.
\item $\mathsf w(T)\in F^0V_T$ if and only if $\Phi^{\mathrm{raw}}_{\mathsf w}(T)=0$ and $d\Phi^{\mathrm{raw}}_{\mathsf w}(T)=0$.
\item $\Phi^{\mathrm{raw}}_{\mathsf w+\lambda}=\Phi^{\mathrm{raw}}_{\mathsf w}+p_\lambda$ for constant $\lambda\in V_\C$.
\end{enumerate}
\end{lemma}

\begin{proof}
(1) and (2) follow from the fact $(F^pV)^\perp=F^{-p}V$, since $\Omega\in F^1V$ and $\partial_k\mathsf w\in F^{-1}V$. (3) follows from (2) and Lemma~\ref{lem:plucker}. (4) is clear.
\end{proof}

The next definition concerns an important property for holomorphic lifts of a normal function which would be important for applications in this paper.
\begin{definition}\label{def:anchored}
Let $\mu$ be a normal function on a chart $U$, associated to any $\Z$-PVHS of weight $-1$ as in Section~\ref{sec:local}, and suppose $\mu(s)=0$ for some $s\in U$. A holomorphic lift $\tilde\mu$ of $\mu$ on $U$ is \emph{anchored at $s$} if $\tilde\mu(s)\in F_s$.
\end{definition}

If $\mu$ has a holomorphic lift on $U$, it has one anchored at $s$: the value of any lift at $s$ lies in $F_s+V_{\Z,s}$, so a translate by an element of $V_\Z$ is anchored. Two lifts anchored at $s$ differ by a section of $F^0\cV$: by Lemma~\ref{lem:lattice} their difference is $\ell+f$ with $\ell\in V_\Z$ and $f$ a section of $F^0\cV$, and $\ell\in F_s\cap V_{\Z,s}=0$.

For the deformation space $(U,0)$ of this section, \emph{anchored} means anchored at $0$. If $N\nu(0)=0$, then $\Phi^{\mathrm{raw}}_{\tilde\nu}$ is the same for all anchored lifts $\tilde\nu$ of $N\nu$ by Lemma~\ref{lem:potential}(1).

\begin{corollary}\label{cor:vanishing}
Suppose $N\nu(0)=0$ and let $\tilde\nu$ be an anchored lift of $N\nu$. Let $Y\subset U$ be a connected subset containing $0$. Then $N\nu|_Y$ vanishes if and only if $\Phi^{\mathrm{raw}}_{\tilde\nu}$ and its differential $d\Phi^{\mathrm{raw}}_{\tilde\nu}$ on $U$ vanish on $Y$.
\end{corollary}

\begin{proof}
If $N\nu|_Y=0$, Lemma~\ref{lem:lattice} gives $\ell\in V_\Z$ with $\tilde\nu-\ell\in F^0V$ on $Y$, and $\ell\in F^0V_0\cap V_\Z=0$. Now apply Lemma~\ref{lem:potential}(3).
\end{proof}

For $\xi\in\C^3$ let $D_\xi$ be the derivative along the direction of the rank-one matrix $\xi\xi^{\tns}$:
\begin{equation}\label{eq:Dxi}
  D_\xi=\partial_{\xi\xi^{\tns}}=\textstyle\sum_{k=1}^6m_k(\xi)\,\partial_k ,
\end{equation}
with $m(\xi)$ as in \eqref{eq:m}.

\begin{proposition}\label{prop:source}
For $x\in U$ let $F_x=0$ be a plane quartic equation of the canonical image of $C_x$. Let $\Omega_{\mathbb P^2}=X_1\,dX_2\wedge dX_3-X_2\,dX_1\wedge dX_3+X_3\,dX_1\wedge dX_2$ and $\omega^F_k=\Res\bigl(3X_k\,\Omega_{\mathbb P^2}/F_x\bigr)$ be the resulting local frame of $H^{1,0}(C_x)$ \cite{GriffithsRational}. Define the matrix $\mathsf U(x)\in\GL_3(\C)$ by $\omega^F_k=\sum_i\omega_i(x)\,\mathsf U_{ik}(x)$ and
\begin{equation}\label{eq:Q}
  Q(T;\xi):=\frac{F_x\bigl(\mathsf U(x)^{\tns}\xi\bigr)}{\det\mathsf U(x)}, \ T=T(x).
\end{equation}
In particular, $Q(T;\xi)$ does not depend on the choice of $F_x$, and there is a fixed nonzero constant $\kappa$ such that for every holomorphic lift $\tilde\nu$ of $N\nu$,
\begin{equation}\label{eq:source}
  D_\xi^2\Phi^{\mathrm{raw}}_{\tilde\nu}=\kappa N\,Q(\cdot\,;\xi) \ \text{for all }\xi\in\C^3 .
\end{equation}
\end{proposition}

The proof is in \S\ref{sss:source-proof}. The \emph{normalized potential} of a lift $\tilde\nu$ of $N\nu$ is
\begin{equation}\label{eq:normpot}
  \Phi=(\kappa N)^{-1}\Phi^{\mathrm{raw}}_{\tilde\nu} .
\end{equation}
It satisfies $D_\xi^2\Phi=Q$. Since the normalizing factor is nonzero, the vanishing criteria in Lemma~\ref{lem:potential}(3) and Corollary~\ref{cor:vanishing} also hold for $\Phi$.

\subsection{Solutions and the lines \texorpdfstring{$\cA_x$}{A\_x}}\label{ss:lines}
To determine the solution space of $D_\xi^2\Phi=Q$ we first determine the solution space to the corresponding homogeneous equation $D_\xi^2\Phi=0$.

\begin{proposition}\label{prop:homog}
A holomorphic function $\Psi$ on a connected open subset of $\Sym^2(\C^3)$ satisfies $D_\xi^2\Psi=0$ for all $\xi$ if and only if $\Psi\in\Pi$.
\end{proposition}

We prove Proposition~\ref{prop:homog} in \S\ref{sss:homogeneous}. Let $\mathsf B\subset\Sym^2(\C^3)$ be a connected open set, $Q(T;\xi)$ a holomorphic family of quartic forms on $\mathsf B$, and $\Phi_*$ a solution of $D_\xi^2\Phi_*=Q$. Define the \emph{solution space} as:
\[
  \Sol=\{\Psi\in\cO(\mathsf B):\ D_\xi^2\Psi=Q(\cdot\,;\xi)\ \text{for all }\xi\}=\Phi_*+\Pi .
\]
For the Ceresa normal function, $\mathsf B=T(U)$, $Q$ is \eqref{eq:Q}, and $\Phi_*$ is any normalized potential.

The next lemma connects the space $\Sol$ with Section~\ref{sec:local}: flat lifts of $\nu$ along a submanifold $Y$ are in correspondence with solutions with vanishing zeroth and first differentials along $Y$.

\begin{lemma}\label{lem:dictionary}
Let $Y\subset U$ be a connected complex submanifold, $\tilde\nu$ a holomorphic lift of $\nu$ on $U$ and $\Phi_1$ its normalized potential. Every $\Psi\in\Sol$ equals $\Phi_1+\kappa^{-1}p_\lambda$ for a unique $\lambda\in V_\C$; $\Psi$ and $d\Psi$ vanish along $Y$ if and only if $\tilde\nu+\lambda\in F^0V$ along $Y$, and then $-\lambda$ is a flat lift of $\nu|_Y$ at every point of $Y$. Consequently $\nu|_Y$ is flat if and only if some $\Psi\in\Sol$ vanishes together with $d\Psi$ along $Y$.
\end{lemma}

\begin{proof}
By \eqref{eq:plambda} and Lemma~\ref{lem:potential}(4), $\Psi=\kappa^{-1}\Phi^{\mathrm{raw}}_{\tilde\nu+\lambda}$, and Lemma~\ref{lem:potential}(3) gives the second assertion; then $\nu|_Y$ is flat by Lemma~\ref{lem:flatlift}(1).
Conversely, if $\nu|_Y$ is flat, it has a flat lift $c$ at some point of $Y$, and $c$ is a flat lift at every point of $Y$, because the local system is trivial over $U$ (Lemma~\ref{lem:flatlift}); Lemma~\ref{lem:lattice} gives $\ell\in V_\Z$ with $\tilde\nu-c-\ell\in F^0V$ along $Y$; take $\lambda=-c-\ell$.
\end{proof}

The solution constructed in Section~\ref{sec:proof} vanishes together with its differential along the surface of Theorem~\ref{thm:main}, and at each point $x$ of the surface its Hessian is $\Cat(Q(x))$. The following definition imposes these three conditions at a single point.

\begin{definition}\label{def:lines}
For $x\in\mathsf B$ let $d_x\in\Pi$ be the polynomial $d_x(T)=\det(T-x)$, write
$Q(x)$ for the quartic form $\xi\mapsto Q(x;\xi)$, and
\[
  \cA_x=\{\Psi\in\Sol:\ \Psi(x)=0,\ d\Psi(x)=0,\ \Hess_x\Psi=\Cat(Q(x))\},
\]
where $\Hess_x\Psi=(\partial_k\partial_l\Psi(x))_{k,l}$ is the Hessian matrix in the
coordinates $t_1,\dots,t_6$.
\end{definition}

\begin{lemma}\label{lem:lines}
For every $x\in\mathsf B$, $\cA_x$ is an affine line in $\Sol$ with direction $\C\,d_x$.
\end{lemma}

The proof is in \S\ref{sss:jets}.

\section{The slice at \texorpdfstring{$C_{48}$}{C48}}\label{sec:slice}

For $q=(q_1,\dots,q_6)\in\C^6$ put
\begin{equation}\label{eq:Fq}
\begin{split}
  F_q=X_1^4+X_3^4-X_2^3X_3&-\tfrac43\bigl(q_1X_2X_3^3+q_2X_1X_3^3+q_3X_1X_2X_3^2+q_5X_1^2X_3^2+q_6X_1^2X_2X_3\bigr)\\
  &-\tfrac13\,q_4X_1^2X_2^2 .
\end{split}
\end{equation}
In the chart $X_3=1$, with $x=X_1$ and $y=X_2$, the curve $C_{48}=\{F_0=0\}$ is $y^3=x^4+1$. The six monomials span the first-order deformations of $F_0$ modulo projective equivalence \cite{Sernesi}, \cite[\S6.2]{VoisinII}, and the coefficients are normalized so that $q_1,\dots,q_6$ agree to first order with period coordinates (Proposition~\ref{prop:periods}). We write $C_q$ for the curve $F_q=0$ and call this family the \emph{slice} at $C_{48}$.

This section states the facts about the slice \eqref{eq:Fq} on which Sections~\ref{sec:proof} and~\ref{sec:hodge} rest: the symmetry \eqref{eq:psi}; the surface (Proposition~\ref{prop:surface}); the periods (Proposition~\ref{prop:periods}); a chart of an open part of the surface (Propositions~\ref{prop:chart} and~\ref{prop:transport}); and a two-jet computation (Proposition~\ref{prop:twojet}). The proofs are in \S\S\ref{ss:app-slice} and~\ref{ss:app-chart}.

\subsection{A local frame on cohomology}\label{ss:centralframe}
Let $A=\operatorname{diag}(\bfi,\zeta_3,1)$. A direct calculation gives
\begin{equation}\label{eq:psi}
  F_q(AX)=F_{\psi(q)}(X),\  \psi(q)=(\zeta^4q_1,\ \zeta^3q_2,\ \zeta^7q_3,\ \zeta^2q_4,\ \zeta^6q_5,\ \zeta^{10}q_6).
\end{equation}
Thus $X\mapsto AX$ yields an isomorphism $C_{\psi(q)}\xrightarrow{\simeq} C_q$ which limits to the order-$12$ automorphism $g\colon(x,y)\mapsto(\bfi x,\zeta_3y)$ of $C_{48}$ at $q=0$. Denote
\begin{equation}\label{eq:centralframe}
\begin{gathered}
  b_k=\Res\frac{3X_k\,\Omega_{\mathbb P^2}}{F_0},\  a_k=\Res\frac{R_k\,\Omega_{\mathbb P^2}}{F_0^2},\ (k=1,2,3),\\
  (R_1,R_2,R_3)=(X_1X_2^4,\ X_1^2X_2^3,\ 4X_1^2X_2X_3^2).
\end{gathered}
\end{equation}
Since for any monomial $\varphi$ we have \[g^*\Res(\varphi\,\Omega_{\mathbb P^2}/F_0^n)=\det(A)\Res(\varphi(AX)\,\Omega_{\mathbb P^2}/F_0^n)\] and $\det A=\zeta^7$, we obtain
\begin{equation}\label{eq:chars}
  g^*b_k=\chi_kb_k,\  g^*a_k=\chi_k^{-1}a_k,\ (\chi_1,\chi_2,\chi_3)=(\zeta^{10},\zeta^{11},\zeta^{7}).
\end{equation}
Next, for a smooth plane quartic $F$ with $C$ being the curve it defines, the Jacobian ring
$R_F=\C[X]/(\partial_1F,\partial_2F,\partial_3F)$ has top degree $6$ with its top degree part $R_F^6$ being a line spanned by
the class of $\det\Hess F$ \cite[\S6.2]{VoisinII}. Let
\[
  \tau_F\colon R_F^6\xrightarrow{\ \sim\ }\C,\ \tau_F(\det\Hess F)=1.
\]
By \cite[\S3]{CarlsonGriffiths}, the intersection pairing on $H^1(C,\C)$ satisfies
\begin{equation}\label{eq:CGpairing}
  \Bigl\langle\Res\frac{\varphi\,\Omega_{\mathbb P^2}}{F},\ \Res\frac{\varphi'\,\Omega_{\mathbb P^2}}{F^2}\Bigr\rangle_{C}=c\,\tau_F(\varphi\varphi')\ (\deg\varphi=1,\ \deg\varphi'=5)
\end{equation}
with a nonzero constant $c$ independent of the choice of $F$. We define
\begin{equation}\label{eq:Rescaledpairing}
\langle\ ,\ \rangle:= -108\,c^{-1}\langle\ ,\ \rangle_C.
\end{equation}
For $F_0=X_1^4+X_3^4-X_2^3X_3$ the Jacobian ideal is generated by
$X_1^3$, $X_2^2X_3$ and $4X_3^3-X_2^3$, and
\[
  \det\Hess F_0=-864\,X_1^2X_2X_3^3-108\,X_1^2X_2^4\equiv-324\,X_1^2X_2^4 
\]
as $4X_3^3\equiv X_2^3$ in $R_{F_0}$. Hence
\begin{equation}\label{eq:tauF0}
  \tau_{F_0}(X_1^2X_2^4)=-\tfrac1{324},
\end{equation}
and $\tau_{F_0}$ vanishes on every monomial of degree $6$ which is divisible by
$X_1^3$ or by $X_2^2X_3$, or which equals $X_1X_2^5$ (as $X_2^5\equiv4X_2^2X_3^3\equiv0$).
By Equations \eqref{eq:centralframe}, \eqref{eq:CGpairing} and \eqref{eq:Rescaledpairing}, we have
$\ip{b_k}{a_l}=-324\,\tau_{F_0}(X_kR_l)$. After taking entries in the ring $R_{F_0}$, we have:
\[
  \bigl(X_kR_l\bigr)_{k,l}\equiv
  \begin{pmatrix}
    X_1^2X_2^4 & 0 & 0\\
    0 & X_1^2X_2^4 & 0\\
    0 & 0 & X_1^2X_2^4
  \end{pmatrix},
\]
which implies $\ip{b_k}{a_l}=\delta_{kl}$ by \eqref{eq:tauF0}.

The set $\{b_k\}$ forms a basis of $H^{1,0}(C_{48})$. Since $g^*$ is real, $g^*\bar b_k=\bar\chi_k\bar b_k=\chi_k^{-1}\bar b_k$. Note that the characters
$\chi_1^{\pm1},\chi_2^{\pm1},\chi_3^{\pm1}$ in \eqref{eq:chars} are distinct with $1$-dimensional eigenspaces. Since $a_k$ and $\bar b_k$ have the same eigenspace, it follows that $a_k\in\C\,\bar b_k\subset H^{0,1}(C_{48})$, and $(b,a)$ is a symplectic basis.

We extend the basis $\{b_k,a_k\}_{1\leq k\leq 3}$ as a flat frame over a neighborhood of $0$ in the slice and use the resulting period coordinates $T(q)$, with $T(0)=0$. Since $b$ is the residue frame of $F_0$, the matrix of Proposition~\ref{prop:source} satisfies $\mathsf U(0)=1$, so $Q(0;\xi)=F_0(\xi)$.

\subsection{The surface and the periods}\label{ss:surface}
By Equation \eqref{eq:Cat} we have
\begin{equation}\label{eq:CatF0}
  \Cat(F_0)=e_1e_1^{\tns}+e_6e_6^{\tns}-\tfrac12\bigl(e_4e_5^{\tns}+e_5e_4^{\tns}\bigr)
\end{equation}
where $e_i$ are standard column vectors of $\C^6$, so $\rank\Cat(F_0)=4$ and $\ker\Cat(F_0)=\C E_2\oplus\C E_3$.

\begin{proposition}\label{prop:surface}
Near $q=0$ the set $\{q\in\C^6:\rank\Cat(F_q)\le4,\ I_3(F_q)=0\}$ gives a smooth surface germ $S_0$ defined as follows: Treating $(q_2,q_3)$ as independent variables, $q_1,q_4,q_5,q_6$ are holomorphic germs of the form (\text{h.o.t.} means higher-order terms):
\begin{equation}\label{eq:Sparam}
  q_4=-\tfrac29q_3^2+(\text{h.o.t.}),\  q_5=-\tfrac12q_2^2+(\text{h.o.t.}),\  q_6=-\tfrac13q_2q_3+(\text{h.o.t.}),\  \deg(q_1)\geq 4.
\end{equation}
In particular, the algebraic set $\{\rank\Cat(F_q)\le4,\ I_3(F_q)=0\}$ is $\psi$-invariant.
\end{proposition}

The complete proof is in \S\ref{sss:surface-proof}. The $\psi$-invariant part follows from Equations \eqref{eq:psi} and \eqref{eq:catcong}, and $I_3(F(MX))=(\det M)^4I_3(F)$. Next we identify the coordinates $t_k$ in Section \ref{ss:plucker} with $q_k$.
\begin{proposition}\label{prop:periods}
\begin{enumerate}
\item We have $T(q)=q+O(|q|^2)$, and hence the slice is a local universal deformation of $C_{48}$.
\item Let $\Gamma\subset S_0$ be the smooth curve germ $\{q_2=q_3^2\}$. Using $q_3$ as a coordinate, we have
\begin{equation}\label{eq:TGamma}
  (t_1,\dots,t_6)|_\Gamma=\bigl(0,\ q_3^2,\ q_3,\ -\tfrac49q_3^2,\ 0,\ 0\bigr)+O(q_3^3).
\end{equation}
\end{enumerate}
\end{proposition}

The proof is in \S\ref{sss:periods-proof}. Since the family \eqref{eq:Fq} is algebraic and its Kodaira--Spencer map at $0$ is an isomorphism by part~(1), the classifying morphism to the smooth stack $\cM_3$ is \'etale on a Zariski-open neighborhood of $0$ in $\C^6$.

We now fix the neighborhoods used in the rest of the paper. Choose $\delta_0>0$ such that on the ball $U=\{|q|<\delta_0\}$ all $F_q$ are smooth and $T$ is a biholomorphism onto an open set $\mathsf B=T(U)\subset\Sym^2(\C^3)$, and identify $U$ with $\mathsf B$. Then $U$ is $\psi$-invariant, and it is a local universal deformation of each of its curves. By Proposition~\ref{prop:surface} there are $\delta_1,\delta_2>0$ such that $U_1\times U_2\subset U$, where 
\[U_1=\{|q_2|^2+|q_3|^2<\delta_1^2\}, \ U_2=\{|q_1|,|q_4|,|q_5|,|q_6|<\delta_2\},\] 
such that $\rank\Cat(F_q)\ge4$ on $U_1\times U_2$ and
\[
  N_0=\{q\in U_1\times U_2:\ \rank\Cat(F_q)\le4,\ I_3(F_q)=0\}
\]
is the graph over $U_1$ of the map $(q_2,q_3)\mapsto(q_1,q_4,q_5,q_6)$ of \eqref{eq:Sparam}. Thus $N_0$ is contractible, $\psi$-invariant, and $\Gamma\cap N_0$ is a disc in the coordinate $q_3$, which we again call $\Gamma$. Write $K_{N_0}=\bigcap_{x\in N_0}F^0V_x$. By Lemma~\ref{lem:flatgerm}(1), this is the flat germ of the variation over $N_0$.

\subsection{A chart of Fermat equations}\label{ss:chart}
The surface $N_0$ is given by implicit equations. The identities needed in Section~\ref{sec:proof} are verified on the following explicit family of quartics, which covers an open subset of $N_0$ (Proposition~\ref{prop:chart}(3)).

Let $(L_1,L_2,L_3,L_4)=(X_1,X_2,X_3,X_1+X_2+X_3)$. For $c=(c_2,c_3)\in\C^2$ with $D:=c_2c_3+c_2+c_3\neq0$ denote
\begin{equation}\label{eq:chart}
  F_c=\sum_{k=1}^4c_kL_k^4,\  c_1=1,\ c_4=-\frac{c_2c_3}{D},
\end{equation}
so that the symmetric polynomial
\[e_3(c_1,\dots,c_4):=\sum_{1\leq i<j<k\leq 4}c_ic_jc_k=0.\] 
Let $\cB^\circ\subset\C^2$ be the Zariski open set of Definition~\ref{def:Bcirc}. For $c\in\cB^\circ$ the curve $F_c=0$ is smooth and $c_2c_3(c_2+1)(c_3+1)(c_2+c_3)D\neq0$. Write
\begin{equation}\label{eq:W12}
  W_1=E_2-E_3,\  W_2=E_2-E_5 .
\end{equation}
\begin{proposition}\label{prop:chart}
Let $c\in\cB^\circ$ be any given point.
\begin{enumerate}
\item $I_3(F_c)=0$, $\rank\Cat(F_c)=4$ and $\ker\Cat(F_c)=\C W_1\oplus\C W_2$.
\item Let $T$ be the period coordinates \eqref{eq:graph} near $c$ in a flat symplectic
frame $\{b_k,a_k\}$ with $b_k=\Res(3X_k\,\Omega_{\mathbb P^2}/F_c)$ as in Equation \eqref{eq:centralframe}; then
$\partial T/\partial c_2$ and $\partial T/\partial c_3$ at $c$ are linearly independent
and span $\C W_1\oplus\C W_2$. In particular $\cB^\circ\to\mathcal M_3$ has rank two.
\item There exist a nonempty connected open set $M\subset\cB^\circ$, a holomorphic open
embedding $\iota\colon M\to N_0$, and a holomorphic map $A\colon M\to\GL_3(\C)$ such
that $F_{\iota(m)}(A(m)X)$ is a nonzero multiple of $F_m(X)$ for all $m\in M$.
Moreover, the points of $N_0$ whose quartic is projectively equivalent to some $F_c$
with $c_2c_3c_4D\neq0$ contain a dense open subset of $N_0$.
\end{enumerate}
\end{proposition}

The next proposition is the main computational input. It gives a holomorphic map
$\sigma\colon M\to\Sol$ with $\sigma(m)\in\cA_{\iota(m)}$ whose derivative
$d\sigma_m(V)$ is a multiple of $\det(T-\iota(m))$, the direction of the line
$\cA_{\iota(m)}$, for every $m\in M$ and $V\in T_mM$. In Section~\ref{sec:proof} we will see
this forces $\sigma$ to be constant (Lemma~\ref{lem:closing}).

\begin{proposition}\label{prop:transport}
Let $M$ and $\iota$ be as in Proposition~\ref{prop:chart}(3), and let $\Sol$ be the solution space on $\mathsf B$ (\S\ref{ss:lines}). There is a holomorphic map $\sigma\colon M\to\Sol$ such that, for every $m\in M$,
\[
  \sigma(m)\in\cA_{\iota(m)}\ \text{and}\  d\sigma_m(T_mM)\subset\C\,d_{\iota(m)} .
\]
\end{proposition}

We prove Propositions~\ref{prop:chart} and~\ref{prop:transport} in \S\S\ref{sss:chart-proof} and~\ref{sss:transport-proof}, respectively. The proofs use the transport criterion of \S\ref{sss:transport-criterion} and finitely many identities between rational functions of $(c_2,c_3)$, verified by exact computation (\S\ref{ss:app-certificate}).

\subsection{Jet detection}\label{ss:twojet}
We want to show that at most one solution $\Psi\in\Sol$ satisfies
\[
  \Psi(x)=0,\ \partial_k\Psi(x)=0
  \ (x\in N_0,\ k=1,\dots,6).
\]
If $\Psi_1$ and $\Psi_2$ both satisfy these conditions, then $\Psi_1-\Psi_2\in\Pi$ by Proposition~\ref{prop:homog}, so $\Psi_1-\Psi_2=p_h$ for a flat vector $h$ by \eqref{eq:plambda}. Since $p_h(x)=0$ and $dp_h(x)=0$ for every $x\in N_0$, Lemma~\ref{lem:plucker} gives $h\in K_{N_0}$. Thus $K_{N_0}=0$ implies $\Psi_1=\Psi_2$ on $\mathsf B$. In Corollary~\ref{cor:ambient} we use this argument to show that the normalized potential $\Phi$ of an anchored lift $\mathsf w$ of $12\nu$ (Definition~\ref{def:anchored}) coincides with the solution $\Psi_0$ of Theorem~\ref{thm:local}.

To prove $K_{N_0}=0$, it suffices to show that $K_\Gamma=0$, since
\[
  K_{N_0}=\bigcap_{x\in N_0}F^0V_x
  \ \subseteq\ \bigcap_{x\in\Gamma}F^0V_x=K_\Gamma,
  \ \Gamma=\{q_2=q_3^2\}\subset N_0.
\]
In fact, only the first two derivatives along $\Gamma$ at $0$ are needed. For $h\in F^0V_0$, requiring the first derivative of $h\bmod F^0V_x$ to vanish leaves a three-dimensional space of possibilities for $h$. The period expansion~\eqref{eq:TGamma}, in particular the term $-\tfrac49q_3^2$ in $t_4$, shows that requiring the second derivative to vanish as well forces $h=0$. This gives an explicit instance of Theorem~\ref{thm:introbetti}(1) using only the period map.

\begin{proposition}\label{prop:twojet}
Let $h\in F^0V_0$. Suppose that the restriction to $\Gamma$ of the holomorphic section $x\mapsto h\bmod F^0V_x$ of $\cV/F^0\cV$ vanishes to order at least $3$ at $0$. Then $h=0$. In particular, $K_{N_0}=0$ and $r_0(0)=2$ (see Lemma~\ref{lem:Kstab}).
\end{proposition}

The proof is in \S\ref{sss:two-jet-proof}.

\section{Proof of Theorem~\ref{thm:main}}\label{sec:proof}

We keep using the notations in Section~\ref{sec:slice}. Let $\tilde\nu$ be a holomorphic lift of $\nu$ on $U$ and $\Phi_1$ its normalized potential in Proposition \ref{prop:source} so that $\Sol=\Phi_1+\Pi$ on $\mathsf B=T(U)$.

The proof has $4$ steps: The symmetry at $C_{48}$ (\S\ref{ss:central}), a solution $\Psi_0$ which lies on the line $\cA_x$ for every $x\in N_0$ (\S\ref{ss:closingS}), the vanishing of $12\nu$ on $N_0$ and then on $S$ (\S\ref{ss:torsion}), and the zero locus of $12\nu$ near $0$ (\S\ref{ss:zerolocus}).

\subsection{The symmetry near $C_{48}$}\label{ss:central}
We start with considering the consequence of symmetry on $\nu(C_{48})$ and its nearby curves parametrized by $U$.
\begin{lemma}\label{lem:central}
For $g\in \mathrm{Aut}(C_{48})$ in Section \ref{ss:centralframe} we have $(\Lambda^3H^1(C_{48},\Q))^g=0$, hence $V_\Q^g=0$, and $12\,\nu(C_{48})=0$.
\end{lemma}

\begin{proof}
By Equation \eqref{eq:chars}, the eigenvalues of $g^*$ on $\Lambda^3H^1$ are $\zeta^{k_1+k_2+k_3}$ with $k_1,k_2,k_3$ distinct elements of $\{10,11,7,2,1,5\}$, hence no multiple of $12$ occurs in the exponent $k_1+k_2+k_3$, so $1$ is not an eigenvalue of $g^*$. As a consequence, $V_\Q$ has no $g^*$-invariants, and $\sum_{k=0}^{11}(g^*)^k$ acts as zero on $V_\Q$ and hence on $J(V)$. Since the primitive part of the Ceresa class does not depend on the choice of base point \cite{Harris,Pulte}, $\nu(C_{48})$ is invariant under $g^*$, hence $12\,\nu(C_{48})=\sum_{k=0}^{11}g^k\,\nu(C_{48})=0$.
\end{proof}

\begin{remark}\label{rem:hain-rank}
At $C=C_{48}$ the canonical derivative $\overline{\nabla}_C\nu$ \cite[Def.~3.2]{Hain} has rank four on $\cM_3$, and its kernel in the coordinates of the family~\eqref{eq:Fq} is $T_0S$. To see this, we follow Hain's argument for the Klein quartic \cite[Prop.~8.7]{Hain}. Put $B_C=H^0(C,\Omega_C^1)$ and $A_C=B_C^\vee\simeq H^{0,1}(C)$. Hain represents the canonical derivative by a symmetric bilinear form $D_C=Q_C+R_C$ on $\Sym^2 A_C$ with values in $\det A_C$ \cite[\S8.2]{Hain}. Both summands are $g$-invariant by \cite[Prop.~7.1]{Hain}. Since $\Lambda^2 B_C\simeq A_C\otimes\det B_C$, we have $g$-equivariant inclusions
\[
  R_C\in\Sym^2 A_C\otimes\det B_C
  \ \subset\ A_C\otimes\Lambda^2 B_C
  \ \subset\ \Lambda^3 H^1(C,\C).
\]
Thus $R_C=0$ by Lemma~\ref{lem:central}. In period coordinates $Q_C$ is represented by a nonzero multiple of $\Cat(F_0)$ \cite[Thm.~8.4 and Prop.~8.5]{Hain}. Its rank and kernel now follow from \eqref{eq:CatF0}, \eqref{eq:Sparam} and Proposition~\ref{prop:periods}(1).
\end{remark}

Next, for $q\in U$ let $\alpha_q\colon C_{\psi(q)}\to C_q$ be the isomorphism $X\mapsto AX$ of Equation \eqref{eq:psi} so that $\alpha_0=g$. 

\begin{lemma}\label{lem:symmetry}
\begin{enumerate}
\item Under the local frame $\{b_k,a_k\}$ defined in Section \ref{ss:centralframe}, $\alpha_q^*$ is the constant matrix $g^*$ in Equation \eqref{eq:chars}. Consequently $T(\psi(q))=g\cdot T(q)$ where $g\cdot T=\chi^{-1}T\chi^{-1}$ with $\chi=\operatorname{diag}(\chi_1,\chi_2,\chi_3)$, equivalently $g\cdot t=(\zeta^4t_1,\zeta^3t_2,\zeta^7t_3,\zeta^2t_4,\zeta^6t_5,\zeta^{10}t_6)$.
\item The isomorphisms $V_{\Z,q}\to V_{\Z,\psi(q)}$ induced by $\alpha_q^{-1}$ give an element $\psi_\sharp\in\GL(V_\Z)$ which does not depend on $q\in U$, and $\psi_\sharp^{12}=1$. Moreover, we have $\psi_\sharp F^0V_q=F^0V_{\psi(q)}$ and $V_\C^{\psi_\sharp}=0$.
\item $\nu(\psi(q))=\psi_\sharp\,\nu(q)$ for every $q\in U$.
\end{enumerate}
\end{lemma}

\begin{proof}
Let $\pi\colon\cC_U\to U$ denote the family \eqref{eq:Fq}. The isomorphisms $\alpha_q\colon C_{\psi(q)}\to C_q$ assemble into an isomorphism $\psi^*\cC_U\to\cC_U$ over $U$ and hence induce an isomorphism of local systems $R^1\pi_*\Z\to\psi^*R^1\pi_*\Z$. Thus the matrix of $\alpha_q^*$ in the flat frame $(b,a)$ is constant on $U$ and equals its value $g^*$ at $q=0$. By \eqref{eq:chars} we have $\alpha_q^*\omega_k(q)=\chi_k\bigl(b_k+\sum_j\chi_k^{-1}T_{kj}(q)\chi_j^{-1}a_j\bigr)$ and $\alpha_q^*$ maps $F^1H(C_q)$ onto $F^1H(C_{\psi(q)})$. The uniqueness of the basis \eqref{eq:graph} implies (1). For (2), $\psi_\sharp$ is constant and is induced by $g^{-1}$ at $q=0$, the claim follows from Lemma~\ref{lem:central}. Since an isomorphism of curves preserves Ceresa cycles, (3) follows from applying the functoriality of the Abel--Jacobi map \cite[\S12.2]{VoisinI} to $\alpha_q^{-1}$.
\end{proof}

\subsection{A solution on all the lines \texorpdfstring{$\cA_x$}{A\_x}}\label{ss:closingS}
By \emph{the lines} we shall mean the affine lines $\cA_x\subset\Sol$, $x\in N_0$ in Definition~\ref{def:lines}. By Lemma~\ref{lem:lines}, $\cA_x$ has direction $\C\,d_x$. A holomorphic family $\sigma(m)\in\cA_{\iota(m)}$, $m\in M$, \emph{moves only along the lines} if $d\sigma_m(T_mM)\subset\C\,d_{\iota(m)}$ for every $m\in M$, that is, if every derivative of $\sigma$ at $m$ is parallel to the line $\cA_{\iota(m)}$ through $\sigma(m)$. Proposition~\ref{prop:transport} gives such a family. Lemma~\ref{lem:closing} shows that such a family is constant when the directions $\C\,d_{\iota(m)}$ vary enough with $m$, and Lemma~\ref{lem:degree} verifies this. In our application of Lemma~\ref{lem:closing}, $\mathbb A=\Sol=\Phi_1+\Pi$, $E=\Pi$ and $e(m)=d_{\iota(m)}$.

\begin{lemma}\label{lem:closing}
Let $\mathbb A$ be a finite-dimensional complex affine space with $T\mathbb A\simeq \mathbb A\times E$ for some vector space $E$. Let $M$ be a connected complex manifold and let $\sigma\colon M\to\mathbb A$ and $e\colon M\to E\smallsetminus\{0\}$ be holomorphic maps, and regard $d\sigma$ as an $E$-valued holomorphic $1$-form on $M$. Suppose that $d\sigma=\eta\,e$ for a scalar-valued holomorphic $1$-form $\eta$ on $M$, i.e.
\[
  d\sigma_m(v)=\eta_m(v)\,e(m)\in E
  \ (m\in M,\ v\in T_mM).
\]
If for every $m\in M$ the linear map $T_mM\to E/\C e(m)$, $v\mapsto\partial_ve(m)\bmod\C e(m)$, has rank at least $2$, then $\sigma$ is constant.
\end{lemma}

\begin{proof}
Taking the exterior derivative gives
\[
  0=d(d\sigma)=d(\eta\,e)=(d\eta)\,e-\eta\wedge de.
\]
Evaluating at $v,w\in T_mM$ and reducing modulo $\C e(m)$ gives
\begin{equation}\label{eq:closingrel}
  \eta_m(v)\,\partial_we(m)\equiv\eta_m(w)\,\partial_ve(m)\pmod{\C e(m)}\ (v,w\in T_mM).
\end{equation}
Choose $v,w$ such that $\partial_ve(m),\partial_we(m)$ are independent modulo $\C e(m)$; then \eqref{eq:closingrel} gives $\eta_m(v)=\eta_m(w)=0$. For $u\in T_mM$, \eqref{eq:closingrel} applied to the pair $(v,u)$ reads $\eta_m(v)\,\partial_ue(m)\equiv\eta_m(u)\,\partial_ve(m)$, so $\eta_m(u)\,\partial_ve(m)\equiv0\pmod{\C e(m)}$, and $\eta_m(u)=0$ because $\partial_ve(m)\notin\C e(m)$. Thus $d\sigma=0$, so $\sigma$ is constant since $M$ is connected.
\end{proof}

For a symmetric matrix $Z$ write 
\[P_Z(Y)=\frac{d}{d\epsilon}\det(Y+\epsilon Z)|_{\epsilon=0}=\sum_kZ_k\,\partial_k\!\det(Y),\]
then $P_Z(T-x)\in\Pi$ for every $x$.

\begin{lemma}\label{lem:degree}
\begin{enumerate}
\item If $P_Z=0$, then $Z=0$.
\item If the symmetric matrices $Z,W$ are linearly independent and $x\in\mathsf B$, the classes of $P_Z(T-x)$, $P_W(T-x)$ in $\Pi/\C\,d_x$ are linearly independent.
\item If $x\neq y$, then $\C\,d_x\cap\C\,d_y=0$.
\end{enumerate}
\end{lemma}

\begin{proof}
(1) $P_Z(Y)=\tr(\operatorname{adj}(Y)Z)$, and $\operatorname{adj}(Y)$ runs through all invertible symmetric matrices; so $P_Z=0$ forces $\tr(Z'Z)=0$ for every symmetric $Z'$. (2) In a relation $s_1P_Z(Y)+s_2P_W(Y)=s_0\det Y$ with $s_0,s_1,s_2\in\C$ the two sides have degrees two and three, so $s_0=0$ and $s_1Z+s_2W=0$ by (1). (3) With $Y=T-x$ and $Z=x-y$, the part of $\det(Y+Z)$ of degree two in $Y$ is $P_Z(Y)\neq0$, while $\det Y$ is a cubic in $Y$.
\end{proof}

The key step in proving $12\nu|_{N_0}=0$ is to find a single solution $\Psi_0$ lying on every line $\cA_x$ for $x\in N_0$. Such a solution satisfies $\Psi_0(x)=0$ and $d\Psi_0(x)=0$ throughout $N_0$, so Lemma~\ref{lem:dictionary} gives the flat lift of $\nu|_{N_0}$ needed to apply the order-$12$ symmetry.

\begin{theorem}\label{thm:local}
There is exactly one $\Psi_0\in\Sol$ with $\Psi_0\in\cA_x$ for every $x\in N_0$.
\end{theorem}

\begin{proof}
Let $M$, $\iota$ be as in Proposition~\ref{prop:chart}(3) and $\sigma$ as in Proposition~\ref{prop:transport}, and put $e(m)=d_{\iota(m)}$. By Proposition~\ref{prop:transport}, $d\sigma=\eta\,e$ for a holomorphic $1$-form $\eta$ on $M$. For $v\in T_mM$, $\partial_ve(m)=-P_{d\iota(v)}(T-\iota(m))$. Since $\iota$ is an immersion and $\dim M=2$, Lemma~\ref{lem:degree}(2) shows that $v\mapsto\partial_ve(m)\bmod\C e(m)$ has rank two, and Lemma~\ref{lem:closing} shows that $\sigma$ is constant and equal to some $\Psi_0$. The set of $x\in N_0$ with $\Psi_0(x)=0$, $d\Psi_0(x)=0$ and $\Hess_x\Psi_0=\Cat(Q(x))$ is analytic and contains the open set $\iota(M)$, so it is all of the connected surface $N_0$. If $\Psi$ is another such solution, then $\Psi-\Psi_0\in\C\,d_x$ for all $x\in N_0$ by Lemma~\ref{lem:lines}, and Lemma~\ref{lem:degree}(3) gives $\Psi=\Psi_0$.
\end{proof}

\subsection{Torsion on the surface}\label{ss:torsion}
By Lemma~\ref{lem:dictionary}, the solution $\Psi_0$ gives a flat lift of $\nu$ on $N_0$ (Proposition~\ref{prop:restricted}). The symmetry then gives $12\nu=0$ on $N_0$ (Theorem~\ref{thm:torsionlocal}) and hence on all of $S$. Remark~\ref{rem:second} gives an alternative proof which uses Theorem~\ref{thm:kernel} instead of the symmetry of the slice.

\begin{proposition}\label{prop:restricted}
Write $\Psi_0=\Phi_1+\kappa^{-1}p_\lambda$ with $\lambda\in V_\C$. Then
\begin{equation}\label{eq:flatS}
  \tilde\nu(x)+\lambda\in F^0V_x\ \text{for every }x\in N_0 ,
\end{equation}
so $-\lambda$ is a flat lift of $\nu|_{N_0}$ at every point of $N_0$, and $\nu|_{N_0}$ is flat.
\end{proposition}

\begin{proof}
$\Psi_0$ and $d\Psi_0$ vanish on $N_0$ by Theorem~\ref{thm:local}; apply Lemma~\ref{lem:dictionary} with $Y=N_0$.
\end{proof}

\begin{theorem}\label{thm:torsionlocal}
$12\nu=0$ on $N_0$, and $\nu|_{N_0}$ is Betti constant.
\end{theorem}

\begin{proof}
Let $G=\Z/12\Z$ act on $N_0$ through $\psi$ and on $V_\Z$ through $\psi_\sharp$. By Lemma~\ref{lem:symmetry} this is an action as in \S\ref{ss:symmetry}, with base $N_0$, $s_0=0$ and $U_0=N_0$. We also have that $\nu|_{N_0}$ is equivariant and $V_\C^G=0$. Moreover, $\nu|_{N_0}$ is flat by Proposition~\ref{prop:restricted}. Theorem~\ref{thm:symmetry}(2) gives $12\nu=0$ on $N_0$ and hence $\nu$ is Betti constant.
\end{proof}

We now pass from $N_0$ to an algebraic surface. Let
\[\Sigma=\{q\in\C^6:\rank\Cat(F_q)\le4,\ I_3(F_q)=0\},\] 
an algebraic set defined over $\Q$. By Proposition~\ref{prop:surface}, $0$ is a smooth point of $\Sigma$ at which $\Sigma$ has dimension two. Let $\Sigma_1$ be the irreducible component through $0$, and its Galois conjugates also pass through the rational point $0$, so $\Sigma_1$ is defined over $\Q$. Let $S$ be the complement in $\Sigma_1$ of its singular locus, of the other components of $\Sigma$, and of the locus where $F_q=0$ is singular. Then $S$ is a smooth irreducible surface over $\Q$ with germ $S_0$ at $0$, and $F_q=0$ is a smooth family $\pi\colon\cC\to S$. At each point of the connected surface $N_0=\Sigma\cap(U_1\times U_2)$ the germ of $\Sigma$ is a smooth surface germ, so $N_0$ is an open subset of $S$.
Since $S$ is connected, the identity $12\nu=0$ on $N_0$ (Theorem~\ref{thm:torsionlocal}) extends to all of $S$ by Lemma~\ref{lem:identity}. Together with Proposition~\ref{prop:surface}, this proves Theorem~\ref{thm:main}\eqref{it:smooth} and~\eqref{it:torsion}.

\begin{corollary}\label{cor:order}
The order of $\nu(C)$ is the same for all $C\in S$ and divides $12$.
\end{corollary}

\subsection{The local zero locus}\label{ss:zerolocus}
So far $\Psi_0$ is only known to be one of the solutions. We now show that it is the normalized potential \eqref{eq:normpot} of an anchored lift (Definition~\ref{def:anchored}) of $12\nu$. This will give equations for the zero locus of $12\nu$.

By Lemma~\ref{lem:central} $12\nu(0)=0$, so there is an anchored lift $\mathsf w$ of $12\nu$ on $U$ whose normalized potential $\Phi=(12\kappa)^{-1}\Phi^{\mathrm{raw}}_{\mathsf w}$ lies in $\Sol$.

\begin{corollary}\label{cor:ambient}
$\Phi=\Psi_0$. Hence $\Phi\in\cA_x$ for every $x\in N_0$, and
\begin{equation}\label{eq:Phi2}
  \Hess_0\Phi=\Cat(F_0),\ \Phi=\tfrac12\bigl(t_1^2+t_6^2-t_4t_5\bigr)+O(|T|^3).
\end{equation}
\end{corollary}

\begin{proof}
By Lemma~\ref{lem:lattice} there is $\ell\in V_\Z$ such that $\mathsf w-12\tilde\nu-\ell$ is a section of $F^0V$, so $\Phi-\Psi_0=(12\kappa)^{-1}p_{\lambda_1}$ with $\lambda_1=\ell-12\lambda$ by Lemma~\ref{lem:potential}. For $x\in N_0$ we have $\mathsf w(x)\in F^0V_x$ (Theorem~\ref{thm:torsionlocal} and Corollary~\ref{cor:vanishing}) and $\tilde\nu(x)+\lambda\in F^0V_x$ by \eqref{eq:flatS}, hence $\lambda_1\in F^0V_x$. So $\lambda_1\in K_{N_0}=0$ (Proposition~\ref{prop:twojet}), and $\Phi=\Psi_0$. Since $Q(0)=F_0$, \eqref{eq:Phi2} follows from \eqref{eq:CatF0}.
\end{proof}

\begin{proposition}\label{prop:zerolocus}
\begin{enumerate}
\item Near $0$ in the slice \eqref{eq:Fq}, $\{x:12\nu(x)=0\}=\{x:\Phi(x)=0,\ d\Phi(x)=0\}$.
\item This set is $S_0$ near $0$, and $\Phi,\partial_1\Phi,\dots,\partial_6\Phi$ generate the ideal of $S_0$.
\item If $Y\ni0$ is an irreducible analytic subset of an open subset of $U$ and $\nu$ takes torsion values on $Y$, then $Y\subset S_0$ near $0$.
\end{enumerate}
Together with Proposition~\ref{prop:periods}(1), this proves Theorem~\ref{thm:main}\eqref{it:zero}.
\end{proposition}

\begin{proof}
(1) $12\nu(x)=0$ means $\mathsf w(x)-\ell\in F^0V_x$ for some $\ell\in V_\Z$, and then $\ell=P_x(\mathsf w(x))$ (Lemma~\ref{lem:realsplit}). Since $x\mapsto P_x(\mathsf w(x))$ is continuous and vanishes at $0$, only $\ell=0$ occurs near $0$. (1) follows from applying Lemma~\ref{lem:potential}(3).

(2) By \eqref{eq:Phi2} and \eqref{eq:CatF0}, the differentials at $0$ of $\partial_1\Phi,\partial_4\Phi,\partial_5\Phi,\partial_6\Phi$ are $e_1,-\frac12e_5,-\frac12e_4,e_6$. So these four functions generate the ideal of a smooth surface germ $S'$, and $S_0\subset\{\Phi=d\Phi=0\}\subset S'$ by Corollary~\ref{cor:ambient}. Hence $S_0=S'$, and $\Phi,\partial_2\Phi,\partial_3\Phi$ lie in its ideal.

(3) Put $r(y)=P_y(\tilde\nu(y))\in V_\R$. By Lemma~\ref{lem:realsplit}, $\nu(y)$ is torsion if and only if $r(y)\in V_\Q$. Since $Y$ is connected, the continuous map $r|_Y$ with countable image is constant, and $12\,r(0)\in V_\Z$ by Lemma~\ref{lem:central}. So $12\nu=0$ on $Y$, and (1)--(2) give $Y\subset S_0$ near $0$.
\end{proof}

\begin{remark}[A second proof of $12\nu|_S=0$]\label{rem:second}
We can also deduce $12\nu|_S=0$ from Theorem~\ref{thm:kernel} without using Lemma~\ref{lem:symmetry} or Theorem~\ref{thm:symmetry}. Indeed, $S$ is a smooth connected quasi-projective surface, and $\nu|_S$ is flat by Proposition~\ref{prop:restricted} and Lemma~\ref{lem:flatlift}(1). Hence $\nu|_S$ is Betti constant by Theorem~\ref{thm:kernel}, and $12\,\nu(0)=0$ by Lemma~\ref{lem:central}; so $12\,\nu|_S=0$ by Theorem~\ref{thm:betti}(3). As the variation over $S$ has flat rank zero (Proposition~\ref{prop:twojet} and Lemma~\ref{lem:flatgerm}), this use of Theorem~\ref{thm:kernel} rests on the theorem of the fixed part only.
\end{remark}

\section{Hodge genericity}\label{sec:hodge}

We prove Theorem~\ref{thm:main}\eqref{it:MT} by showing that the Lie algebra $\mathfrak g$ of the generic Hodge group of $\Gamma$ and hence $S$ is exactly $\mathfrak{sp}_6(\C)$. We first show that $C_{48}$ has complex multiplication, so its Hodge group is a torus, and $\mathfrak g$ is stable under it (Lemma~\ref{lem:centralHodge}). We then show that $\mathfrak g$ contains nilpotent matrices given by the periods along $\Gamma$ (Lemmas~\ref{lem:localtest} and~\ref{lem:gammaelements}). Decomposing these matrices under the torus and adding their complex conjugates gives six matrices, which generate $\mathfrak{sp}_6(\C)$ (Lemma~\ref{lem:generation}).

\begin{lemma}\label{lem:centralHodge}
$\Jac(C_{48})$ is isogenous to $E_{\zeta_3}\times E_{\bfi}^2$, where $E_{\zeta_3}$ and $E_{\bfi}$ have complex multiplication by $\Z[\zeta_3]$ and $\Z[\bfi]$. The Hodge group of $H^1(C_{48})$ is the torus $U_{\Q(\sqrt{-3})}\times U_{\Q(\bfi)}$ of norm-one elements, and $(z_1,z_2)\in\C^\times\times\C^\times$ acts on the basis \eqref{eq:centralframe} by
\[
  (b_1,b_2,b_3,a_1,a_2,a_3)\longmapsto(z_1b_1,\ z_2b_2,\ z_2b_3,\ z_1^{-1}a_1,\ z_2^{-1}a_2,\ z_2^{-1}a_3).
\]
\end{lemma}

\begin{proof}
The involution $g^6\colon x\mapsto-x$ has quotient $y^3=x'^2+1$, an elliptic curve with $j=0$. By \eqref{eq:chars}, $g^6$ fixes $b_1$ and acts by $-1$ on $b_2,b_3$, so $b_2,b_3$ span $H^{1,0}$ of the complementary abelian surface $P$. The automorphism $g^9\colon(x,y)\mapsto(\bfi x,y)$ acts on $b_2,b_3$ by $\chi_2^9=\chi_3^9=\bfi$, so $P$ carries a $\Q(\bfi)$-action of signature $(2,0)$ and $P\sim E_{\bfi}^2$. The Hodge group of an elliptic curve with complex multiplication by $K$ is $U_K$ \cite{Mumford}, that of $E_{\bfi}^2$ equals that of $E_{\bfi}$, and since $E_{\zeta_3}$ and $E_{\bfi}$ are not isogenous, the Hodge group of $E_{\zeta_3}\times E_{\bfi}^2$ is the product \cite{Imai}.
\end{proof}

For symmetric $3\times3$ matrices $Z,W$ and any $3\times3$ matrix $B$ write, in the basis $\{b_j,a_j\}$,
\[
  N(Z)=\begin{pmatrix}0&0\\Z&0\end{pmatrix},\ M(W)=\begin{pmatrix}0&W\\0&0\end{pmatrix},\ D(B)=\begin{pmatrix}B&0\\0&-B^{\tns}\end{pmatrix}.
\]
Since $\{b_j,a_j\}$ is a symplectic basis, $\mathfrak{sp}_6(\C)$ consists of the block matrices $\bigl(\begin{smallmatrix}B&W\\Z&-B^{\tns}\end{smallmatrix}\bigr)$ with $Z,W$ symmetric \cite[\S16.1, p.~239]{FultonHarris}, so it is spanned by the matrices $N(Z)$, $M(W)$ and $D(B)$. Multiplying blocks gives
\begin{equation}\label{eq:brackets}
\begin{gathered}
  [N(Z),M(W)]=D(-WZ),\\
  [D(B),N(Z)]=N(-B^{\tns}Z-ZB),\ [D(B),M(W)]=M(BW+WB^{\tns}).
\end{gathered}
\end{equation}

\begin{lemma}\label{lem:localtest}
Let $Y$ be a connected complex manifold with a polarized variation of Hodge structure of weight one, $G$ its generic Hodge group and $\mathfrak g=\Lie(G)\otimes\C$. Let $y_0\in Y$, let $(b,a)$ be a symplectic basis of $H_{y_0}$ with $b\subset H^{1,0}_{y_0}$ and $a\subset H^{0,1}_{y_0}$, and for $y$ near $y_0$ let $T(y)$ be the period matrix in this basis, i.e. the symmetric matrix such that the vectors $b_i+\sum_jT_{ij}(y)a_j$ form a basis of $H^{1,0}_y$, as in \eqref{eq:graph}. Then $N(T(y))\in\mathfrak g$ for $y$ near $y_0$.
\end{lemma}

\begin{proof}
Since $\Hg_{y_0}\subset G$, the complexified Hodge circle at $y_0$ lies in $G_\C$, and $\mathfrak g=\mathfrak g^{-1,1}\oplus\mathfrak g^{0,0}\oplus\mathfrak g^{1,-1}$ with $\mathfrak g^{-1,1}=\mathfrak g\cap\{N(Z)\}$. The period map takes values in $\check D=G(\C)\cdot F^1_{y_0}$ \cite{GGK}, and the injective map $N(Z)\mapsto\exp(N(Z))F^1_{y_0}=\Span(b+aZ)$ from $\mathfrak g^{-1,1}$ to $\check D$ covers a neighborhood of $F^1_{y_0}$. Since $F^1_y=\Span(b+aT(y))$, we get $N(T(y))\in\mathfrak g^{-1,1}$ for $y$ near $y_0$.
\end{proof}

Recall from \S\ref{ss:invariants} the basis $E_1,\dots,E_6$ of the space of symmetric $3\times3$ matrices, in which $Z$ has the coordinates $(Z_{11},Z_{12},Z_{13},Z_{22},Z_{23},Z_{33})$. In the period coordinates of \S\ref{ss:plucker} we have $T=\sum_kt_kE_k$, so $E_k=\partial T/\partial t_k$.

\begin{lemma}\label{lem:gammaelements}
Let $\mathfrak g$ be the complexified Lie algebra of the generic Hodge group of $\Gamma$, written in the basis \eqref{eq:centralframe} of $H^1(C_{48},\C)$. Then $N(E_k)\in\mathfrak g$ and $M(E_k)\in\mathfrak g$ for $k=2,3,4$.
\end{lemma}

\begin{proof}
By \eqref{eq:TGamma}, the period matrix along $\Gamma$ is
\begin{equation}\label{eq:TGammaE}
  T|_\Gamma=q_3\,E_3+q_3^2\bigl(E_2-\tfrac49E_4\bigr)+O(q_3^3).
\end{equation}
Apply Lemma~\ref{lem:localtest} to $\Gamma$ near $q_3=0$, we have $N(T|_\Gamma)\in\mathfrak g$ for all small $q_3$, hence $N(E_3)\in\mathfrak g$ and $N(E_2)-\frac49N(E_4)\in\mathfrak g$. Since $\Hg_0\subset G$ and $\mathfrak g$ is stable under the torus of Lemma~\ref{lem:centralHodge} which acts on $N(E_2)$ by the character $(z_1z_2)^{-1}$ and on $N(E_4)$ by $z_2^{-2}$, so $N(E_2),N(E_4)\in\mathfrak g$.

The Lie algebra $\mathfrak g$ is defined over $\R$, so it is stable under the complex conjugation of $\operatorname{End}(H_{y_0})$ with respect to the real structure, which we denote by a bar. Since $g^*$ is real with the distinct eigenvalues \eqref{eq:chars}, $\bar b_l=c_la_l$ with $c_l\in\C^\times$ for $l=1,2,3$. Let $(i,j)$, $i\le j$, be the position of the nonzero entries of $E_k$ on and above the diagonal, so $(i,j)=(1,2),(1,3),(2,2)$ for $k=2,3,4$. Then
\[
  N(E_k)\colon\ b_i\mapsto a_j,\ b_j\mapsto a_i,\  M(E_k)\colon\ a_i\mapsto b_j,\ a_j\mapsto b_i,
\]
and both send the other basis vectors to $0$. Since $\bar a_l=\bar c_l^{-1}b_l$, the matrix $\overline{N(E_k)}$ maps $a_i\mapsto(c_i\bar c_j)^{-1}b_j$ and $a_j\mapsto(c_j\bar c_i)^{-1}b_i$, and sends the other basis vectors to $0$. As it lies in $\mathfrak{sp}_6(\C)$, the two coefficients are equal, so
\begin{equation}\label{eq:NbarM}
  \overline{N(E_k)}=(c_i\bar c_j)^{-1}M(E_k).
\end{equation}
Thus $M(E_2),M(E_3),M(E_4)\in\mathfrak g$.
\end{proof}

The next lemma shows that these six elements of $\mathfrak g$ already generate $\mathfrak{sp}_6(\C)$.

\begin{lemma}\label{lem:generation}
The six elements $N(E_2),N(E_3),N(E_4),M(E_2),M(E_3),M(E_4)$ generate $\mathfrak{sp}_6(\C)$ as a Lie algebra.
\end{lemma}

\begin{proof}
By \eqref{eq:brackets}, a direct calculation gives
\[
\begin{aligned}
  2N(E_1)&=[[N(E_2),M(E_4)],N(E_2)], & -2M(E_1)&=[[N(E_4),M(E_2)],M(E_2)],\\
  2N(E_6)&=[[N(E_3),M(E_1)],N(E_3)], & -2M(E_6)&=[[N(E_1),M(E_3)],M(E_3)],\\
  N(E_5)&=[[N(E_2),M(E_1)],N(E_3)], & -M(E_5)&=[[N(E_1),M(E_2)],M(E_3)].
\end{aligned}
\]
Therefore, the Lie algebra generated by these $6$ elements contains all $N(E_k)$ and $M(E_k)$. Their brackets $D(-E_lE_k)$ span all $D(B)$, because the products of two symmetric matrices span all $3\times3$ matrices. This gives the dimension count $6+6+9=21=\dim\mathfrak{sp}_6$.
\end{proof}

\begin{corollary}\label{cor:MT}
The generic Hodge group of $\Gamma$ is $\Sp_6$, and the generic Mumford--Tate groups of $\Gamma$ and of $S$ are $\GSp_6$. This proves Theorem~\ref{thm:main}\eqref{it:MT}.
\end{corollary}

\begin{proof}[Proof of Corollary~\ref{cor:component}]
By Theorem~\ref{thm:main}\eqref{it:zero}, the slice \eqref{eq:Fq} is an \'etale chart of $\cM_3$ at $C_{48}$. The induced map of analytic germs $(\C^6,0)\to(M_3,[C_{48}])$ is the quotient by $\operatorname{Aut}(C_{48})$, hence finite and surjective. It follows that $\cZ$ is an irreducible surface through $[C_{48}]$. By Chevalley's theorem, the image of $S$ in $M_3$ is constructible and hence analytically dense in $\cZ$. Thus $12\nu|_S=0$ implies $12\nu=0$ on $\cZ$ by continuity.

Suppose that $\cZ\subsetneq Y$ for an irreducible closed subvariety $Y\subset M_3$ on which $\nu$ takes torsion values. Since $[C_{48}]\in Y$ and $\dim Y\ge3$, the finite quotient map above pulls $Y$ back to a germ at $0$ with an irreducible component of dimension at least three on which $\nu$ takes torsion values. This contradicts Theorem~\ref{thm:main}\eqref{it:zero}. The generic Mumford--Tate group of $\cZ$ is that of $S$, which is $\GSp_6$ by Corollary~\ref{cor:MT}.

For the last assertion, let $W\subset M_3$ be the set of smooth curves $\sum_{k=1}^4c_kL_k^4=0$ as in the corollary. After a linear change of coordinates and a rescaling, $L_k=X_k$ for $k\le3$ and $c_1=1$, so $W$ is constructible and irreducible of dimension at most two. By Proposition~\ref{prop:chart}(3) it contains the image of a nonempty open subset of $S$, which is Zariski dense in $\cZ$. Hence the closure of $W$ is $\cZ$, and $W$ contains a dense open subset of $\cZ$.
\end{proof}

\appendix
\addtocontents{toc}{\protect\setcounter{tocdepth}{2}}
\hypersetup{bookmarksdepth=2}
\refstepcounter{section}
\section*{Appendix. Some proofs and computations}\label{app:proofs}
\subsection{The source equation}\label{ss:app-source}

In this subsection we prove Proposition~\ref{prop:source} and record how a change of flat symplectic frame transforms the polynomial space $\Pi$, the solution space $\Sol$, and the affine lines $\cA_x$ of \S\ref{ss:lines}. In \S\S\ref{ss:app-solutions} and~\ref{ss:app-chart} we apply Corollary~\ref{cor:framecov} to work in a flat symplectic frame adapted to a given plane quartic.

Let $\mathcal N$ denote the subspace of symmetric bilinear forms on $\Sym^2(\C^3)$ spanned by the Hessians $\Hess(\cof_{ij})$ of the six cofactors in \eqref{eq:cof}. Because the six polynomials $\cof_{ij}$ involve pairwise disjoint pairs of entries of $T$, the six matrices $\Hess(\cof_{ij})$ have pairwise disjoint supports and are linearly independent, so $\dim\mathcal N=6$. For any symmetric bilinear form $c$ on $\Sym^2(\C^3)$, define the quartic form $\mathcal R(c)$ on $\C^3$ by
\[
  \mathcal R(c)(\xi)=c(\xi\xi^{\tns},\xi\xi^{\tns})\qquad(\xi\in\C^3).
\]
In terms of the Gram matrix $H$ of $c$ in the basis $(E_1,\dots,E_6)$ and the quadratic monomial vector $m(\xi)$ of \eqref{eq:m}, we have $\mathcal R(c)(\xi)=m(\xi)^{\tns}Hm(\xi)$.

\begin{lemma}\label{lem:R}
The linear map $\mathcal R$ maps the $21$-dimensional space of symmetric bilinear forms on $\Sym^2(\C^3)$ surjectively onto the $15$-dimensional space $\Sym^4(\C^3)^\vee$ of ternary quartic forms, and $\ker\mathcal R=\mathcal N$.
\end{lemma}

\begin{proof}
Every quartic monomial in $(\xi_1,\xi_2,\xi_3)$ factors as a product of two quadratic monomials $m_k(\xi)m_l(\xi)$, so $\mathcal R$ is surjective. Since every $2\times 2$ minor of the rank-one matrix $\xi\xi^{\tns}$ vanishes, we have
\[
  \mathcal R\bigl(\Hess(\cof_{ij})\bigr)(\xi)=2\,\cof_{ij}(\xi\xi^{\tns})=0
\]
for each cofactor $\cof_{ij}$, which gives $\mathcal N\subset\ker\mathcal R$. Since $\dim\ker\mathcal R=21-15=6=\dim\mathcal N$, we conclude that $\ker\mathcal R=\mathcal N$.
\end{proof}

\begin{lemma}\label{lem:framechange}
Let $(b',a')$ be a second flat symplectic frame of $H^1$ over $U$, with associated period matrix $T'$, normalized basis $\omega'$ of $F^1H$ as in \eqref{eq:graph}, wedge product $\Omega'=\omega'_1\wedge\omega'_2\wedge\omega'_3$, and source quartic $Q'(T';\xi)$ defined as in \eqref{eq:Q}. Define the holomorphic matrix-valued function $L\colon U\to\GL_3(\C)$ by $\omega'_k=\sum_{i=1}^3\omega_i L_{ik}$. Then at every point of $U$,
\begin{equation}\label{eq:framechange}
  dT=L^{-\tns}\,dT'\,L^{-1},\qquad \Omega'=\det L\cdot\Omega,\qquad Q'(T';\xi)=\det L\cdot Q(T;L^{-\tns}\xi).
\end{equation}
\end{lemma}

\begin{proof}
Because $\ip{\omega_i}{\omega_j}=0$ and $\ip{\omega_i}{a_j}=\delta_{ij}$, differentiating \eqref{eq:graph} gives $dT_{ij}=\ip{\omega_i}{d\omega_j}$, and similarly $dT'_{kl}=\ip{\omega'_k}{d\omega'_l}$. Substituting $\omega'_l=\sum_{j=1}^3\omega_j L_{jl}$ and using $\ip{\omega'_k}{\omega_j}=0$ yields
\[
  dT'_{kl}=\sum_{i,j=1}^3 L_{ik}\ip{\omega_i}{d\omega_j}L_{jl}=\bigl(L^{\tns}\,dT\,L\bigr)_{kl},
\]
so $dT=L^{-\tns}\,dT'\,L^{-1}$. Taking the exterior product of $\omega'_1,\omega'_2,\omega'_3$ gives $\Omega'=\det L\cdot\Omega$. Finally, if $\mathsf U'$ denotes the transition matrix from $\omega'$ to the residue frame $\omega^F$ in Proposition~\ref{prop:source}, then $\omega^F=\omega\mathsf U=\omega'\mathsf U'$ implies $\mathsf U'=L^{-1}\mathsf U$, and substituting $\mathsf U'=L^{-1}\mathsf U$ into \eqref{eq:Q} gives
\[
  Q'(T';\xi)=\frac{F_x\bigl((\mathsf U')^{\tns}\xi\bigr)}{\det\mathsf U'}=\det L\cdot\frac{F_x\bigl(\mathsf U^{\tns}L^{-\tns}\xi\bigr)}{\det\mathsf U}=\det L\cdot Q(T;L^{-\tns}\xi).\qedhere
\]
\end{proof}

\subsubsection{Proof of Proposition~\ref{prop:source}}\label{sss:source-proof}
Fix a point $x\in U$ and a holomorphic lift $\tilde\nu$ of $N\nu$ on $U$, and abbreviate $\Phi^{\mathrm{raw}}=\Phi^{\mathrm{raw}}_{\tilde\nu}$. We divide the proof into five steps: Steps~1--3 construct a natural $\GL(F^1H_x)$-equivariant isomorphism $\bar{\mathcal R}_x$ from the target of the graded infinitesimal invariant at $x$ to $\Sym^4 F^1H_x\otimes(\det F^1H_x)^{-1}$ sending the graded invariant of $N\nu$ to $D_\xi^2\Phi^{\mathrm{raw}}(x)$; Step~4 compares $\bar{\mathcal R}_x$ with Hain's evaluation of the graded invariant of $\nu$ via Schur's lemma; and Step~5 verifies that $Q(T;\xi)$ in \eqref{eq:Q} is independent of the choice of defining quartic $F_x$.

\emph{Step 1.} Every minor of $T$ is an affine function of $\epsilon$ along each rank-one line $T+\epsilon\,\xi\xi^{\tns}$, so $D_\xi^2\Omega=0$. Differentiating the identity $D_\xi\Phi^{\mathrm{raw}}=\ip{\tilde\nu}{D_\xi\Omega}$ of Lemma~\ref{lem:potential}(2) along $D_\xi$ gives $D_\xi^2\Phi^{\mathrm{raw}}=\ip{D_\xi\tilde\nu}{D_\xi\Omega}$. Consequently $D_\xi^2\Phi^{\mathrm{raw}}(x)=\mathcal R(c_x)(\xi)$, where $c_x$ is the bilinear form on $\Sym^2(\C^3)$ defined by
\[
  c_x(Z,W)=\ip{\partial_Z\tilde\nu(x)}{\partial_W\Omega(x)}\qquad\bigl(Z,W\in\Sym^2(\C^3)\bigr).
\]
Since $\partial_Z\partial_W\Phi^{\mathrm{raw}}(x)-c_x(Z,W)=\ip{\tilde\nu(x)}{\partial_Z\partial_W\Omega(x)}$ is symmetric in $(Z,W)$, the bilinear form $c_x$ is symmetric.

\emph{Step 2.} Put $\Gr^p=\Gr^p_F V_x$, and identify the tangent space $\mathcal T=T_xU$ with $\Sym^2(\C^3)$ via $dT_x$. Recall that the graded infinitesimal invariant $\delta_x(N\nu)$ of Green and Griffiths \cite{Griffiths,Green}, \cite[\S7.1.3]{VoisinII} is the cohomology class of the map $\eta\colon\mathcal T\to\Gr^{-1}$, $\eta(Z)=\partial_Z\tilde\nu(x)\bmod F^0V_x$, in the middle cohomology $\mathcal H_x$ of the Koszul complex
\[
  \Gr^0\longrightarrow\Hom(\mathcal T,\Gr^{-1})\longrightarrow\Hom(\Lambda^2\mathcal T,\Gr^{-2})
\]
induced by the Kodaira--Spencer operators $\theta_W\colon\Gr^p\to\Gr^{p-1}$. By Lemma~\ref{lem:plucker}, the map $W\mapsto\theta_W\Omega(x)=[\partial_W\Omega(x)]$ is a linear isomorphism $\mathcal T\xrightarrow{\sim}\Gr^0$, while the pairing $\ip{\cdot}{\cdot}$ identifies $\Gr^{-1}$ with $(\Gr^0)^\vee$. Assigning to each $\eta\in\Hom(\mathcal T,\Gr^{-1})$ the bilinear form
\[
  c_\eta(Z,W)=\ip{\eta(Z)}{\theta_W\Omega(x)}
\]
therefore identifies $\Hom(\mathcal T,\Gr^{-1})$ with the space of all bilinear forms on $\Sym^2(\C^3)$. For any local section $y$ of $F^{-1}V$, differentiating $\ip{y}{\Omega}=0$ along $W$ shows that $\ip{y(x)}{\partial_W\Omega(x)}=-\ip{\theta_W y(x)}{\Omega(x)}$, so $c_\eta(Z,W)=-\ip{\theta_W\eta(Z)}{\Omega(x)}$. Thus $\eta$ is a Koszul cocycle ($\theta_W\eta(Z)=\theta_Z\eta(W)$) if and only if $c_\eta$ is symmetric. Moreover, for any local section $f$ of $F^0V$, the coboundary $Z\mapsto\theta_Z[f(x)]$ corresponds to the bilinear form
\[
  (Z,W)\longmapsto\ip{\partial_Z f(x)}{\partial_W\Omega(x)}=-\ip{f(x)}{\partial_Z\partial_W\Omega(x)}=-\Hess_x(p_{f(x)})(Z,W).
\]
As $f(x)$ ranges over $F^0V_x$, Lemma~\ref{lem:plucker} shows that $p_{f(x)}$ spans the space of linear combinations of $\cof_{ij}(T-T(x))$ and $\det(T-T(x))$, whose Hessians at $x$ span $\mathcal N$. By Lemma~\ref{lem:R}, passage from $\eta$ to $\mathcal R(c_\eta)$ descends to a linear isomorphism $\bar{\mathcal R}_x\colon\mathcal H_x\xrightarrow{\sim}\Sym^4(\C^3)^\vee$ satisfying $\bar{\mathcal R}_x\bigl(\delta_x(N\nu)\bigr)(\xi)=D_\xi^2\Phi^{\mathrm{raw}}(x)$.

\emph{Step 3.} Let $(b',a')$ be a second flat symplectic frame as in Lemma~\ref{lem:framechange}, with transition matrix $L(x)\in\GL_3(\C)$ satisfying $\omega'(x)=\omega(x)L(x)$. Because $\ip{\partial_Z\tilde\nu(x)}{\Omega(x)}=0$, differentiating $\Omega'=\det L\cdot\Omega$ and substituting $dT=L^{-\tns}\,dT'\,L^{-1}$ from \eqref{eq:framechange} gives
\[
  c'_x(Z',W')=\det L(x)\cdot c_x\bigl(L(x)^{-\tns}Z'L(x)^{-1},\,L(x)^{-\tns}W'L(x)^{-1}\bigr).
\]
Evaluating on $Z'=W'=\xi\xi^{\tns}$ gives $\mathcal R(c'_x)(\xi)=\det L(x)\cdot\mathcal R(c_x)\bigl(L(x)^{-\tns}\xi\bigr)$, which matches the transformation law of an element of $\Sym^4 F^1H_x\otimes(\det F^1H_x)^{-1}$ when written in the basis $\omega'(x)=\omega(x)L(x)$. Viewing $\bar{\mathcal R}_x(\delta)$ as a tensor in $\Sym^4 F^1H_x\otimes(\det F^1H_x)^{-1}$ via the basis $\omega(x)$ therefore defines a $\GL(F^1H_x)$-equivariant isomorphism
\[
  \bar{\mathcal R}_x\colon\mathcal H_x\xrightarrow{\ \sim\ }\Sym^4 F^1H_x\otimes(\det F^1H_x)^{-1}
\]
that is independent of the chosen symplectic frame and natural under symplectic isomorphisms.

\emph{Step 4.} Hain \cite[Prop.~8.2]{Hain} constructs a natural $\GL(F^1H_x)$-equivariant isomorphism from $\mathcal H_x$ onto $\Sym^4 F^1H_x\otimes(\det F^1H_x)^{-1}$ and proves \cite[Thm.~10.2]{Hain} that the image of the graded infinitesimal invariant of $\nu$ under Hain's isomorphism equals $\kappa_1\,\chi_{4,0,-1}(C_x)$ for a nonzero constant $\kappa_1$ and the Teichm\"uller modular form $\chi_{4,0,-1}$. By Cl\'ery, Faber, and van der Geer \cite[Prop.~10.1]{CFvdG}, $\chi_{4,0,-1}(C_x)=\kappa_2\,\mathbf F(C_x)$ for a nonzero constant $\kappa_2$, where
\[
  \mathbf F(C_x)=\frac{F_x(\omega^F_1,\omega^F_2,\omega^F_3)}{\omega^F_1\wedge\omega^F_2\wedge\omega^F_3}\in\Sym^4 F^1H_x\otimes(\det F^1H_x)^{-1}.
\]
Because $\Sym^4 F^1H_x\otimes(\det F^1H_x)^{-1}$ is an irreducible $\GL(F^1H_x)$-module, Schur's lemma implies that $\bar{\mathcal R}_x$ equals $\kappa_3$ times Hain's isomorphism for some nonzero scalar $\kappa_3$. Since both $\bar{\mathcal R}_x$ and Hain's isomorphism are natural under symplectic transformations and $\Sp(H_\R)$ acts transitively on the Siegel upper half-space, the scalar $\kappa_3$ is independent of $x\in U$. Rewriting $\mathbf F(C_x)$ in the basis $\omega(x)=\omega^F(x)\mathsf U(x)^{-1}$ gives the coordinate quartic $F_x(\mathsf U(x)^{\tns}\xi)/\det\mathsf U(x)=Q(T(x);\xi)$. Setting $\kappa=\kappa_1\kappa_2\kappa_3\neq 0$, linearity in $N$ yields $D_\xi^2\Phi^{\mathrm{raw}}=\kappa N\,Q(\cdot\,;\xi)$ in every flat symplectic frame.

\emph{Step 5.} If $F_x(X)$ is replaced by $\tilde F_x(X)=\lambda\,F_x(PX)$ with $\lambda\in\C^\times$ and $P\in\GL_3(\C)$, then a change of variables in the residue integral shows that $\omega^{\tilde F}=\lambda^{-1}(\det P)^{-1}\omega^F P^{-\tns}$, hence $\tilde{\mathsf U}=\lambda^{-1}(\det P)^{-1}\mathsf U P^{-\tns}$. Substituting $\tilde F_x$ and $\tilde{\mathsf U}$ into \eqref{eq:Q} gives
\[
  \frac{\tilde F_x\bigl(\tilde{\mathsf U}^{\tns}\xi\bigr)}{\det\tilde{\mathsf U}}=\frac{\lambda\,F_x\bigl(\lambda^{-1}(\det P)^{-1}P P^{-1}\mathsf U^{\tns}\xi\bigr)}{\lambda^{-3}(\det P)^{-4}\det\mathsf U}=\frac{F_x(\mathsf U^{\tns}\xi)}{\det\mathsf U},
\]
so $Q(T;\xi)$ does not depend on the choice of defining quartic $F_x$.\qed

\begin{corollary}\label{cor:framecov}
In the setting of Lemma~\ref{lem:framechange}, the linear map $\Psi\mapsto\Psi'$, defined on functions of the period coordinates by
\[
  \Psi'(T')=\det L(T')\cdot\Psi\bigl(T(T')\bigr),
\]
maps $\Pi$, $\Sol$, $\cA_x$, and $\C\,d_x$ bijectively onto the corresponding spaces $\Pi'$, $\Sol'$, $\cA'_x$, and $\C\,d'_x$ defined with respect to the flat symplectic frame $(b',a')$.
\end{corollary}

\begin{proof}
By the second identity in \eqref{eq:framechange}, for every $\lambda\in V_\C$ and every holomorphic lift $\tilde\nu$ of $N\nu$ we have
\[
  p'_\lambda(T')=\ip{\lambda}{\Omega'(T')}=\det L(T')\cdot p_\lambda\bigl(T(T')\bigr),\qquad
  \Phi'^{\mathrm{raw}}_{\tilde\nu}(T')=\det L(T')\cdot\Phi^{\mathrm{raw}}_{\tilde\nu}\bigl(T(T')\bigr).
\]
Since the normalization constant $\kappa$ of Proposition~\ref{prop:source} is independent of the symplectic frame, the assignment $\Psi\mapsto\Psi'$ maps $\Pi$ onto $\Pi'$ and $\Sol$ onto $\Sol'$.

Next, let $x\in U$ and suppose that $\Psi\in\Sol$ satisfies $\Psi(T(x))=0$ and $d\Psi(T(x))=0$. Then $\Psi'(T'(x))=0$ and $d\Psi'(T'(x))=0$. Moreover, when differentiating the product $\Psi'(T')=\det L(T')\cdot\Psi(T(T'))$ twice at $T'(x)$, every term containing a first or second derivative of $\det L$ or a second derivative of $T(T')$ is multiplied by $\Psi(T(x))=0$ or by a first partial derivative of $\Psi$ at $T(x)$, and therefore vanishes. By the first identity in \eqref{eq:framechange}, the Hessian of $\Psi'$ at $x$ satisfies
\[
  \Hess_x\Psi'(Z',W')=\det L(x)\cdot\Hess_x\Psi\bigl(L(x)^{-\tns}Z'L(x)^{-1},\,L(x)^{-\tns}W'L(x)^{-1}\bigr).
\]
On the other hand, combining the third identity in \eqref{eq:framechange} with \eqref{eq:catcong} gives
\[
  \Cat\bigl(Q'(x)\bigr)(Z',W')=\det L(x)\cdot\Cat\bigl(Q(x)\bigr)\bigl(L(x)^{-\tns}Z'L(x)^{-1},\,L(x)^{-\tns}W'L(x)^{-1}\bigr).
\]
Thus $\Hess_x\Psi'=\Cat(Q'(x))$ if and only if $\Hess_x\Psi=\Cat(Q(x))$, so $\Psi\mapsto\Psi'$ maps $\cA_x$ onto $\cA'_x$. Finally, $\C\,d_x$ is the subspace of elements of $\Pi$ vanishing to order at least three at $T(x)$, and multiplication by the nonvanishing function $\det L$ together with the biholomorphism $T'\mapsto T(T')$ maps $\C\,d_x$ onto the subspace $\C\,d'_x$ of elements of $\Pi'$ vanishing to order at least three at $T'(x)$.
\end{proof}

\subsection{Solutions of the source equation}\label{ss:app-solutions}

In this subsection we prove Proposition~\ref{prop:homog} and Lemma~\ref{lem:lines}, and then establish the differential criterion (Proposition~\ref{prop:criterion}) used in \S\ref{sss:transport-proof} to prove Proposition~\ref{prop:transport}.

\subsubsection{Homogeneous solutions}\label{sss:homogeneous}
\begin{proof}[Proof of Proposition~\ref{prop:homog}]
Every polynomial in $\Pi$ is a linear combination of $1$, the entries of $T$, the $2\times 2$ cofactors of $T$, and $\det T$. Along any rank-one line $T+\epsilon\,\xi\xi^{\tns}$, each of these minors is an affine function of $\epsilon$, so every element of $\Pi$ satisfies $D_\xi^2\Psi=0$ for all $\xi\in\C^3$.

Conversely, let $\Psi$ be a holomorphic function on a connected open subset $W\subset\Sym^2(\C^3)$ satisfying $D_\xi^2\Psi=0$ for all $\xi\in\C^3$. Fix $T_0\in W$ and expand $\Psi(T_0+Y)=\sum_{d\ge 0}\Psi_d(Y)$ into homogeneous polynomials $\Psi_d$ of degree $d$ on a ball around the origin. Because $D_\xi^2$ is a constant-coefficient homogeneous second-order differential operator, each homogeneous component $P=\Psi_d$ satisfies $D_\xi^2 P=0$ on $\Sym^2(\C^3)$ for all $\xi\in\C^3$.

For any three vectors $\xi_{(1)},\xi_{(2)},\xi_{(3)}\in\C^3$, consider the polynomial
\[
  f(\epsilon_1,\epsilon_2,\epsilon_3)=P\Bigl(\sum_{k=1}^3\epsilon_k\,\xi_{(k)}\xi_{(k)}^{\tns}\Bigr).
\]
Because $\partial_{\epsilon_k}^2 f=(D_{\xi_{(k)}}^2 P)\bigl(\sum_{l=1}^3\epsilon_l\,\xi_{(l)}\xi_{(l)}^{\tns}\bigr)=0$, the polynomial $f$ has degree at most one in each variable $\epsilon_k$, while also being homogeneous of total degree $d$ in $(\epsilon_1,\epsilon_2,\epsilon_3)$. Since every symmetric $3\times 3$ matrix over $\C$ can be written in the form $\sum_{k=1}^3\xi_{(k)}\xi_{(k)}^{\tns}$, we analyze $P$ according to its degree $d$:
\begin{itemize}
\item If $d\ge 4$, no nonzero homogeneous polynomial of degree $d$ in $(\epsilon_1,\epsilon_2,\epsilon_3)$ has degree at most one in each variable, so $f=0$ for all $\xi_{(1)},\xi_{(2)},\xi_{(3)}$, hence $P=0$.
\item If $d=3$, then $f(\epsilon_1,\epsilon_2,\epsilon_3)$ must be a scalar multiple of $\epsilon_1\epsilon_2\epsilon_3$. Setting $\epsilon_3=0$ shows that $P(\xi_{(1)}\xi_{(1)}^{\tns}+\xi_{(2)}\xi_{(2)}^{\tns})=0$ for all $\xi_{(1)},\xi_{(2)}\in\C^3$, so $P$ vanishes on the locus of symmetric matrices of rank at most two. Because $\{\det Y=0\}\subset\Sym^2(\C^3)$ is an irreducible cubic hypersurface, $P$ is a scalar multiple of $\det Y$.
\item If $d=2$, setting $\epsilon_2=\epsilon_3=0$ gives $P(\xi_{(1)}\xi_{(1)}^{\tns})=0$ for all $\xi_{(1)}\in\C^3$, which means $\mathcal R(\Hess P)=0$. By Lemma~\ref{lem:R}, $P$ is a linear combination of the six cofactors $\cof_{ij}(Y)$.
\end{itemize}
Thus $\Psi(T_0+Y)=\Psi_0+\Psi_1(Y)+\Psi_2(Y)+\Psi_3(Y)$ belongs to $\Pi$ as a polynomial in $Y$. Because $\Pi$ is invariant under translations $Y\mapsto T-T_0$, the Taylor expansion of $\Psi$ around $T_0$ coincides with a polynomial in $\Pi$, and the identity theorem on the connected open set $W$ gives $\Psi\in\Pi$.
\end{proof}

\subsubsection{Third derivatives and the lines}\label{sss:jets}
\begin{lemma}\label{lem:third}
Let $\Psi$ be a holomorphic solution of $D_\xi^2\Psi=Q(\cdot\,;\xi)$ near a point $x\in\mathsf B$. Then the third-derivative tensor $\partial^3\Psi(x)=(\partial_i\partial_j\partial_l\Psi(x))_{i,j,l=1}^6$ admits the decomposition
\[
  \partial^3\Psi(x)=K^0_x+k\,\partial^3\!\det,\qquad k=\partial_1\partial_4\partial_6\Psi(x),
\]
where $K^0_x$ is the unique symmetric $3$-tensor on $\C^6$ satisfying $(K^0_x)_{146}=0$ and
\begin{equation}\label{eq:ninety}
  \sum_{i,j=1}^6 m_i(\xi)m_j(\xi)\,K_{ijl}=\partial_l Q(x;\xi)\qquad(\xi\in\C^3,\ l=1,\dots,6).
\end{equation}
\end{lemma}

\begin{proof}
Differentiating the equation $D_\xi^2\Psi(T)=Q(T;\xi)$ with respect to $t_l$ at $T=x$ shows that $K=\partial^3\Psi(x)$ solves the linear system \eqref{eq:ninety}. If $K^{\mathrm{hom}}$ is any symmetric $3$-tensor on $\C^6$ solving the corresponding homogeneous system $\sum_{i,j=1}^6 m_i(\xi)m_j(\xi)K^{\mathrm{hom}}_{ijl}=0$ for all $\xi\in\C^3$ and $l=1,\dots,6$, then the homogeneous cubic polynomial
\[
  P(Y)=\frac16\sum_{i,j,l=1}^6 K^{\mathrm{hom}}_{ijl}\,Y_i Y_j Y_l
\]
satisfies $\partial^3 P=K^{\mathrm{hom}}$ and $\partial_l(D_\xi^2 P)=0$ for all $l=1,\dots,6$, hence $D_\xi^2 P=0$ because $D_\xi^2 P$ is linear. Proposition~\ref{prop:homog} implies $P\in\C\det Y$, so $K^{\mathrm{hom}}\in\C\,\partial^3\!\det$. Since $\partial_1\partial_4\partial_6\det T=\partial_{T_{11}}\partial_{T_{22}}\partial_{T_{33}}\det T=1$, the kernel $\C\,\partial^3\!\det$ is transverse to the hyperplane $\{K_{146}=0\}$, which gives both the uniqueness of $K^0_x$ and the decomposition $\partial^3\Psi(x)=K^0_x+\partial_1\partial_4\partial_6\Psi(x)\,\partial^3\!\det$.
\end{proof}

\begin{proof}[Proof of Lemma~\ref{lem:lines}]
Fix a reference solution $\Phi_*\in\Sol$. Every element $\Psi\in\Sol$ has the form $\Psi=\Phi_*+p$ with $p\in\Pi$, and expanding $p$ around $x$ in $Y=T-x$ gives
\[
  p(T)=p_0+p_1(Y)+p_2(Y)+c\det Y,
\]
where $p_0\in\C$, $p_1$ is a linear form in $Y$, $p_2$ is a linear combination of the six cofactors $\cof_{ij}(Y)$, and $c\in\C$. Imposing $\Psi(x)=0$ and $d\Psi(x)=0$ uniquely determines $p_0=-\Phi_*(x)$ and $p_1=-d\Phi_*(x)$, while leaving $\Hess_x\Psi=\Hess_x\Phi_*+\Hess p_2$. Because $\Phi_*$ solves $D_\xi^2\Phi_*=Q(\cdot\,;\xi)$, evaluating at $x$ and using \eqref{eq:CatQuartic} gives
\[
  \mathcal R(\Hess_x\Phi_*)(\xi)=Q(x;\xi)=\mathcal R\bigl(\Cat(Q(x))\bigr)(\xi)\qquad(\xi\in\C^3).
\]
Hence $\Cat(Q(x))-\Hess_x\Phi_*\in\ker\mathcal R=\mathcal N$ by Lemma~\ref{lem:R}. Since $p_2\mapsto\Hess p_2$ is an isomorphism from the $6$-dimensional span of $\cof_{ij}(Y)$ onto $\mathcal N$, there is a unique choice of $p_2$ for which $\Hess_x\Psi=\Cat(Q(x))$, while the coefficient $c$ of $d_x(T)=\det(T-x)$ remains arbitrary. Thus $\cA_x$ is an affine line in $\Sol$ with direction $\C\,d_x$.
\end{proof}

\subsubsection{The transport criterion}\label{sss:transport-criterion}
To test when a holomorphic map $\sigma\colon M\to\Sol$ satisfying $\sigma(m)\in\cA_{\iota(m)}$ has differential $d\sigma_m(T_mM)$ contained in the line direction $\C\,d_{\iota(m)}$ as in Proposition~\ref{prop:transport}, we differentiate the defining conditions of $\cA_{\iota(m)}$ in a flat symplectic frame adapted to a fixed point $x=\iota(m_0)$. This requires an explicit formula for the first partial derivatives of the source quartic $Q$ at $x$, which we record in Lemma~\ref{lem:movingframe}.

Fix a point $x\in\mathsf B$, a plane quartic form $F$ defining the canonical curve $C_x$, and a flat symplectic frame $(b',a')$ on $U$ such that $T'(x)=0$ and $(b'_1,b'_2,b'_3)$ coincides at $x$ with the residue frame $\omega^F$ of Proposition~\ref{prop:source}. Then the transition matrix $\mathsf U'$ of Proposition~\ref{prop:source} in the frame $(b',a')$ satisfies $\mathsf U'(x)=I_3$, so $Q'(0;\xi)=F(\xi)$. Write $(t'_1,\dots,t'_6)$ for the coordinates of $T'$ and $\partial'_j=\partial/\partial t'_j$. Let $G_1,\dots,G_6$ be quartic forms such that the $6$-parameter deformation
\[
  F_\epsilon=F+\sum_{j=1}^6\epsilon_j G_j\qquad(\epsilon\in\C^6\text{ near }0)
\]
has period coordinates $T'(\epsilon)=\epsilon+O(|\epsilon|^2)$. Since $\omega'_k(0)=b'_k$ and $\partial_{\epsilon_j}\omega'_i(T'(\epsilon))\big|_{\epsilon=0}$ equals $\sum_{k=1}^3(E_j)_{ik}\,a'_k$, differentiating the relation $\omega^{F_\epsilon}_i=\sum_{k=1}^3\omega'_k(T'(\epsilon))\,\mathsf U'_{ki}(\epsilon)$ at $\epsilon=0$ with respect to $\epsilon_j$ yields
\begin{equation}\label{eq:holblock}
  \partial_{\epsilon_j}\omega^{F_\epsilon}_i\big|_{\epsilon=0}=\sum_{k=1}^3(\alpha_j)_{ki}\,b'_k+\sum_{k=1}^3(E_j)_{ik}\,a'_k,\qquad \alpha_j:=\partial_{\epsilon_j}\mathsf U'(0).
\end{equation}
We call the $3\times 3$ matrix $\alpha_j$ the \emph{holomorphic block} associated with the deformation direction $G_j$.

\begin{lemma}\label{lem:movingframe}
In the adapted flat symplectic frame $(b',a')$ above, the partial derivatives of the source quartic $Q'(T';\xi)$ at $T'(x)=0$ are given for $j=1,\dots,6$ by
\[
  \partial'_j Q'(0;\xi)=Q_j(\xi):=G_j(\xi)+\bigl(\rho(\alpha_j)F\bigr)(\xi),
\]
where for any $3\times 3$ matrix $\alpha$ the first-order differential operator $\rho(\alpha)$ acts on quartic forms by
\[
  \bigl(\rho(\alpha)F\bigr)(\xi)=\sum_{i=1}^3\partial_i F(\xi)\,\bigl(\alpha^{\tns}\xi\bigr)_i-\tr(\alpha)\,F(\xi).
\]
\end{lemma}

\begin{proof}
Pulling back \eqref{eq:Q} along $\epsilon\mapsto T'(\epsilon)$ gives
\[
  Q'\bigl(T'(\epsilon);\xi\bigr)=\frac{F_\epsilon\bigl(\mathsf U'(\epsilon)^{\tns}\xi\bigr)}{\det\mathsf U'(\epsilon)}.
\]
Since $T'(\epsilon)=\epsilon+O(|\epsilon|^2)$, $\mathsf U'(0)=I_3$, $\partial_{\epsilon_j}F_\epsilon\big|_{\epsilon=0}=G_j$, and $\partial_{\epsilon_j}\mathsf U'(0)=\alpha_j$, differentiating both sides with respect to $\epsilon_j$ at $\epsilon=0$ by the product and chain rules yields $\partial'_j Q'(0;\xi)=G_j(\xi)+\sum_{i=1}^3\partial_i F(\xi)(\alpha_j^{\tns}\xi)_i-\tr(\alpha_j)F(\xi)$.
\end{proof}

\begin{proposition}\label{prop:criterion}
Let $M$ be a complex manifold, and let $\iota\colon M\to\mathsf B$ and $\sigma\colon M\to\Sol$ be holomorphic maps such that $\iota(m_0)=x$ for a point $m_0\in M$ and $\sigma(m)\in\cA_{\iota(m)}$ for all $m\in M$. Fix an adapted flat symplectic frame $(b',a')$ at $x$ as above, let $\Psi\mapsto\Psi'$ be the frame-change isomorphism of Corollary~\ref{cor:framecov}, set $k_0=\partial'_1\partial'_4\partial'_6\,\sigma(m_0)'(0)$, and let $K^0$ be the symmetric $3$-tensor of Lemma~\ref{lem:third} at $T'(x)=0$ solving \eqref{eq:ninety} with right-hand sides $Q_1,\dots,Q_6$ from Lemma~\ref{lem:movingframe}. For a tangent vector $v\in T_{m_0}M$, let $Z'\in\C^6$ be the coordinate vector of $d(T'\circ\iota)_{m_0}(v)$. Then $d\sigma_{m_0}(v)\in\C\,d_x$ if and only if both of the following identities hold:
\begin{enumerate}
\item[(i)] $\Cat(F)\,Z'=0$;
\item[(ii)] $K^0(Z',\cdot,\cdot)+k_0\,\partial^3\!\det(Z',\cdot,\cdot)=\Cat\bigl(\sum_{j=1}^6 Z'_j Q_j\bigr)$.
\end{enumerate}
\end{proposition}

\begin{proof}
Because the linear isomorphism $\Psi\mapsto\Psi'$ of Corollary~\ref{cor:framecov} does not depend on $m\in M$, it sends $\sigma(m)\in\cA_{\iota(m)}$ to $\sigma'(m):=\sigma(m)'\in\cA'_{\iota(m)}$ for every $m\in M$, and satisfies $d\sigma_{m_0}(v)\in\C\,d_x$ if and only if $\delta':=d\sigma'_{m_0}(v)\in\Pi'$ lies in $\C\,d'_x$. Put $\Psi'=\sigma'(m_0)\in\cA'_x$ and $y(m)=T'(\iota(m))$, so that $y(m_0)=0$ and $dy_{m_0}(v)=Z'$. Along $M$ we have the three identities
\[
  \sigma'(m)\bigl(y(m)\bigr)=0,\qquad \partial'_k\sigma'(m)\bigl(y(m)\bigr)=0,\qquad \partial'_k\partial'_l\sigma'(m)\bigl(y(m)\bigr)=\Cat\bigl(Q'(y(m))\bigr)_{kl}
\]
for all $k,l\in\{1,\dots,6\}$. Differentiating these three identities at $m=m_0$ in the direction $v$, and substituting $d\Psi'(0)=0$, $\Hess_0\Psi'=\Cat(Q'(0))=\Cat(F)$, and $\partial'_j Q'(0)=Q_j$ from Lemma~\ref{lem:movingframe}, gives
\[
  \delta'(0)=0,\qquad d\delta'(0)=-\Cat(F)\,Z',\qquad \Hess_0\delta'=\Cat\Bigl(\sum_{j=1}^6 Z'_j Q_j\Bigr)-\partial^3\Psi'(0)(Z',\cdot,\cdot).
\]
An element $\delta'\in\Pi'$ belongs to $\C\,d'_x=\C\det T'$ if and only if $\delta'(0)=0$, $d\delta'(0)=0$, and $\Hess_0\delta'=0$. Substituting $\partial^3\Psi'(0)=K^0+k_0\,\partial^3\!\det$ from Lemma~\ref{lem:third} shows that $\delta'\in\C\,d'_x$ holds if and only if conditions~(i) and~(ii) hold.
\end{proof}

\subsection{The slice at \texorpdfstring{$C_{48}$}{C48}}\label{ss:app-slice}

In this subsection we prove Propositions~\ref{prop:surface}, \ref{prop:periods}, and~\ref{prop:twojet} for the deformation slice $F_q$ of \eqref{eq:Fq}, and we verify Theorem~\ref{thm:main}\eqref{it:picard} by computing the intersection of $S_0$ with the Picard locus (\S\ref{sss:picard-branch}).

\subsubsection{Proof of Proposition~\ref{prop:surface}}\label{sss:surface-proof}
Applying formula \eqref{eq:Cat} to the quartic family $F_q$ of \eqref{eq:Fq} yields the symmetric $6\times 6$ middle catalecticant matrix
\begin{equation}\label{eq:CatFq}
\Cat(F_q)=\begin{pmatrix}
1&0&0&-\frac{q_4}{18}&-\frac{2q_6}{9}&-\frac{2q_5}{9}\\[2pt]
0&-\frac{2q_4}{9}&-\frac{4q_6}{9}&0&0&-\frac{2q_3}{9}\\[2pt]
0&-\frac{4q_6}{9}&-\frac{8q_5}{9}&0&-\frac{4q_3}{9}&-\frac{2q_2}{3}\\[2pt]
-\frac{q_4}{18}&0&0&0&-\frac12&0\\[2pt]
-\frac{2q_6}{9}&0&-\frac{4q_3}{9}&-\frac12&0&-\frac{2q_1}{3}\\[2pt]
-\frac{2q_5}{9}&-\frac{2q_3}{9}&-\frac{2q_2}{3}&0&-\frac{2q_1}{3}&1
\end{pmatrix},
\end{equation}
and expanding the cubic Dixmier invariant \eqref{eq:I3} on $F_q$ gives
\begin{equation}\label{eq:J3}
  J_3(q):=-162\,I_3(F_q)=324q_1-9q_4^2-72q_5q_6-24q_1q_4q_6+8q_3^2q_4 .
\end{equation}
Introduce the auxiliary polynomials
\[
  u_1=q_5-\tfrac13 q_1 q_4,\qquad u_2=4q_4 q_6+81,\qquad u_3=36u_1^2-9u_2,
\]
together with
\begin{equation}\label{eq:g123}
\begin{aligned}
  g_1&=q_4 u_3-2q_3^2 u_2,\\
  g_2&=3q_6 u_3+12q_3^2 q_4 u_1-9q_2 q_3 u_2,\\
  g_3&=-2q_5 u_3-24q_2 q_3 q_4 u_1+9q_2^2 u_2+4q_3^2 q_4^2 .
\end{aligned}
\end{equation}
The principal $4\times 4$ submatrix of $\Cat(F_q)$ indexed by rows and columns $\{1,4,5,6\}$ has determinant $u_3/2916$, whose value at $q=0$ is $-729/2916=-\tfrac14\neq 0$. On the open neighborhood $\{u_3\neq 0\}$ of $q=0$, block Gaussian elimination with respect to the $\{1,4,5,6\}$ block reduces $\Cat(F_q)$ to block-diagonal form whose complementary $2\times 2$ Schur complement on the indices $\{2,3\}$ is
\[
  \frac{1}{u_3}\begin{pmatrix}-\frac29 g_1&-\frac{4}{27}g_2\\[4pt]-\frac{4}{27}g_2&\frac49 g_3\end{pmatrix}.
\]
In particular, near $q=0$ the ideal of $5\times 5$ minors of $\Cat(F_q)$ coincides with the ideal generated by $(g_1,g_2,g_3)$, so $\rank\Cat(F_q)\le 4$ and $I_3(F_q)=0$ hold near $q=0$ if and only if $g_1(q)=g_2(q)=g_3(q)=J_3(q)=0$.

Expanding $g_1,g_2,g_3,J_3$ around $q=0$ up to quadratic terms gives
\[
\begin{aligned}
  g_1&=-729q_4-162q_3^2+O(|q|^3), & g_2&=-2187q_6-729q_2 q_3+O(|q|^3),\\
  g_3&=1458q_5+729q_2^2+O(|q|^3), & J_3&=324q_1-9q_4^2-72q_5 q_6+O(|q|^3).
\end{aligned}
\]
At $q=0$, all first partial derivatives of $(g_1,g_2,g_3,J_3)$ with respect to $(q_2,q_3)$ vanish, whereas the Jacobian matrix with respect to $(q_4,q_6,q_5,q_1)$ is
\[
  \frac{\partial(g_1,g_2,g_3,J_3)}{\partial(q_4,q_6,q_5,q_1)}(0)=\operatorname{diag}(-729,-2187,1458,324),
\]
which is invertible. By the implicit function theorem, near $q=0$ the equations $g_1=g_2=g_3=J_3=0$ define a smooth surface germ $S_0$ expressed as the graph of a holomorphic map $(q_2,q_3)\mapsto(q_1,q_4,q_5,q_6)$ vanishing to second order at $(0,0)$. Solving the quadratic expansions above for $q_4,q_5,q_6$ and substituting them into $J_3(q)=0$ yields $q_4=-\tfrac29 q_3^2+O(3)$, $q_5=-\tfrac12 q_2^2+O(3)$, $q_6=-\tfrac13 q_2 q_3+O(3)$, and $324q_1=9q_4^2+72q_5 q_6+24q_1 q_4 q_6-8q_3^2 q_4=O(4)$, establishing \eqref{eq:Sparam}.\qed

\subsubsection{The Picard branch}\label{sss:picard-branch}
Consider the coordinate subspace $\Lambda_{\mathrm{Pic}}=\{q_1=q_3=q_4=q_6=0\}\subset\C^6$. For $q\in\Lambda_{\mathrm{Pic}}$, the quartic
\[
  F_q=X_1^4+X_3^4-X_2^3 X_3-\tfrac43\bigl(q_2 X_1 X_3^3+q_5 X_1^2 X_3^2\bigr)
\]
is invariant under the order-$3$ automorphism $X_2\mapsto\zeta_3 X_2$; in the affine chart $X_3=1$ with $(x,y)=(X_1,X_2)$, the curve $C_q$ is the Picard curve
\[
  y^3=x^4+\mu_2 x^2+\mu_1 x+1,\qquad \mu_2=-\tfrac43 q_5,\quad \mu_1=-\tfrac43 q_2.
\]
Restricting \eqref{eq:J3} and \eqref{eq:g123} to $\Lambda_{\mathrm{Pic}}$ gives $u_1=q_5$, $u_2=81$, $g_1=g_2=J_3=0$, and
\begin{equation}\label{eq:picardbranch}
  g_3\big|_{\Lambda_{\mathrm{Pic}}}=729\bigl(2q_5+q_2^2-\tfrac{8}{81}q_5^3\bigr)=-\tfrac{243}{16}\bigl(72\mu_2-2\mu_2^3-27\mu_1^2\bigr).
\end{equation}
Consequently $S_0\cap\Lambda_{\mathrm{Pic}}$ is the smooth curve germ $\{q_1=q_3=q_4=q_6=0,\ 2q_5+q_2^2-\tfrac{8}{81}q_5^3=0\}$ at $q=0$ with tangent direction $\partial_{q_2}$, which coincides with the one-parameter family of Picard curves with torsion Ceresa class in \cite[Thm.~C]{LagaShnidman2} (specialized to $\mu_0=1$). Note that the curve germ $\Gamma=\{q_2=q_3^2\}\subset S_0$ of Proposition~\ref{prop:periods}(2) has tangent direction $\partial_{q_3}$ at $q=0$ and therefore meets $S_0\cap\Lambda_{\mathrm{Pic}}$ transversely at $q=0$. This proves Theorem~\ref{thm:main}\eqref{it:picard}.

\subsubsection{Proof of Proposition~\ref{prop:periods}}\label{sss:periods-proof}
We compute the period expansion near $q=0$ using Griffiths' residue representation of $H^1(C_q,\C)$ and reduction of pole order \cite{GriffithsRational}, \cite[\S\S6.1--6.2]{VoisinII}. With the quintic monomials $R_1,R_2,R_3$ of \eqref{eq:centralframe}, the six residue classes
\[
  b_k(q)=\Res\frac{3X_k\,\Omega_{\mathbb P^2}}{F_q},\qquad a_k(q)=\Res\frac{R_k\,\Omega_{\mathbb P^2}}{F_q^2}\qquad(k=1,2,3)
\]
form a holomorphic moving frame of $H^1(C_q,\C)$ on a neighborhood of $q=0$ extending the central symplectic basis \eqref{eq:centralframe} at $q=0$. Differentiating $b_k(q)$ and $a_k(q)$ with respect to $q_j$ produces rational $2$-forms with poles of orders $2$ and $3$ along $C_q$. Because the Jacobian ring $R_{F_0}$ vanishes in degree $9$ and is spanned in degree $5$ by the classes of $R_1,R_2,R_3$, for $q$ near $0$ every homogeneous polynomial of degree $9$ lies in $(\partial_1 F_q,\partial_2 F_q,\partial_3 F_q)$ and every quintic decomposes uniquely as $\sum_{i=1}^3 A_i\,\partial_i F_q+\sum_{k=1}^3 v_k R_k$ with quadratic forms $A_i$ and scalars $v_k\in\C$. Applying Griffiths' pole-reduction formula expresses the Gauss--Manin derivatives as $\nabla_{\partial_{q_j}}(b(q),a(q))=(b(q),a(q))\,\Theta_j(q)$ for $6\times 6$ matrices $\Theta_1(q),\dots,\Theta_6(q)$ of rational functions regular at $q=0$. Let $\mathsf Y(q)\in\GL_6(\C)$ be the matrix expressing the moving frame $(b(q),a(q))$ in the flat extension of $(b(0),a(0))$, so that
\[
  d\mathsf Y(q)=\mathsf Y(q)\sum_{j=1}^6\Theta_j(q)\,dq_j,\qquad \mathsf Y(0)=I_6.
\]
Writing $\mathsf Y(q)=\bigl(\begin{smallmatrix}\mathsf Y_{11}(q)&\mathsf Y_{12}(q)\\\mathsf Y_{21}(q)&\mathsf Y_{22}(q)\end{smallmatrix}\bigr)$ in $3\times 3$ blocks, the normalized frame \eqref{eq:graph} is $b(q)\mathsf Y_{11}(q)^{-1}$, so the period matrix is $T(q)=\mathsf Y_{21}(q)\mathsf Y_{11}(q)^{-1}$.

For statement~(1) of Proposition~\ref{prop:periods}, differentiating $T(q)=\mathsf Y_{21}(q)\mathsf Y_{11}(q)^{-1}$ at $q=0$ gives $(\partial T/\partial q_j)(0)=(\Theta_j(0))_{21}$, and direct pole reduction at $F_0$ yields $(\Theta_j(0))_{21}=E_j$ for $j=1,\dots,6$. Thus $T(q)=q+O(|q|^2)$. In particular, the differential $dT_0$ is an isomorphism onto $\Sym^2(\C^3)$, so the Kodaira--Spencer map of the slice at $q=0$ is an isomorphism and the slice is a local universal deformation of $C_{48}$.

For statement~(2) of Proposition~\ref{prop:periods}, restricting \eqref{eq:Sparam} to $\Gamma=\{q_2=q_3^2\}\subset S_0$ gives
\[
  q\big|_\Gamma=\bigl(0,\ q_3^2,\ q_3,\ -\tfrac29 q_3^2,\ 0,\ 0\bigr)+O(q_3^3).
\]
Expanding $\mathsf Y|_\Gamma=I_6+q_3\mathsf Y_1+q_3^2\mathsf Y_2+O(q_3^3)$ via $d\mathsf Y=\mathsf Y\sum_{j=1}^6\Theta_j\,dq_j$ gives
\[
  \mathsf Y_1=\Theta_3(0),\qquad \mathsf Y_2=\tfrac12\Bigl(\Theta_3(0)^2+\partial_{q_3}\Theta_3(0)+2\Theta_2(0)-\tfrac49\Theta_4(0)\Bigr).
\]
Direct pole reduction at $q=0$ shows that $(\mathsf Y_1)_{11}=(\Theta_3(0))_{11}=0$, $(\mathsf Y_1)_{21}=E_3$, and $(\mathsf Y_2)_{21}=E_2-\tfrac49 E_4$. Since $\mathsf Y_{11}|_\Gamma=I_3+O(q_3^2)$, we obtain
\[
  T\big|_\Gamma=\mathsf Y_{21}\mathsf Y_{11}^{-1}\big|_\Gamma=q_3(\mathsf Y_1)_{21}+q_3^2(\mathsf Y_2)_{21}+O(q_3^3)=q_3 E_3+q_3^2\bigl(E_2-\tfrac49 E_4\bigr)+O(q_3^3),
\]
which in coordinates is \eqref{eq:TGamma}.\qed

\subsubsection{Proof of Proposition~\ref{prop:twojet}}\label{sss:two-jet-proof}
By Lemma~\ref{lem:plucker}, for each $x\in U$ the linear evaluation map $V_\C\to\C^7$, $\lambda\mapsto\bigl(p_\lambda(x),\partial_1 p_\lambda(x),\dots,\partial_6 p_\lambda(x)\bigr)$, has kernel $F^0V_x$, and therefore induces a trivialization of holomorphic vector bundles $\cV/F^0\cV\xrightarrow{\sim}\cO_U^7$. Under this trivialization, the condition that $x\mapsto h\bmod F^0V_x$ vanishes along $\Gamma$ to order at least $3$ at $q_3=0$ means that each of the seven functions $p_h|_\Gamma$ and $(\partial_k p_h)|_\Gamma$ ($k=1,\dots,6$) vanishes to order at least $3$ at $q_3=0$.

Since $h\in F^0V_0$, Lemma~\ref{lem:plucker} implies that $p_h(0)=0$ and $dp_h(0)=0$, so $p_h\in\Pi$ has the unique expansion
\[
  p_h(T)=\sum_{1\le i\le j\le 3} y_{ij}\,\cof_{ij}(T)+y_0\det T
\]
for a coefficient vector $y=(y_{11},y_{12},y_{13},y_{22},y_{23},y_{33},y_0)\in\C^7$, with $h=0$ if and only if $y=0$. Denote by $[f]_n$ the coefficient of $q_3^n$ in the Taylor series of $f|_\Gamma$ at $q_3=0$. Differentiating the cofactors \eqref{eq:cof} and $\det T$ with respect to $t_1,\dots,t_6$ and substituting the period expansion \eqref{eq:TGamma} yields the seven Taylor coefficients
\begin{equation}\label{eq:detect}
\begin{gathered}
  [\partial_2 p_h]_1=y_{23},\qquad [\partial_3 p_h]_1=-2y_{22},\qquad [\partial_4 p_h]_1=-y_{13},\qquad [\partial_5 p_h]_1=y_{12},\\
  [\partial_1 p_h]_2=-\tfrac49 y_{33},\qquad [\partial_4 p_h]_2=-y_0,\qquad [\partial_6 p_h]_2=-\tfrac49 y_{11}-y_{12}.
\end{gathered}
\end{equation}
The $7\times 7$ linear system in $(y_{11},y_{12},y_{13},y_{22},y_{23},y_{33},y_0)$ formed by equating the seven expressions in \eqref{eq:detect} to zero has determinant $-\tfrac{32}{81}\neq 0$, which forces $y=0$ and hence $h=0$.

In particular, every vector $h\in K_{N_0}$ satisfies $h\bmod F^0V_x=0$ identically on $N_0\supset\Gamma$, so $K_{N_0}=0$. Likewise, for the variation restricted to $N_0$, any $h\in K^{(2)}_0$ vanishes along $\Gamma$ to order at least $3$ at $0$, giving $K^{(2)}_0=0$. Because $K^{(1)}_0\supset F^1V_0=\C\,\Omega(0)\neq 0$ by Lemma~\ref{lem:Kstab}(2), the stabilization order of Lemma~\ref{lem:Kstab}(1) on $N_0$ at $0$ is $r_0(0)=2$.\qed

\subsection{The chart of sums of fourth powers}\label{ss:app-chart}

In this subsection we prove Propositions~\ref{prop:chart} and~\ref{prop:transport}. To verify the hypotheses of the transport criterion (Proposition~\ref{prop:criterion}) along the family $F_c$ of \eqref{eq:chart}, we construct explicit Bezoutian quartics $G_1,\dots,G_6$ dual to the period coordinates (\S\ref{sss:period-directions}), compute the associated holomorphic blocks via Griffiths pole reduction (\S\ref{sss:holomorphic-blocks}), and verify solvability, Hessian transport, and period tangency as rational-function identities over $\Q(c_2,c_3)$ (\S\ref{sss:identities}).

\begin{lemma}\label{lem:chartcat}
Let $L_1,L_2,L_3$ be linearly independent linear forms on $\C^3$, put $L_4=L_1+L_2+L_3$, write $L_k=\lambda_k\cdot X$ with $\lambda_k\in\C^3$ for $k=1,\dots,4$, and consider the quartic $F=\sum_{k=1}^4 c_k L_k^4$ for $c=(c_1,c_2,c_3,c_4)\in\C^4$.
\begin{enumerate}
\item The cubic Dixmier invariant \eqref{eq:I3} of $F$ is
\[
  I_3(F)=6\det(\lambda_1,\lambda_2,\lambda_3)^4\,e_3(c_1,c_2,c_3,c_4).
\]
\item If $c_1 c_2 c_3 c_4\neq 0$, then $\rank\Cat(F)=4$, and $\ker\Cat(F)$ consists of all symmetric $3\times 3$ matrices $W$ satisfying $\lambda_k^{\tns}W\lambda_k=0$ for $k=1,2,3,4$ (geometrically, the pencil of conics passing through the four points $[\lambda_1],\dots,[\lambda_4]\in\mathbb P^2$). When $(L_1,L_2,L_3)=(X_1,X_2,X_3)$, we have $\ker\Cat(F)=\C W_1\oplus\C W_2$ with $W_1,W_2$ as in \eqref{eq:W12}.
\end{enumerate}
\end{lemma}

\begin{proof}
For part~(1), when $(L_1,L_2,L_3)=(X_1,X_2,X_3)$, expanding \eqref{eq:I3} directly on $\sum_{k=1}^3 c_k X_k^4+c_4(X_1+X_2+X_3)^4$ gives $I_3(F)=6\,e_3(c_1,c_2,c_3,c_4)$. For arbitrary linearly independent $L_1,L_2,L_3$, let $M\in\GL_3(\C)$ be the matrix with rows $\lambda_1^{\tns},\lambda_2^{\tns},\lambda_3^{\tns}$; then $F(X)=F_{\mathrm{std}}(MX)$ where $F_{\mathrm{std}}$ is the case $(X_1,X_2,X_3)$, and the transformation law $I_3(F_{\mathrm{std}}(MX))=(\det M)^4 I_3(F_{\mathrm{std}})$ yields part~(1).

For part~(2), summing \eqref{eq:CatPower} over $k=1,\dots,4$ gives
\[
  \Cat(F)(Z,W)=\sum_{k=1}^4 c_k\,(\lambda_k^{\tns}Z\lambda_k)(\lambda_k^{\tns}W\lambda_k).
\]
Because $\lambda_1,\lambda_2,\lambda_3$ form a basis of $\C^3$ and $\lambda_4=\lambda_1+\lambda_2+\lambda_3$, no three of the four projective points $[\lambda_1],[\lambda_2],[\lambda_3],[\lambda_4]$ are collinear, which implies that the four linear forms $\ell_k(Z)=\lambda_k^{\tns}Z\lambda_k$ on $\Sym^2(\C^3)$ are linearly independent. Since $c_1 c_2 c_3 c_4\neq 0$, the bilinear form $\Cat(F)$ has rank $4$ and kernel $\bigcap_{k=1}^4\ker\ell_k$. When $(L_1,L_2,L_3)=(X_1,X_2,X_3)$, the independent quadratic forms $\xi^{\tns}W_1\xi=2\xi_1(\xi_2-\xi_3)$ and $\xi^{\tns}W_2\xi=2\xi_2(\xi_1-\xi_3)$ both vanish at $[1,0,0]$, $[0,1,0]$, $[0,0,1]$, and $[1,1,1]$, so $\ker\Cat(F)=\C W_1\oplus\C W_2$.
\end{proof}

\begin{definition}\label{def:Bcirc}
Let $\cB^\circ\subset\C^2$ be the subset of parameters $c=(c_2,c_3)$ satisfying the following three conditions, in the notation of \eqref{eq:chart} with $D=c_2 c_3+c_2+c_3$:
\begin{enumerate}
\item[(a)] $c_2 c_3(c_2+1)(c_3+1)(c_2+c_3)D\neq 0$, and the plane quartic curve $\{F_c=0\}\subset\mathbb P^2$ is smooth;
\item[(b)] the residue classes of $P_1=X_1 X_2^2 X_3^2$, $P_2=X_1^2 X_2 X_3^2$, and $P_3=X_1^2 X_2^2 X_3$ form a basis of the degree-five graded piece $R_{F_c}^5$ of the Jacobian ring $R_{F_c}$;
\item[(c)] for every nonzero skew-symmetric $3\times 3$ matrix $\mathsf n$, the linear system \eqref{eq:ninety} with right-hand sides $\rho(\mathsf n E_l)F_c$ ($l=1,\dots,6$) admits no symmetric $3$-tensor solution $K$, where $\rho$ is the operator of Lemma~\ref{lem:movingframe}.
\end{enumerate}
\end{definition}

Conditions~(a)--(c) of Definition~\ref{def:Bcirc} are Zariski open on $\C^2$, and an exact rational linear-algebra calculation (\S\ref{ss:app-certificate}) shows that $(c_2,c_3)=(2,3)$ satisfies~(a),~(b), and~(c); hence $\cB^\circ$ is a nonempty Zariski-open subset of $\C^2$. Throughout \S\S\ref{sss:period-directions}--\ref{sss:identities} we fix $c\in\cB^\circ$ and abbreviate $F=F_c$, $b_i=\Res(3X_i\Omega_{\mathbb P^2}/F)$ for $i=1,2,3$, and $\tau_F\colon R_F^6\xrightarrow{\sim}\C$ for the Hessian-normalized trace form of \eqref{eq:CGpairing}.

\subsubsection{Period directions}\label{sss:period-directions}
Put $f_i=\partial_i F$ for $i=1,2,3$, introduce a second triple of variables $Y=(Y_1,Y_2,Y_3)$, and form the $3\times 3$ Bezoutian matrix $B(X,Y)=(B_{ij}(X,Y))_{i,j=1}^3$ of $(f_1,f_2,f_3)$ with entries
\[
  B_{ij}(X,Y)=\frac{f_i(Y_1,\dots,Y_{j-1},X_j,\dots,X_3)-f_i(Y_1,\dots,Y_j,X_{j+1},\dots,X_3)}{X_j-Y_j}.
\]
Decomposing the homogeneous degree-$6$ polynomial $\det B(X,Y)$ by bidegree in $(X,Y)$ and extracting its $(2,4)$-bihomogeneous piece, we define six quartic forms $G_1,\dots,G_6$ in $Y$ (ordered by $(kl)\in\{(11),(12),(13),(22),(23),(33)\}$) via
\[
  \bigl(\det B(X,Y)\bigr)_{(2,4)}=36\sum_{1\le k\le l\le 3} X_k X_l\,G_{(kl)}(Y),
\]
and henceforth write $G_1,\dots,G_6$ in the variables $X$. In any flat symplectic frame $(b,a)$ extending $b=(b_1,b_2,b_3)$ on $F^1H$, differentiating $\omega_i$ along a first-order quartic deformation $F+\epsilon G$ gives $\nabla_G b_i=\Res(-3X_i G\,\Omega_{\mathbb P^2}/F^2)$. By \eqref{eq:CGpairing} and \eqref{eq:Rescaledpairing}, the period tangent matrix $\theta(G)=(\theta_{ij}(G))_{i,j=1}^3$ has entries
\begin{equation}\label{eq:theta}
  \theta_{ij}(G)=\ip{b_j}{\nabla_G b_i}=-108c^{-1}\cdot c\,\tau_F(-9X_i X_j G)=972\,\tau_F(X_i X_j G).
\end{equation}

\begin{lemma}\label{lem:bezout}
For $j=1,\dots,6$, the Bezoutian quartic $G_j$ satisfies $\theta(G_j)=E_j$. Consequently, the six-parameter family $F+\sum_{j=1}^6\epsilon_j G_j$ has period coordinates $T'(\epsilon)=\epsilon+O(|\epsilon|^2)$ at $\epsilon=0$, as required in \S\ref{sss:transport-criterion}.
\end{lemma}

\begin{proof}
By elimination theory for complete intersections \cite{ScheijaStorch}, \cite[Ch.~5]{GH}, $\det B(X,Y)$ represents the Casimir tensor of the Grothendieck residue pairing $\mathrm{res}_F$ on $R_F^2\times R_F^4$ attached to $(f_1,f_2,f_3)$, while $\mathrm{res}_F(\det\Hess F)=\dim_\C R_F=27$. Since $\tau_F(\det\Hess F)=1$, we have $\tau_F=\tfrac{1}{27}\mathrm{res}_F$. By the dual-basis property of the $(2,4)$-part of $\det B(X,Y)$, for every index $r\in\{1,\dots,6\}$ we obtain $\mathrm{res}_F(X_i X_j\cdot 36 G_r)=(E_r)_{ij}$, so \eqref{eq:theta} gives
\[
  \theta_{ij}(G_r)=972\cdot\frac{1}{27\cdot 36}(E_r)_{ij}=(E_r)_{ij}.\qedhere
\]
\end{proof}

\subsubsection{Holomorphic blocks}\label{sss:holomorphic-blocks}
Define three degree-five residue classes $a^{\mathrm{raw}}_i=\Res(3P_i\,\Omega_{\mathbb P^2}/F^2)$ ($i=1,2,3$) using the monomials $P_1,P_2,P_3$ of Definition~\ref{def:Bcirc}(b). Because $P_1,P_2,P_3$ span $R_F^5$ and the multiplication pairing $R_F^1\times R_F^5\to R_F^6$ is nondegenerate, the $3\times 3$ pairing matrix $\mathsf N=(\ip{b_i}{a^{\mathrm{raw}}_j})_{i,j=1}^3$ is invertible. Put $a^0=a^{\mathrm{raw}}\mathsf N^{-1}$, so that $\ip{b_i}{a^0_j}=\delta_{ij}$ for $1\le i,j\le 3$.

Again by Definition~\ref{def:Bcirc}(b), the $18$ quintics $X^\beta\partial_k F$ ($|\beta|=2$, $k=1,2,3$) have $18$-dimensional span in $\Sym^5(\C^3)^\vee$ complementary to $\Span(P_1,P_2,P_3)$, so for every quartic $G$ and every $i\in\{1,2,3\}$ there exist unique quadratic forms $A_1,A_2,A_3$ and unique scalars $v_1,v_2,v_3\in\C$ such that
\begin{equation}\label{eq:decomp}
  -X_i G=\sum_{k=1}^3 A_k\,\partial_k F+\sum_{r=1}^3 v_r P_r .
\end{equation}
Applying Griffiths' reduction of pole order \cite{GriffithsRational} to $\nabla_G b_i=\Res(-3X_i G\,\Omega_{\mathbb P^2}/F^2)$ gives
\[
  \nabla_G b_i=\Res\frac{3\sum_{k=1}^3(\partial_k A_k)\,\Omega_{\mathbb P^2}}{F}+\sum_{r=1}^3 v_r\,a^{\mathrm{raw}}_r .
\]
Accordingly, the $3\times 3$ matrix $\alpha^0_G$ with entries
\begin{equation}\label{eq:alphadef}
  (\alpha^0_G)_{li}=\text{coefficient of }X_l\text{ in }\sum_{k=1}^3\partial_k A_k\qquad(1\le l,i\le 3)
\end{equation}
records the components along $b_1,b_2,b_3$ of $\nabla_G b_1,\nabla_G b_2,\nabla_G b_3$ relative to the splitting $H^1(C,\C)=\Span(b)\oplus\Span(a^0)$. Write $\alpha^0_j=\alpha^0_{G_j}$ for $j=1,\dots,6$; the entries of $\alpha^0_j$ are rational functions in $\Q(c_2,c_3)$ regular on $\cB^\circ$. Once we verify in Corollary~\ref{cor:chartframe} that $\Span(a^0)$ is isotropic, $(b,a^0)$ is a symplectic basis and $\alpha^0_j$ coincides with the holomorphic block \eqref{eq:holblock} of $G_j$.

\subsubsection{The identities}\label{sss:identities}
For any skew-symmetric $3\times 3$ matrix $\mathsf n$, define six quartic forms
\begin{equation}\label{eq:QjN}
  Q_j(\mathsf n)=G_j+\rho\bigl(\alpha^0_j-\mathsf n E_j\bigr)F\qquad(j=1,\dots,6),
\end{equation}
and set $Q_j=Q_j(0)$. In Lemma~\ref{lem:identities} below, parts~(1) and~(2) verify the Hessian transport identity (condition~(ii) of Proposition~\ref{prop:criterion} with $k_0=0$) along the basis directions $W_1,W_2$ of $\ker\Cat(F)$, while part~(3) expresses the two tangent directions $\partial_{c_2}F,\partial_{c_3}F$ of the Fermat chart in terms of $W_1$ and $W_2$.

\begin{lemma}\label{lem:identities}
For every $c=(c_2,c_3)\in\cB^\circ$, the following identities hold:
\begin{enumerate}
\item \emph{(Solvability.)} The linear system \eqref{eq:ninety} with right-hand sides $\partial_l Q(x;\xi)$ replaced by $Q_l(\xi)$ ($l=1,\dots,6$) admits a symmetric $3$-tensor solution on $\C^6$; denote by $K^0$ the unique solution satisfying $K^0_{146}=0$.
\item \emph{(Hessian transport.)} With $W_1,W_2$ as in \eqref{eq:W12}, for $a=1,2$ we have
\begin{equation}\label{eq:hessiantransport}
  K^0(W_a,\cdot,\cdot)=\Cat\Bigl(\sum_{j=1}^6(W_a)_j Q_j\Bigr).
\end{equation}
\item \emph{(Tangency.)} Modulo the $9$-dimensional subspace spanned by the quartics $X_j\partial_i F$ ($1\le i,j\le 3$), the parameter derivatives of $F=F_c$ satisfy
\[
  \partial_{c_2}F\equiv\sum_{j=1}^6(v_{11}W_1+v_{21}W_2)_j G_j,\qquad
  \partial_{c_3}F\equiv\sum_{j=1}^6(v_{12}W_1+v_{22}W_2)_j G_j,
\]
where the $2\times 2$ coefficient matrix $(v_{ij})$ is
\begin{equation}\label{eq:vmatrix}
  (v_{ij})=\frac{3}{16}\begin{pmatrix}-\dfrac{c_2 c_3+c_2+2c_3}{c_2 c_3(c_2+1)(c_2+c_3)}&\dfrac{1}{c_3(c_2+c_3)}\\[10pt]\dfrac{1}{c_2 c_3(c_2+1)}&\dfrac{1}{c_2 c_3(c_3+1)}\end{pmatrix},
\end{equation}
whose determinant is $\det(v_{ij})=-9D/\bigl(128\,c_2^2 c_3^2(c_2+1)(c_3+1)(c_2+c_3)\bigr)\neq 0$.
\end{enumerate}
\end{lemma}

\begin{proof}
Each assertion in~(1)--(3) reduces to a finite collection of polynomial identities over $\Q(c_2,c_3)$ with denominators nonvanishing on $\cB^\circ$, all of which are verified in exact rational-function arithmetic by the certificate of \S\ref{ss:app-certificate}:
\begin{itemize}
\item In~(1), equating the $15$ quartic coefficients of $\sum_{i,j=1}^6 m_i(\xi)m_j(\xi)K_{ijl}$ and $Q_l(\xi)$ for $l=1,\dots,6$ forms a $90\times 56$ constant rational matrix of rank $55$ (by Lemma~\ref{lem:third}), and all $35$ compatibility relations vanish identically on $(Q_1,\dots,Q_6)$ in $\Q(c_2,c_3)$.
\item For each $a=1,2$, the two symmetric matrices in \eqref{eq:hessiantransport} agree in all $21$ independent entries over $\Q(c_2,c_3)$, giving $42$ scalar identities in total.
\item In~(3), reducing $\partial_{c_2}F$ and $\partial_{c_3}F$ modulo $\Span(X_j\partial_i F)_{1\le i,j\le 3}$ verifies all $15$ quartic monomial coefficients of both congruences ($30$ scalar identities in total), and direct expansion confirms the formula for $\det(v_{ij})$.
\end{itemize}
\end{proof}

\begin{corollary}\label{cor:chartframe}
For every $c\in\cB^\circ$, the classes $a^0_1,a^0_2,a^0_3$ span an isotropic subspace of $H^1(\{F_c=0\},\C)$, so $(b_1,b_2,b_3,a^0_1,a^0_2,a^0_3)$ is a symplectic basis. In the flat symplectic frame extending $(b,a^0)$, the holomorphic blocks of $G_1,\dots,G_6$ are $\alpha^0_1,\dots,\alpha^0_6$, the first partial derivatives of the source quartic at $c$ are $Q_1,\dots,Q_6$, and the period tangents of the Fermat chart at $c$ are
\[
  \theta(\partial_{c_2}F)=v_{11}W_1+v_{21}W_2,\qquad \theta(\partial_{c_3}F)=v_{12}W_1+v_{22}W_2.
\]
\end{corollary}

\begin{proof}
Define the skew-symmetric $3\times 3$ matrix $\mathsf n=\tfrac12(\ip{a^0_i}{a^0_j})_{i,j=1}^3$ and set $a_j=a^0_j+\sum_{i=1}^3 b_i\,\mathsf n_{ij}$. Using $\ip{b_i}{b_j}=0$, $\ip{b_i}{a^0_j}=\delta_{ij}$, and $\mathsf n^{\tns}=-\mathsf n$, we find $\ip{b_i}{a_j}=\delta_{ij}$ and
\[
  \ip{a_i}{a_j}=\ip{a^0_i}{a^0_j}+\mathsf n_{ji}-\mathsf n_{ij}=2\mathsf n_{ij}-2\mathsf n_{ij}=0,
\]
so $(b,a)$ is a symplectic basis of $H^1(\{F_c=0\},\C)$. Substituting $a^0_k=a_k-\sum_{l=1}^3 b_l\mathsf n_{lk}$ into the decomposition
\[
  \nabla_{G_j}b_i=\sum_{l=1}^3(\alpha^0_j)_{li}\,b_l+\sum_{k=1}^3(E_j)_{ik}\,a^0_k
\]
shows that in the flat symplectic frame extending $(b,a)$, the holomorphic blocks of $G_1,\dots,G_6$ are $\alpha_j=\alpha^0_j-\mathsf n E_j$, and Lemma~\ref{lem:movingframe} identifies the partial derivatives of the source quartic with $Q_j(\mathsf n)=Q_j-\rho(\mathsf n E_j)F$.

On the other hand, Proposition~\ref{prop:source} guarantees that the source equation $D_\xi^2\Phi=Q'$ admits a holomorphic solution near $c$ in the flat symplectic frame extending $(b,a)$, so by Lemma~\ref{lem:third} the system \eqref{eq:ninety} is solvable for the right-hand sides $Q_l(\mathsf n)$ ($l=1,\dots,6$). Let $K(\mathsf n)$ be such a solution. By Lemma~\ref{lem:identities}(1), the difference $K^0-K(\mathsf n)$ solves \eqref{eq:ninety} with right-hand sides $Q_l-Q_l(\mathsf n)=\rho(\mathsf n E_l)F$ for $l=1,\dots,6$. Definition~\ref{def:Bcirc}(c) then forces $\mathsf n=0$, so $a^0=a$ is isotropic. Finally, since every quartic $X_j\partial_i F$ induces an infinitesimal projective change of coordinates and satisfies $\theta(X_j\partial_i F)=0$, applying the linear map $\theta$ to the congruences in Lemma~\ref{lem:identities}(3) and using $\theta(G_j)=E_j$ from Lemma~\ref{lem:bezout} yields the formulas for $\theta(\partial_{c_2}F)$ and $\theta(\partial_{c_3}F)$.
\end{proof}

\subsubsection{Proof of Proposition~\ref{prop:chart}}\label{sss:chart-proof}
Because $e_3(1,c_2,c_3,c_4)=0$ by \eqref{eq:chart} and $c_1 c_2 c_3 c_4\neq 0$ on $\cB^\circ$, part~(1) follows from Lemma~\ref{lem:chartcat}.

For part~(2), note from \eqref{eq:theta} that the period tangent matrix $\theta(G)$ at $c$ depends only on $(b_1,b_2,b_3)$ and not on the complementary isotropic half of the symplectic basis. By Corollary~\ref{cor:chartframe}, $\partial T/\partial c_2=\theta(\partial_{c_2}F)=v_{11}W_1+v_{21}W_2$ and $\partial T/\partial c_3=\theta(\partial_{c_3}F)=v_{12}W_1+v_{22}W_2$ at $c$. Since $\det(v_{ij})\neq 0$ on $\cB^\circ$ by Lemma~\ref{lem:identities}(3), $\partial T/\partial c_2$ and $\partial T/\partial c_3$ are linearly independent and span $\C W_1\oplus\C W_2$, so the moduli morphism $\cB^\circ\to\cM_3$ is an immersion everywhere on $\cB^\circ$.

For part~(3), recall from \S\ref{ss:surface} that $\rank\Cat(F_q)=4$ for every $q\in N_0$, so the kernels $\ker\Cat(F_q)\subset\Sym^2(\C^3)$ form a holomorphic vector subbundle of rank two over $N_0$. Given any local holomorphic frame $(W(q),W'(q))$ of $\ker\Cat(F_q)$, the discriminant of the binary cubic $(s_1,s_2)\mapsto\det\bigl(s_1 W(q)+s_2 W'(q)\bigr)$ defines a closed analytic subset $\Delta\subset N_0$ independent of the frame. Near $q=0$, let $W_2(q),W_3(q)\in\ker\Cat(F_q)$ be the unique kernel vectors whose projections onto $\C E_2\oplus\C E_3$ are $E_2$ and $E_3$, respectively. Along the curve $\{q_2=0\}\subset N_0$, substituting \eqref{eq:Sparam} into \eqref{eq:CatFq} gives
\[
  W_2(q)=E_2+\tfrac{2}{9}q_3 E_6+O(q_3^2),\qquad W_3(q)=E_3-\tfrac{8}{9}q_3 E_4+O(q_3^2),
\]
and therefore
\[
  \det\bigl(s_1 W_2(q)+s_2 W_3(q)\bigr)=\tfrac{2}{9}q_3(4s_2^3-s_1^3)+O(q_3^2).
\]
Since the binary cubic $4s_2^3-s_1^3$ has three distinct roots in $\mathbb P^1$, its discriminant is nonzero, so $\Delta$ does not contain $\{q_2=0\}\cap N_0$. As $N_0$ is connected, $N_0\smallsetminus\Delta$ is a dense open subset of $N_0$.

Fix any point $x\in N_0\smallsetminus\Delta$. The pencil of conics $\ker\Cat(F_x)$ has nonvanishing cubic discriminant, hence contains three distinct singular conics and intersects transversely in four distinct base points $[\lambda_1],[\lambda_2],[\lambda_3],[\lambda_4]\in\mathbb P^2$, no three of which are collinear. The conics in $\ker\Cat(F_x)$ generate the homogeneous ideal of $\{[\lambda_1],\dots,[\lambda_4]\}$. By \eqref{eq:CatBilinear}, a symmetric matrix $W$ belongs to $\ker\Cat(F_x)$ if and only if the constant-coefficient differential operator $\sum_{k,l=1}^3 W_{kl}\partial_k\partial_l$ annihilates $F_x$. By the apolarity lemma \cite[Lemma~1.15]{IK}, $F_x$ admits an expression $F_x(X)=\sum_{k=1}^4\tilde c_k(\lambda_k\cdot X)^4$, where all four coefficients $\tilde c_k$ are nonzero because $\rank\Cat(F_x)=4$. Rescaling $\lambda_1,\lambda_2,\lambda_3$ so that $\lambda_4=\lambda_1+\lambda_2+\lambda_3$, applying the linear change of variables sending $\lambda_k\cdot X\mapsto X_k$ ($k=1,2,3$), and dividing by $\tilde c_1$ transforms $F_x$ into a nonzero scalar multiple of $F_c$ for some $c=(c_2,c_3)$ with $c_2 c_3 c_4\neq 0$; moreover, $I_3(F_x)=0$ implies $e_3(1,c_2,c_3,c_4)=0$ by Lemma~\ref{lem:chartcat}(1), forcing $D=c_2 c_3+c_2+c_3\neq 0$. Thus for every $x\in N_0\smallsetminus\Delta$ the quartic $F_x$ is projectively equivalent to some $F_c$ with $c_2 c_3 c_4 D\neq 0$, establishing the density assertion of Proposition~\ref{prop:chart}(3).

Finally, choose a point $x_1\in N_0\smallsetminus\Delta$. On a small open neighborhood $N'\subset N_0\smallsetminus\Delta$ of $x_1$, the four simple base points $[\lambda_1(x)],\dots,[\lambda_4(x)]$ vary holomorphically with $x\in N'$, producing holomorphic maps $\Xi\colon N'\to\GL_3(\C)$ and $\Upsilon\colon N'\to\C^2$ such that $F_x(\Xi(x)X)$ is a nonzero scalar multiple of $F_{\Upsilon(x)}(X)$ for every $x\in N'$. Because $U$ is a local universal deformation of $C_{x_1}$ (\S\ref{ss:surface}), shrinking $N'$ if necessary ensures that the family $\{F_c=0\}$ on a neighborhood of $\Upsilon(x_1)$ in $\C^2$ is pulled back from $U$ along a holomorphic map $\iota$ satisfying $\iota(\Upsilon(x))=x$ for $x\in N'$. Since the conditions $\rank\Cat(F)\le 4$ and $I_3(F)=0$ are projectively invariant, $\iota$ maps a neighborhood of $\Upsilon(x_1)$ into $N_0$, so $\Upsilon$ is a biholomorphism from $N'$ onto an open subset $\Upsilon(N')\subset\C^2$ with inverse $\iota$. Because $\cB^\circ$ is Zariski dense in $\C^2$, the open set $\Upsilon(N')\cap\cB^\circ$ is nonempty; taking $M$ to be a connected component of $\Upsilon(N')\cap\cB^\circ$ and setting $A(m)=\Xi(\iota(m))$ completes the proof of Proposition~\ref{prop:chart}(3).\qed

\subsubsection{Proof of Proposition~\ref{prop:transport}}\label{sss:transport-proof}
For each $m\in M$, let $\phi_m\colon\{F_m=0\}\xrightarrow{\sim}C_{\iota(m)}$ be the projective isomorphism $X\mapsto A(m)X$ of Proposition~\ref{prop:chart}(3), transport the symplectic basis $(b,a^0)$ of $H^1(\{F_m=0\},\C)$ from Corollary~\ref{cor:chartframe} along $(\phi_m^{-1})^*$ to $H^1(C_{\iota(m)},\C)$, and extend the transported basis to a flat symplectic frame $\mathcal F(m)$ over $U$. For each $m\in M$, let $T'_m$ denote the period coordinates in $\mathcal F(m)$ (so $T'_m(\iota(m))=0$) and $\Psi\mapsto\Psi'_m$ the corresponding frame-change isomorphism of Corollary~\ref{cor:framecov}. Because $\Psi\mapsto\Psi'_m$ maps the line direction $\C\,d_{\iota(m)}$ onto $\C\det T'_m$ and $\partial'_{m,1}\partial'_{m,4}\partial'_{m,6}\det T'_m=1$, the affine functional
\[
  \cA_{\iota(m)}\longrightarrow\C,\qquad \Psi\longmapsto\partial'_{m,1}\partial'_{m,4}\partial'_{m,6}\Psi'_m(0)
\]
has nonzero linear part and therefore vanishes at a unique element $\sigma(m)\in\cA_{\iota(m)}$. Since $A(m)$, $\iota(m)$, and the residue frame $(b,a^0)$ of $F_m$ all depend holomorphically on $m\in M$, the map $\sigma\colon M\to\Sol$ is holomorphic.

To compute $d\sigma$, fix a base point $m_0\in M$ and a tangent vector $v\in T_{m_0}M$, and freeze the single flat symplectic frame $(b',a'):=\mathcal F(m_0)$ over $U$, with period coordinates $T'=T'_{m_0}$ and fixed frame-change isomorphism $\Psi\mapsto\Psi'=\Psi'_{m_0}$. In this fixed frame $(b',a')$, we have $T'(\iota(m_0))=0$, the quartic $F=F_{m_0}$ defines $C_{\iota(m_0)}$ via $\phi_{m_0}$ with residue frame $(b'_1,b'_2,b'_3)$ at $\iota(m_0)$, the Bezoutian quartics $G_1,\dots,G_6$ of \S\ref{sss:period-directions} have holomorphic blocks $\alpha^0_1,\dots,\alpha^0_6$ by Corollary~\ref{cor:chartframe}, and $k_0=\partial'_1\partial'_4\partial'_6\sigma(m_0)'(0)=0$ by construction of $\sigma(m_0)$. Thus Proposition~\ref{prop:criterion} applies at $x=\iota(m_0)$ in the fixed frame $(b',a')=\mathcal F(m_0)$:
\begin{itemize}
\item Condition~(i) of Proposition~\ref{prop:criterion} holds because the period tangent $Z'=d(T'\circ\iota)_{m_0}(v)$ is a linear combination of $\theta(\partial_{c_2}F_{m_0})$ and $\theta(\partial_{c_3}F_{m_0})$, hence lies in $\C W_1\oplus\C W_2=\ker\Cat(F_{m_0})$ by Corollary~\ref{cor:chartframe} and Lemma~\ref{lem:chartcat}(2).
\item Condition~(ii) of Proposition~\ref{prop:criterion} (with $k_0=0$) is linear in $Z'\in\C W_1\oplus\C W_2$ and holds on the basis vectors $Z'=W_1$ and $Z'=W_2$ by \eqref{eq:hessiantransport} in Lemma~\ref{lem:identities}(2).
\end{itemize}
Proposition~\ref{prop:criterion} therefore gives $d\sigma_{m_0}(v)\in\C\,d_{\iota(m_0)}$ for every $m_0\in M$ and $v\in T_{m_0}M$.\qed

\subsection{The exact-arithmetic certificate}\label{ss:app-certificate}

All finite symbolic and linear-algebraic identities invoked in \S\S\ref{ss:app-source}--\ref{ss:app-chart} and Sections~\ref{sec:slice}--\ref{sec:hodge} are verified in exact rational arithmetic by a frozen computational supplement, the archive \texttt{ceresa\_\allowbreak certificate\_\allowbreak v1\_\allowbreak 2.zip}, whose file \texttt{SHA256SUMS.txt} inside \texttt{certificate/} records the SHA-256 digests of every distributed script and summary file. In the distribution on the author's research page~\cite{DengResearch}, the archive and the companion scripts are in the \texttt{anc/} directory. From that directory, run
\begin{verbatim}
python -m zipfile -e ceresa_certificate_v1_2.zip .
python -m pip install -r certificate/requirements.txt
python certificate/verify_all.py --fresh
\end{verbatim}
Every polynomial or rational-function residual is reduced identically to zero over $\Q$ or over the rational function field $\Q(c_2,c_3)$, and every matrix inverse or pivot minor used in Gaussian elimination is verified to be nonzero in $\Q$ or $\Q(c_2,c_3)$; the rational specialization $(c_2,c_3)=(2,3)$ is used solely to select candidate pivot rows and columns before inverting over $\Q(c_2,c_3)$. No floating-point arithmetic, numerical tolerance, polynomial interpolation, or series extrapolation is used in any proof step.

The table below lists the algebraic calculations verified by \texttt{ceresa\_\allowbreak certificate\_\allowbreak v1\_\allowbreak 2.zip} alongside the statements in the paper where each calculation is used.
\begin{center}
\small
\begin{tabular}{@{}lll@{}}
\toprule
Calculation & Where used & Verified output\\
\midrule
Second- and third-order symbol ranks & Lemmas~\ref{lem:R}, \ref{lem:third} & $15$, $55$\\
Identity \eqref{eq:J3}, Schur complement, Jacobian at $0$ & Prop.~\ref{prop:surface} & $\det=753145430616$\\
Gauss--Manin period coefficients in \eqref{eq:TGamma} & Prop.~\ref{prop:periods} & $E_3$, $E_2-\tfrac49 E_4$\\
Two-jet detection matrix in \eqref{eq:detect} & Prop.~\ref{prop:twojet} & rank $7$, $\det=-32/81$\\
Bezoutian period normalization & Lemma~\ref{lem:bezout} & $\theta(G_j)=E_j$\\
Third-jet compatibility and skew matrix $\mathsf n$ & Lem.~\ref{lem:identities}(1), Cor.~\ref{cor:chartframe} & $90$ rows; $\mathsf n=0$\\
Hessian transport identities \eqref{eq:hessiantransport} & Lemma~\ref{lem:identities}(2) & $42$ identities\\
Period tangency congruences and \eqref{eq:vmatrix} & Lemma~\ref{lem:identities}(3) & $30$ identities\\
Cubic invariant $I_3(\sum c_k L_k^4)=6\,e_3(c)$ & Lemma~\ref{lem:chartcat}(1) & exact over $\Q[c]$\\
Equivariance \eqref{eq:psi}; $g$-invariants of $\Lambda^3 H^1(C_{48})$ & \S\ref{ss:centralframe}; Lemma~\ref{lem:central} & $(\Lambda^3 H^1)^g=0$\\
Dimension of generated Lie algebra in $\mathfrak{sp}_6(\C)$ & Lemma~\ref{lem:generation} & $21$\\
\bottomrule
\end{tabular}
\end{center}
The computational supplement certifies only the finite algebraic calculations listed above; the Hodge-theoretic, analytic, and geometric arguments remain self-contained in the text.

The membership $(2,3)\in\cB^\circ$ used after Definition~\ref{def:Bcirc} is verified independently by the companion script \texttt{checks/\allowbreak check\_\allowbreak chart\_\allowbreak multi.py} (together with its rational row-reduction helper \texttt{checks/\allowbreak polylib.py}), which accompanies the supplement archive and requires only the Python standard library (\texttt{python checks/check\_chart\_multi.py}).

The scripts inside \texttt{ceresa\_\allowbreak certificate\_\allowbreak v1\_\allowbreak 2.zip} retain the variable names of an earlier draft of this paper, translated as follows (the file \texttt{certificate/\allowbreak README.txt} writes $(r,\ell)$ in prose for the script symbols $(r,t)$ to distinguish $t$ from the period coordinate $T_{13}$):
\begin{center}
\begin{tabular}{@{}ll@{}}
\toprule
Notation in this paper & Identifiers in \texttt{certificate/}\\
\midrule
$(X_1,X_2,X_3)$ & $(X,Y,Z)$\\
$(t_1,\dots,t_6)$ & $(u,s,t,v,w,z)$\\
$(q_1,\dots,q_6)$ & $(e,b,p,d,a,h)$\\
$(c_2,c_3)$ & $(r,t)$\\
\bottomrule
\end{tabular}
\end{center}

\smallskip\noindent Frozen certificate v1.2 (2026-10-28). Archive SHA-256:\\
\texttt{57d3a5b1858c792068512039ff63dd42f058dff35f1eb15f65b623a90964f880}

\addtocontents{toc}{\protect\setcounter{tocdepth}{1}}

\end{document}